\documentclass[11pt,reqno]{amsart}

\usepackage{amsmath,amssymb,amsthm}
\usepackage{tikz}
\usetikzlibrary{patterns}
\usetikzlibrary{decorations.pathmorphing}
\usepackage{graphicx, subcaption}
\usepackage{hyperref}
\hypersetup{
    colorlinks,
    linkcolor={NavyBlue},
    citecolor={NavyBlue},
    urlcolor={NavyBlue}
}
\usepackage[capitalize,nameinlink,noabbrev,nosort]{cleveref}
\usepackage[margin=3cm]{geometry}
\usepackage[dvipsnames]{xcolor}
\usepackage{tikz-cd} 
\usepackage{stmaryrd} 
\usepackage[foot]{amsaddr}

\usepackage{todonotes}

\usepackage{genyoungtabtikz}
\YFrench
\Yboxdim{0.5cm}
\Ylinecolour{lightgray}
\newcommand{\Yred}{\Yfillcolour{red}}
\newcommand{\Ycyan}{\Yfillcolour{cyan}}
\newcommand{\Ywhite}{\Yfillcolour{white}}

\newcommand{\Yblack}{\Ylinecolour{black}}

\newcommand{\add}[2]{
	\draw[NavyBlue, thick] ({.125 + .5 * #1 - .5},{.25 + .5 * #2 - .5}) 
-- ({.375 + .5 * #1 - .5},{.25 + .5 * #2 - .5});
\draw[NavyBlue, thick] ({.25 + .5 * #1 - .5},{.125 + .5 * #2 - .5}) 
-- ({.25 + .5 * #1 - .5},{.375 + .5 * #2 - .5});
}

\newcommand{\remove}[2]{
\draw[red, thick] ({.15 + .5 * #1 - .5},{.15 + .5 * #2 - .5}) 
-- ({.35 + .5 * #1 - .5},{.35 + .5 * #2 - .5});
\draw[red, thick] ({.15 + .5 * #1 - .5},{.35 + .5 * #2 - .5}) -- ({.35 + .5 * #1 - .5},{.15 + .5 * #2 - .5});
}

\newtheorem{thm}{Theorem}[section]
\newtheorem{lem}[thm]{Lemma}
\newtheorem{cor}[thm]{Corollary}

\newtheorem{prop}[thm]{Proposition}
\newtheorem{rem}[thm]{Remark}
\newtheorem{ex}[thm]{Example}

\crefname{thm}{Theorem}{Theorems}
\crefname{lem}{Lemma}{Lemmas}
\crefname{cor}{Corollary}{Corollaries}
\crefname{prop}{Proposition}{Propositions}
\crefname{rem}{Remark}{Remarks}
\crefname{ex}{Example}{Examples}
\crefname{figure}{Figure}{Figures}
\crefname{fig}{Figure}{Figures}
\crefname{conj}{Conjecture}{Conjectures}

\newcommand{\la}{\lambda}
\newcommand{\x}{\mathbf{x}}
\newcommand{\y}{\mathbf{y}}

\DeclareMathOperator{\SSYT}{SSYT}
\DeclareMathOperator{\RSK}{RSK}
\DeclareMathOperator{\BK}{BK}
\DeclareMathOperator{\LS}{LS}
\DeclareMathOperator{\id}{id}
\newcommand{\qrst}{q{\rm RS}t}

\newcommand{\col}{{\rm col}}
\newcommand{\row}{{\rm row}}
\newcommand{\vp}{\varphi}
\newcommand{\fqt}[1]{\Pi_{q,t}\left(#1\right)}
\newcommand{\f}[1]{\Pi\left(#1\right)}

\newcommand{\lap}{\la^{\cap}}
\newcommand{\rhom}{\rho^{\cup}}

\newcommand{\bb}[1]{\mathbb{#1}}

\newcommand{\mc}[1]{\mathcal{#1}}
\newcommand{\wh}[1]{\widehat{#1}}
\newcommand{\ov}[1]{\overline{#1}}

\renewcommand{\emph}[1]{{\textcolor{OrangeRed}{\textbf{#1}}}}
\renewcommand{\to}{\longrightarrow}

\title{Equivalence of a $(q,t)$-RSK and a $(q,t)$-Bender--Knuth involution}
\author[F.~Schreier-Aigner]{Florian Schreier-Aigner\textsuperscript{$\ast$}}
\thanks{\textsuperscript{$\ast$}Faculty of Mathematics, University of Vienna, Vienna, Austria.}
\author[J.~Valencia-Porras]{Jerónimo Valencia-Porras\textsuperscript{$\dagger$}}
\thanks{\textsuperscript{$\dagger$}Department of Combinatorics and Optimization, University of Waterloo, Waterloo, Canada.}

\begin{document}
\begin{abstract}
    The Bender--Knuth and Lascoux--Schützenberger involutions are closely related to row- an column-insertion RSK respectively in the sense that one can be used to define the other and vice-versa. While the first is known to some experts, the second relation is, to our knowledge, new. We extend this relation under mild assumptions to anticipated lifts of these correspondences for Macdonald polynomials. Finally, we apply it to the recently introduced $q$RS$t$ for words to obtain a partial $(q,t)$-Bender--Knuth involution.
\end{abstract}
\maketitle

\section{Introduction}

Combinatorial algorithms related to symmetric polynomials play a central role in algebraic combinatorics and have many applications, among others, within combinatorics, representation theory, probability theory, algebraic geometry, or mathematical physics. The most prominent one is the Robinson--Schensted--Knuth (RSK) correspondence which is a bijection between non-negative integer matrices of finite support and pairs of semistandard Young tableaux of the same shape. It was first introduced by Robinson \cite{Robinson38} for permutations, independently by Schensted \cite{Schensted61}, but first observed by Schützenberger, for words and finally extended to its full generality by Knuth \cite{Knuth70b}.  For our purpose the defining property of RSK is that it yields a bijective proof of the Cauchy identity for Schur polynomials
\[
\sum_{\la} s_\la(x_1,\ldots,x_n) s_\la(y_1,\ldots,y_m) = \prod_{\substack{1 \leq i \leq n \\ 1 \leq j \leq m}}\frac{1}{1-x_iy_j},
\]
where the sum is over all partitions $\la$ and $s_\la$ denotes a Schur polynomial. A not so prominent variation of RSK is the column-insertion RSK, sometimes also called Burge correspondence, introduced by Burge \cite{Burge74}. When talking about both of these, we will use row-insertion RSK to refer to the classical RSK.

Another pair of algorithms connected to Schur polynomials are the Bender--Knuth (BK) involutions introduced by Bender and Knuth \cite{BenderKnuth72} and the Lascoux--Schützenberger (LS) involutions introduced by Lascoux and Schützenberger  \cite{LascouxSchuetzenberger78}.
These imply that Schur polynomials are symmetric. While the BK involution uses a very simple construction and can be seen as the building block of jeu-de-taquin and actually the LS involution as well, the LS involution is closely related to crystal theory as it implements the Kashiwara reflection operators and can be used to recover the Lusztig involution in the crystal of tableaux of type A \cite{BumpSchilling17}.

Starting in the 2010s, RSK was generalised in a series of papers \cite{BorodinPetrov16, BufetovMatveev18, BufetovPetrov15, MatveevPetrov17,  O'ConnellPei13, Pei14, Pei17} for both $q$-Whittaker polynomials and Hall--Littlewood polynomials. Instead of weight preserving bijections, it is not difficult to see that these can not exist in these settings, these generalisations yield for each input matrix a `weight-preserving' formal probability distribution on pairs of semistandard Young tableaux. 
Together with Gabriel Frieden, the first author introduced in \cite{AignerFrieden22, FriedenSchreierAigner24plus} the first randomised algorithms for Macdonald polynomials: $\qrst$ generalising the Robinson correspondence (RSK restricted to permutations) and $qt$RSK${}^*$ generalising dual RSK. A special case of  $qt$RSK${}^*$ called $\qrst$ for words generalises RSK restricted to words as well as $\qrst$. These randomised algorithms yield combinatorial proofs for the square-free part of the Cauchy identity with respect to the $\y$ variables
\[
\langle y_1y_2\ldots y_m\rangle \sum_\la P_\la(x_1,\ldots,x_n;q,t)Q_\la(y_1,\ldots,y_m;q,t) = \prod_{\substack{1 \leq i \leq n \\ 1 \leq j \leq m}}\frac{(tx_iy_j;q)_\infty}{(x_iy_j;q)_\infty},
\]
for the Macdonald symmetric polynomials $P_\la$ and $Q_\la$ and the dual Cauchy identity
\[
\sum_\la P_\la(x_1,\ldots,x_n;q,t)P_{\la^\prime}(y_1,\ldots,y_m;t,q) = \prod_{\substack{1 \leq i \leq n \\ 1 \leq j \leq m}}(1+x_iy_j),
\]
respectively. Furthermore they specialise
to the known randomised correspondences for $q$-Whittaker polynomials by setting $t=0$ or $t\rightarrow \infty$ respectively, for Hall--Littlewood polynomials for $q=0$ or $q \rightarrow \infty$ and finally to (dual) row-insertion for $q=t=0$ and (dual) column-insertion for $q=t\rightarrow \infty$. 

\subsection{Randomised bijections}
While it is still an open problem to find a complete lift of RSK to Macdonald polynomials, the starting point of this project was to find  analogous lifts for the Bender--Knuth and Lascoux--Schützenberger involutions. Similar to RSK, finding a weight-preserving bijection fails, compare to \cref{tab:BK weight ex} for an example. Therefore we use the novel notion of `probabilistic bijections' introduced in \cite{BufetovMatveev18, BufetovPetrov19} to tackle this problem. Let $X,Y$ be two sets together with weight functions $\omega$ and $\ov{\omega}$ satisfying
\begin{equation}
\label{eq:sum of weights}
\sum_{x \in X} \omega(x) = \sum_{y \in Y} \ov{\omega}(y).
\end{equation}
Instead of mapping each $x \in X$ exactly to one $y \in Y$, we regard a formal probability distribution $\mc{P}(x \rightarrow y)$ called the forward probability, so to speak the formal probability of mapping $x$ to $y$, and its opposite, the backward probability $\ov{\mc{P}}(x \leftarrow y)$ of mapping $y$ back to $x$. The crucial condition on both formal probability distributions is
\[
\omega(x) \mc{P}(x \rightarrow y) = \ov{\omega}(y) \ov{\mc{P}}(x \leftarrow y),
\]
in which case we call the pair $\mc{P},\ov{\mc{P}}$ a probabilistic bijection. This compatibility condition between the formal probability distributions and the weights imply \eqref{eq:sum of weights} and hence justifies the name probabilistic bijection.

\begin{table}[h]
\Yblack
\[
\begin{array}{c|cc|c}
& \yng(2,1) & \yng(3) \\[12pt] \hline &&& \\[-3pt]
\yng(2) & \dfrac{(1-q)(1-q^3 t)}{(1-q^2)(1-q^2t)} & q \dfrac{(1-q)(1-q t)}{(1-q^2)(1-q^2 t)} & \dfrac{(1-t)^2(1-q^2)^2}{(1-q)^2(1-qt)^2} 
\\[15pt]
\yng(1,1) & t \dfrac{(1-t)(1-q^2)}{(1-t^2)(1-q^2t)} & \dfrac{(1-t)(1-q^2t^2)}{(1-t^2)(1-q^2t)} & \dfrac{(1-t^2)(1-q^3t)}{(1-qt)(1-q^2t^2)}
\\[15pt] \hline &&& \\[-6pt]
& \dfrac{(1-t)(1-q^2)(1-qt^2)(1-q^3t)}{(1-q)(1-qt)(1-q^2t)(1-q^2t^2)} & 
\dfrac{(1-t)(1-q^3)}{(1-q)(1-q^2t)} 
\end{array}
\]
\caption{\label{tab:BK weight ex}
The forward probabilities $\mc{P}_{\mu,\nu,1}^{\BK}(\la \rightarrow \rho)$ for $\mu=(1)$ and $\nu=(3,1)$. At the bottom and the right are the corresponding weights of the objects}
\end{table}

It seems to be a folklore secret\footnote{We are not aware of it being mentioned in literature; the first author learnt this from Gabriel Frieden.} that the Bender--Knuth involution can be defined easily using row-insertion RSK and vice-versa. This can be best seen by using local growth rules for RSK, and expressing both maps using minima and maxima.
\begin{center}
\begin{tikzpicture}
\node at (0,1.5) {$\mu$};
\node at (0,0) {$\la$};
\node at (1.5,1.5) {$\rho$};
\node at (1.5,0) {$\nu$};
\draw (1,0) -- (.5,0);
\draw (1,1.5) -- (.5,1.5);
\draw (1.5,.5) -- (1.5,1);
\draw (0,.5) -- (0,1);
\draw[|->, thick] (.35,1.15) -- (1.15,.35);
\filldraw[white] (.75,.75) circle (.18cm);
\node at (.75,.75) {$m$};
\node at (1,-.75) {row-insertion RSK};

\begin{scope}[xshift=6cm, yshift=-.25cm]
\node at (0,2) {$\mu$};
\node at (0,0) {$\nu$};
\node at (-1,1) {$\la$};
\node at (1,1) {$\rho$};
\draw[|->, thick] (-.5,1) -- (.5,1);
\draw (-.7,.7) -- (-.3,.3);
\draw (-.7,1.3) -- (-.3,1.7);
\draw (.7,.7) -- (.3,.3);
\draw (.7,1.3) -- (.3,1.7);
\node at (0,-.5) {Bender--Knuth};
\end{scope}
\end{tikzpicture}
\end{center}
In the case of row-insertion, given the partitions $\la,\rho,\mu$ and the integer $m$, the partition $\nu$ obtained from the row-insertion RSK local growth rule satisfies
\begin{equation}
\label{eq:minmax for RSK}
\nu_i = \begin{cases}
 \max(\la_1,\rho_1) +m \qquad & i=1,\\ 
 \max(\la_i,\rho_i) + \min(\la_{i-1},\rho_{i-1}) - \mu_{i-1} & i \geq 2.
\end{cases}
\end{equation}
On the other hand for partitions $\mu,\la,\nu$, the result $\rho$ of the Bender--Knuth involution can be expressed as
\begin{equation}
\label{eq:minmax for BK}
\rho_i = \max(\nu_{i+1},\mu_i)+ \min(\nu_i,\mu_{i-1}) - \la_i,
\end{equation}
where we use $\mu_0=\infty$. It is now immediate that row-insertion RSK and the BK involution can be used to define each other. Even more surprising, we found an analogous connection between the Lascoux--Schützenberger involution and column-insertion RSK, namely that one can be defined using the other and vice-versa; see \cref{prop:RSK=BK} for the precise statement.

\subsection{A lifted equivalence relation}
Although neither a complete lift of RSK or BK to the Macdonald polynomial level is known, our main result, \cref{thm:main} states that this connection between row-insertion RSK and BK as well as between column-insertion RSK and LS  must be still valid for their randomised Macdonald polynomial lifts assuming a mild condition on these lifts, namely that certain limits exists. In particular, if $\mc{P}^{\BK},\ov{\mc{P}}^{\BK}$ denotes a lift of BK to Macdonald polynomials, we can define a randomised RSK correspondence $\mc{P}^{\RSK},\ov{\mc{P}}^{\RSK}$ via
\begin{align*}
\mc{P}^{\RSK}_{\la,\rho,k}(\mu \rightarrow \nu) &:=
\lim_{l \rightarrow \infty} \left( 
\ov{\mc{P}}^{\BK}_{\rho, \la^{(l)}}\left(\nu \leftarrow \mu^{(l-k-|(\la\cap \rho)/\mu|)}\right)\right) , \\
\ov{\mc{P}}^{\RSK}_{\la,\rho,k}(\mu \leftarrow \nu) &:=
\lim_{l \rightarrow \infty} \left( 
\mc{P}^{\BK}_{\rho, \la^{(l)}}\left(\nu \rightarrow \mu^{(l-k-|(\la\cap \rho)/\mu|)}\right)\right),
\end{align*}
if these limits exist. On the other hand, if $\mc{P}^{\RSK},\ov{\mc{P}}^{\RSK}$ are a randomised generalisation of RSK, we can define a randomised extended BK $\mc{P}^{\wh{\BK}},\ov{\mc{P}}^{\wh{\BK}}$ defined as
\begin{align*}
\mc{P}^{\wh{\BK}}_{\mu,\nu,k}(\la \rightarrow \rho) &:=
\lim_{l \rightarrow \infty} \left( 
\ov{\mc{P}}^{\RSK}_{\nu, \mu^{(l)},k}\left(\rho \leftarrow \la^{(l+k-|\la/\la^+|)}\right)\right) , \\
\ov{\mc{P}}^{\wh{\BK}}_{\mu,\nu,k}(\la \leftarrow \rho) &:=
\lim_{l \rightarrow \infty} \left( 
\mc{P}^{\RSK}_{\nu, \mu^{(l)},k}\left(\rho \rightarrow \la^{(l+k-|\la/\la^+|)}\right)\right) ,
\end{align*}
again assuming that these limits exist.
While $\wh{\BK}$ is a generalisation of $\BK$ that we call an extended Bender--Knuth correspondence, we prove in \cref{lem:dropA}, that starting from $\mc{P}^{\wh{\BK}},\ov{\mc{P}}^{\wh{\BK}}$ we can always recover $\mc{P}^{\BK},\ov{\mc{P}}^{\BK}$.
As an intriguing artefact we have shown combinatorially, under a mild assumption, that the Macdonald polynomials are symmetric if and only if they satisfy the skew Cauchy identity.\medskip

We finish this paper by showing that the above mentioned mild assumptions on the lifts are plausible. Starting with  $\qrst$ for words, we apply the above described constructions to obtain a lift of the corresponding special case of the Bender--Knuth involution. Interestingly, the $q=t=0$ limit behaves exactly as in the classical case, i.e., we obtain a special case of the BK involution and row-insertion RS for words. The $q=t\rightarrow \infty$ limits however admit an interesting behaviour: while it specialises to column-insertion RS for words on the one hand, it still specialises to the same special case of the BK involution instead of LS. Hence it seems that our construction is closer to the relation between BK and row-insertion RSK than to an interpolation between this relation and the one between column-insertion RSK and the LS involution.

\subsection{Outline of the paper}
The document is organized as follows. In \cref{sec:Schurs} we define Schur polynomials in two different ways, present the BK/LS and row/column-insertion RSK correspondences from the growth diagram perspective. In \cref{sec:infinity} we extend these notions to partitions whose first part is allowed to be $\infty$ and prove the equivalence of row-insertion RSK and BK as well as column-insertion RSK and LS in \cref{prop:RSK=BK} and \cref{prop:RSK=BK LS2}. \cref{sec:Macdonalds} contains the necessary background on Macdonald polynomials. In \cref{sec:equivalence} we prove our main result, \cref{thm:main}, by extending the equivalence of BK/LS and row/column RSK to the Macdonald polynomial setting under a mild assumption. Finally, in \cref{sec:k=1} we show that the assumptions on the lifts are feasible by constructing a special case of the BK lift explicitly and comparing it with the $\qrst$ for words.

\subsection*{Acknowledgments}
FSA wants to thank Gabriel Frieden for introducing him to growth diagrams and communicating the relation between row-insertion RSK and the BK involution.
FSA acknowledges the financial support from the Austrian Science  Fund (FWF) \href{https://dx.doi.org/10.55776/P36863}{doi:10.55776/P36863}.
JVP was partially supported by the Natural Sciences and Engineering Research Council of Canada (NSERC) through Discovery Grants RGPIN-2026-04714 and RGPIN-2021-02568.

\section{Schur polynomials, RSK and BK}\label{sec:Schurs}

\subsection{The Ups and Downs of Schur polynomials}\label{sec:U-D-Schurs}

\begin{figure}[t]
    \centering
    \begin{tikzpicture}
    \tyng(0,0,1,2,4,5)
    \draw[line width=1pt] (0,0) -- (.5,0) -- (.5,.5) -- (1,.5) -- (1,1) -- (2,1) -- (2,1.5) -- (2.5,1.5) -- (2.5,2) -- (0,2) -- (0,0);

    \begin{scope}[xshift=4cm]
    \Ywhite
    \tyng(0,0,5,4,2,1)
    \draw[line width=1pt] (0,0) -- (2.5,0) -- (2.5,.5) -- (2,.5) -- (2,1) -- (1,1) -- (1,1.5) -- (0.5,1.5) -- (0.5,2) -- (0,2) -- (0,0);
    \end{scope}

    \begin{scope}[xshift=10.5cm]
    \Ywhite
    \tyng(0,0,-5,-4,-2,-1)
    \draw[line width=1pt] (0,0) -- (-2.5,0) -- (-2.5,.5) -- (-2,.5) -- (-2,1) -- (-1,1) -- (-1,1.5) -- (-0.5,1.5) -- (-0.5,2) -- (0,2) -- (0,0);
    \end{scope}
    \end{tikzpicture}
    \caption{Three representations of the partition $\lambda = (5,4,2,1)$: English convention (left), French convention (middle), and Quebecois convention (right).}
    \label{fig:partition_conventions}
\end{figure}
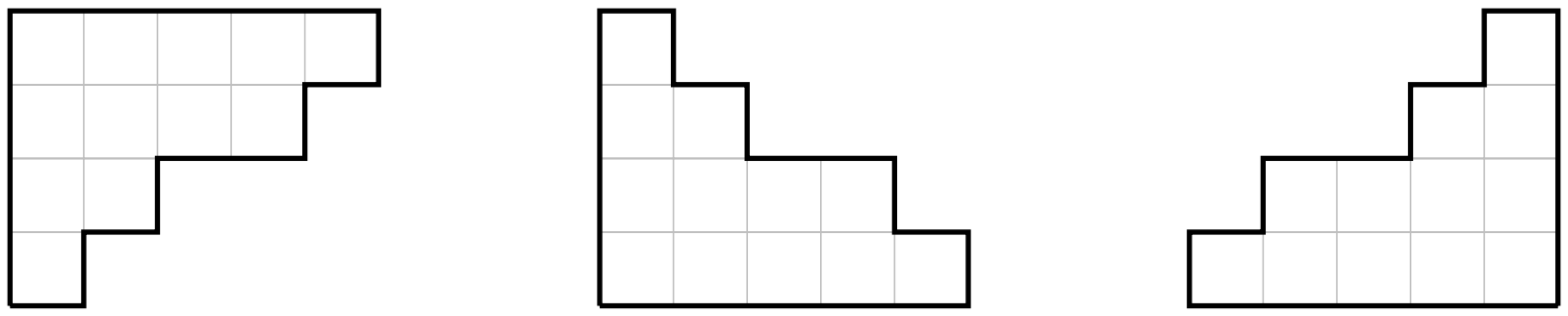

A \emph{partition} of a natural number $n$ is a sequence of numbers $\lambda_1\geq \lambda_2\geq\cdots\geq\lambda_\ell > 0$ such that $n = \lambda_1+ \lambda_2+\cdots+\lambda_\ell$. We refer to $\ell$ as the \emph{length} of the partition and $n = |\lambda|$ as its \emph{size}. The set of all partitions is denoted by $\mathbb{P}$. We represent the elements of $\mathbb{P}$ with an arrangement of boxes, referred to as \emph{cells}, that encode each of its parts in each level, and we call this diagrammatic representation the \emph{Young diagram} of the partition. The organisation and the position of the boxes depend on the convention, being English, French, or Quebecois respectively. 
 Partitions in English notation are depicted with boxes ordered from top to bottom, and left-justified; in French notation boxes are ordered from bottom to top and left-justified; in Quebecois notation boxes are ordered from bottom to top and right-justified; see \cref{fig:partition_conventions} for an explicit example. We will use French notation to describe the classical constructions starting in this section, while Quebecois notation will be useful to describe the formal probabilities in \cref{sec:k=1}. Then, until we specify it again, we assume the Young diagram of the partitions are drawn using the French convention, and we interchangeably refer to the partition $\lambda$ or to its diagram as the same object. \medskip

A \emph{semistandard Young tableaux} (SSYT) of shape $\lambda$ is a filling of the cells of $\lambda$ with positive integers such that the numbers weakly increase along the rows and strictly increase along columns. We denote the set of such fillings with $\SSYT(\lambda)$, and the set of such fillings where we restrict the values of the cells to be in the set $[n] := \{1,2,\ldots,n\}$ with $\SSYT(\lambda,n).$ The \emph{content} of a semistandard Young tableaux $T\in \SSYT(\lambda)$ is the vector that records the number of occurrences of the numbers in $T$. Explicitly, $c(T) = (c_1,c_2,\ldots)$ where $c_k$ is the number of cells of $\lambda$ where the value of its entry is $k$.

We define the sets of variables $\x_n = (x_1,x_2,\ldots,x_n)$ and $\x = (x_1,x_2,\ldots)$. The \emph{Schur polynomials} $s_\la$ were originally defined by Jacobi \cite{jacobi1841} while studying alternating and symmetric polynomials using the bialternant formula
\[
    s_\lambda(\x_n) = \frac{\det\left(x_i^{\lambda_j+n-j}\right)_{1\leq i,j\leq n}}{\det\left(x_i^{n-j}\right)_{1\leq i,j\leq n}}.
\]
Later on, Schur \cite{schur1901} realised that these polynomials correspond to the irreducible characters of the symmetric group. Afterwards, Littlewood and Richardson \cite{LittlewoodRichardson1934} introduced a formula for these polynomials in terms of semistandard Young tableaux. Since we are interested in studying the combinatorial properties of Schur polynomials, we follow this last definition. Namely, the \emph{Schur polynomial} is the generating function over semistandard Young tableaux of shape $\lambda$ and entries at most $n$, i.e., 
    \[
        s_\lambda(\x_n) = \sum_{T \in \SSYT(\lambda,n)}\x^{T}.
    \]
    where $\x^T = \prod_{i\geq 1} x_i^{c_i}$ with $c(T) = (c_1,c_2,\ldots)$. 

\begin{ex}\label{ex:Schur21-n3}
    Let $\lambda = (2,1)$ and $n=3$. The Schur polynomial with these parameters is 
    \[s_{(2,1)}(x_1,x_2,x_3) = x_1^2x_2 + x_1^2x_3 + x_1x_2^2 + 2x_1x_2x_3 + x_1x_3^2 + x_2^2x_3 + x_2x_3^2\]
    where the terms correspond to the set of tableaux shown next.
    \vspace{1em}
    \begin{center}
        \begin{tikzpicture}
            \Ylinecolour{black}
            \tyoung(0cm,0cm,11,2)
            \tyoung(1.75cm,0cm,11,3)
            \tyoung(3.5cm,0cm,12,2)
            \tyoung(5.25cm,0cm,12,3)
            \tyoung(7cm,0cm,13,2)
            \tyoung(8.75cm,0cm,13,3)
            \tyoung(10.5cm,0cm,22,3)
            \tyoung(12.25cm,0cm,23,3)
            \end{tikzpicture}        
    \end{center}
\end{ex}

Now we take a more algebraic perspective on the previous definition. For two partitions $\lambda$ and $\mu$, we write $\mu \subseteq \lambda$ if the diagram of $\mu$ is contained in the diagram of $\lambda$. This gives a partial order on the set $\mathbb{P}$. In fact, the meet $\lambda \cap \mu$ and join $\lambda \cup \mu$ of two partitions exist and are given by the intersection and union of their diagrams respectively, turning this partially ordered set into a lattice known as \emph{Young's lattice}. For $\mu\subseteq\lambda$, the Young diagram of the \emph{skew partition} $\lambda / \mu$ is obtained by deleting the cells from $\mu$ from the diagram of $\lambda$. We say that $\lambda/\mu$ is a \emph{horizontal strip}, and denote it by $\mu \prec \lambda$, if the diagram has at most one cell in each column. 
Observe that each semistandard Young tableaux $T\in \SSYT(\lambda,n)$ corresponds to a sequence of partitions in which adjacent pairs form horizontal strips. Indeed, we have
\begin{equation}
\label{eq:flag of partitions}
 \emptyset = T^{(0)} \prec T^{(1)} \prec  \cdots \prec T^{(n-1)} \prec T^{(n)} = \lambda ,
\end{equation}
where $T^{(i)}$ is the shape of the subtableaux of $T$ with entries at most $i$.
Let $\mathbb{Y}$ be the $\mathbb{Q}$-vector space with basis $\mathbb{P}$, and consider $\mathbb{Y}\llbracket\x_n\rrbracket$ as a $\mathbb{Q}\llbracket\x_n\rrbracket$-module, where the notation $\mathbb{X}\llbracket\x_n\rrbracket$ stands for the ring of formal power series with coefficients in $\mathbb{X}$ and variables $\x_n=(x_1,\ldots,x_n)$.
The \emph{up operator} $U_x$ and the \emph{down operator} $D_y$ are $\mathbb{Q}\llbracket x,y\rrbracket$-linear operators on $\mathbb{Y}\llbracket x,y\rrbracket$ defined by 
\[
U_x\,\lambda = \sum_{\nu \succ \lambda} x^{|\nu / \lambda|} \nu, \qquad \qquad D_y\,\lambda = \sum_{\mu \prec \la} y^{|\lambda / \mu|} \mu ,
\]
for a partition $\lambda\in\mathbb{P}$ and linearly extended to $\mathbb{Y}\llbracket x,y\rrbracket$.
From the previous observations about semistandard Young tableaux viewed as sequences of partitions \eqref{eq:flag of partitions}, we obtain an alternative formula for the Schur polynomials as follows. Define the inner product $\langle\cdot,\cdot\rangle$ on $\mathbb{Y}$ by $\langle\lambda,\mu\rangle = \delta_{\lambda\mu}$ for all $\lambda,\mu\in\mathbb{P}$ and extended bilinearly to $\mathbb{Y}\llbracket x,y\rrbracket \times \mathbb{Y}$. Then we can rewrite the combinatorial definition of the Schur polynomials as
\begin{equation}\label{eq:schurs-up-down-def}
    s_\lambda(\x_n) = \langle U_{x_n}\cdots U_{x_1}\emptyset \,,\, \lambda \rangle = \langle D_{x_1}\cdots D_{x_n} \lambda\,,\,\emptyset \rangle.
\end{equation}

\begin{ex}
    Once again, consider $\lambda = (2,1)$ and $n=3$ as in \cref{ex:Schur21-n3} and compute $s_{(2,1)}(\x_3)$ using up operators. To ease the notation, we use dots $\cdots$ for terms that cannot appear in the final expression of $s_{(2,1)}(\x_3)$. 
\begin{multline*}
\Yboxdim{0.35cm}
U_{x_3}U_{x_2}U_{x_1}\emptyset =
U_{x_3}U_{x_2} \left( 
\emptyset + x_1\cdot \yng(1) + x_1^2\cdot \yng(2) + \cdots
\right) \\
\Yboxdim{0.35cm}
= U_{x_3} \left(  \cdots + (x_1+x_2) \cdot \yng(1) + (x_1^2+x_1 x_2+x_2^2) \cdot \yng(2) + x_1x_2 \cdot \yng(1,1) + (x_1^2x_2+x_1x_2^2) \cdot \yng(2,1) + \cdots
\right)
\\ \Yboxdim{0.35cm} =
\cdots + (x_1x_3^2 + x_2x_3^3 + x_1^2x_3 + x_2^2x_3 + 2x_1x_2x_3 + x_1x_2^2 + x_1^2x_2)  \cdot \yng(2,1) + \cdots .
\end{multline*}     
Hence, after rearranging the terms and computing the inner product with $\lambda = (2,1)$, we obtain the same expression as in the previous example.
\end{ex}

The up and down operators satisfy certain commutation relations that we explore combinatorially in the next two subsections. 

\subsection{Bender--Knuth and Lascoux--Schützenberger}\label{sec:BK-LS}

In terms of \eqref{eq:schurs-up-down-def}, the fact that Schur polynomials are symmetric can be deduced from the following commutation relations for the up or down operators:
\begin{equation}
    \label{eq:comm_rels_up_down}
    U_{x}U_y = U_yU_x, \qquad  \qquad D_xD_y = D_yD_x.
\end{equation}
We focus on the commutativity of the up operators for the rest of the section. A combinatorial proof of this condition can be found by counting how many times we obtain a partition $\nu$ when applying $U_xU_y$ and $U_yU_x$ to a partition $\mu$. Explicitly, notice that the actions of $U_xU_y$ and $U_yU_x$ on a partition $\mu$ are given by 
\begin{align*}
    U_xU_y \,\mu &= U_x \sum_{\lambda\succ\mu} y^{|\lambda/\mu|}\,\lambda = \sum_{\lambda\succ\mu} y^{|\lambda/\mu|}U_x\,\lambda = \sum_{\lambda\succ\mu}  \sum_{\nu \succ \lambda} y^{|\lambda/\mu|}x^{|\nu/\lambda|} \,\nu,
\\
    U_yU_x \,\mu &= U_y \sum_{\rho\succ\mu} x^{|\rho/\mu|}\,\rho = \sum_{\rho\succ\mu} x^{|\rho/\mu|}U_y\,\rho = \sum_{\rho\succ\mu}  \sum_{\nu \succ \rho} x^{|\rho/\mu|}y^{|\nu/\rho|} \,\nu.
\end{align*}
By comparing the powers of $x$ and $y$ in the previous equations, we realise that a combinatorial proof of the commutation of the up operator is equivalent to finding a bijection between the sets $\{\lambda\;:\; \mu\prec\lambda\prec\nu \; , \; |\lambda/\mu| = k\}$ and $\{\rho\;:\; \mu\prec\rho\prec\nu \; , \; |\nu/\rho| = k\}$. Before formulating these bijections, we introduce notation which becomes particularly useful in the later sections.\medskip

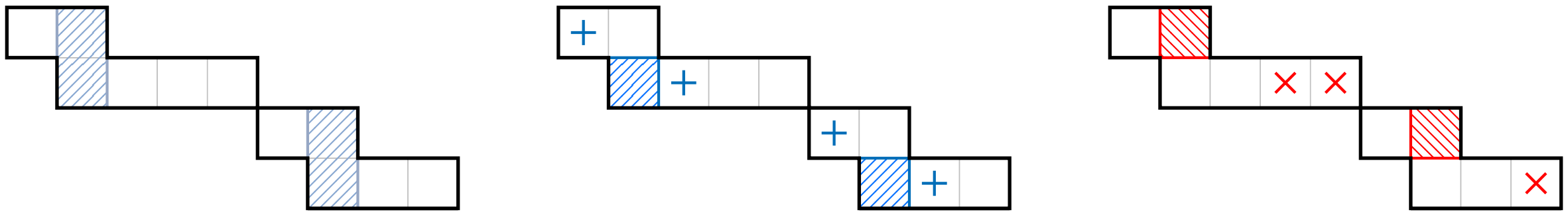
\begin{figure}
\begin{tikzpicture}
\tgyoung(0cm,0cm,::::::;;;,:::::;;,:;;;;,;;)
\draw[thick, NavyBlue!30!lightgray, pattern=north east lines, pattern color=NavyBlue!30!lightgray] (0.5,2) rectangle (1,1);
\draw[thick, NavyBlue!30!lightgray, pattern=north east lines, pattern color=NavyBlue!30!lightgray] (3.5,1) rectangle (3,0);
\draw[line width=1pt] (4.5,0) -- (3,0) -- (3,.5) -- (2.5,.5) -- (2.5,1) -- (.5,1) -- (.5,1.5) -- (0,1.5) -- (0,2) -- (1,2) -- (1,1.5) -- (2.5,1.5) -- (2.5,1) -- (3.5,1) -- (3.5,.5) -- (4.5,.5) -- (4.5,0) -- (3,0);

\begin{scope}[xshift=5.5cm]
\tgyoung(0cm,0cm,::::::;;;,:::::;;,:;;;;,;;)
\add{8}{1}
\add{6}{2}
\add{3}{3}
\add{1}{4}
\draw[thick, NavyBlue, pattern=north east lines, pattern color=NavyBlue] (0.5,1.5) rectangle (1,1);
\draw[thick, NavyBlue, pattern=north east lines, pattern color=NavyBlue] (3.5,.5) rectangle (3,0);
\draw[line width=1pt] (4.5,0) -- (3,0) -- (3,.5) -- (2.5,.5) -- (2.5,1) -- (.5,1) -- (.5,1.5) -- (0,1.5) -- (0,2) -- (1,2) -- (1,1.5) -- (2.5,1.5) -- (2.5,1) -- (3.5,1) -- (3.5,.5) -- (4.5,.5) -- (4.5,0) -- (3,0);
\end{scope}

\begin{scope}[xshift=11cm]
\tgyoung(0cm,0cm,::::::;;;,:::::;;,:;;;;,;;)
\remove{9}{1}
\remove{5}{3}
\remove{4}{3}
\draw[thick, red, pattern=north west lines, pattern color=red] (0.5,1.5) rectangle (1,2);
\draw[thick, red, pattern=north west lines, pattern color=red] (3.5,.5) rectangle (3,1);
\draw[line width=1pt] (4.5,0) -- (3,0) -- (3,.5) -- (2.5,.5) -- (2.5,1) -- (.5,1) -- (.5,1.5) -- (0,1.5) -- (0,2) -- (1,2) -- (1,1.5) -- (2.5,1.5) -- (2.5,1) -- (3.5,1) -- (3.5,.5) -- (4.5,.5) -- (4.5,0) -- (3,0);
\end{scope}
\end{tikzpicture}
\caption{\label{fig:conventions} On the left, the skew shape $\nu/\mu=(9,7,5,2)/(6,5,1)$ where fixed cells are shaded in light gray. In the middle, the partition $(8,6,3,1)$ represented graphically as an element of $\mathcal{S}^{\BK}(\mu,\nu,4)$: cells in $\lap/\mu$ are shaded and cells in $(8,6,3,1)/\lap$ are marked by a + symbol. On the right, the same partition represented as an element of $\mathcal{R}^{\BK}(\mu,\nu,3)$: now cells in $\nu/\rhom$ are shaded and the cells in $\rhom/(8,6,3,1)$ are marked by an $\times$ symbol.}	
\end{figure}

Let $\mu$, $\lambda$, $\rho$, and $\nu$ be partitions such that $\mu \prec \lambda, \rho \prec \nu$.
We say that a cell in the skew diagram $\nu/\mu$ is \emph{free} if it is the only cell in its column, and it is \emph{fixed} otherwise. We also say a column is fixed if it contains fixed cells. Compare to \cref{fig:conventions} for an example. Note that each $\la,\rho$ must contain exactly one fixed cell in each fixed column, while free cells have no constraints. Define $\lap$ to be the partition satisfying $\mu \prec \lap \prec \nu$ and containing no free cell. Also define $\rhom$ to be the partition satisfying $\mu \prec \rhom \prec \nu$ and having all free cells. With these partitions we note that $|\lap / \mu| = |\nu / \rhom|$ is equal to the number of fixed columns. Furthermore, each $\la$ as above satisfies $\lap \subseteq \la$ and $\la/\lap$ contains only free cells.  Similarly, each $\rho$ as above satisfies $\rho \subseteq \rhom$ and $\rhom/\rho$ contains only free cells.

The previous discussion motivates the next definition. 
    Let $\mu \subseteq \nu$ be fixed partitions and let $k\in\mathbb{N}$. Define the sets\footnote{Note that we use the letter $\mc{R}$ as partitions correspond to free cells being \textit{removed} from $\rhom$ as described later, and $\mc{S}$ as partitions correspond to free cells being \textit{supplemented} to $\lap$.} 
    \begin{align}
        \mathcal{S}^{\BK}(\mu,\nu,k) &= \{\lambda\;:\; \mu\prec\lambda\prec\nu \; , \; \lambda/\mu \text{ has }k\text{ free cells}\}, \\
        \mathcal{R}^{\BK}(\mu,\nu,k) &= \{\rho\;:\; \mu\prec\rho\prec\nu \; , \; \nu/\rho \text{ has }k\text{ free cells}\}.
    \end{align}
Note that $\lap$ and $\rhom$ are the unique elements in $  \mathcal{S}^{\BK}(\mu,\nu,0)$ and $\mathcal{S}^{\BK}(\mu,\nu,0)$ respectively.  The above considerations imply that each $\la \in \mathcal{S}^{\BK}(\mu,\nu,k)$ is uniquely determined by the $k$ free cells contained in $\la$, i.e., the cells in $\la/\lap$ and analogously each $\rho \in \mathcal{R}^{\BK}(\mu,\nu,k)$ is uniquely determined by the $k$ free cells not contained in $\rho$, i.e., the cells in $\rhom/\rho$.
    
In the following subsections we present two bijections between the sets $\mathcal{S}^{\BK}(\mu,\nu,k)$ and $\mathcal{R}^{\BK}(\mu,\nu,k)$ that yield the commutativity of the up operators, and are connected to known combinatorial bijections for semistandard Young tableaux.

\subsubsection{Bender--Knuth}
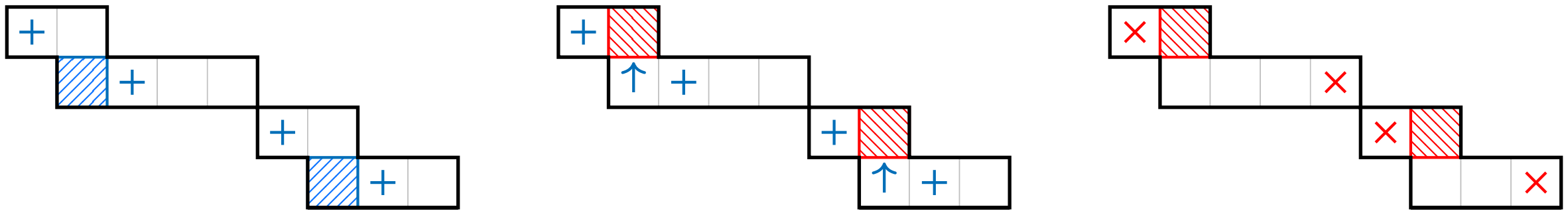
\begin{figure}[h]
\begin{tikzpicture}
\tgyoung(0cm,0cm,::::::;;;,:::::;;,:;;;;,;;)
\add{8}{1}
\add{6}{2}
\add{3}{3}
\add{1}{4}
\draw[thick, NavyBlue, pattern=north east lines, pattern color=NavyBlue] (0.5,1.5) rectangle (1,1);
\draw[thick, NavyBlue, pattern=north east lines, pattern color=NavyBlue] (3.5,.5) rectangle (3,0);
\draw[line width=1pt] (4.5,0) -- (3,0) -- (3,.5) -- (2.5,.5) -- (2.5,1) -- (.5,1) -- (.5,1.5) -- (0,1.5) -- (0,2) -- (1,2) -- (1,1.5) -- (2.5,1.5) -- (2.5,1) -- (3.5,1) -- (3.5,.5) -- (4.5,.5) -- (4.5,0) -- (3,0);

\begin{scope}[xshift=5.5cm]
\tgyoung(0cm,0cm,::::::;;;,:::::;;,:;;;;,;;)
\add{8}{1}
\add{6}{2}
\add{3}{3}
\add{1}{4}
\draw[thick, red, pattern=north west lines, pattern color=red] (0.5,1.5) rectangle (1,2);
\draw[thick, red, pattern=north west lines, pattern color=red] (3.5,.5) rectangle (3,1);
\draw[line width=1pt] (4.5,0) -- (3,0) -- (3,.5) -- (2.5,.5) -- (2.5,1) -- (.5,1) -- (.5,1.5) -- (0,1.5) -- (0,2) -- (1,2) -- (1,1.5) -- (2.5,1.5) -- (2.5,1) -- (3.5,1) -- (3.5,.5) -- (4.5,.5) -- (4.5,0) -- (3,0);
\draw[->, thick, NavyBlue] (.75,1.15) -- (.75,1.45); 
\draw[->, thick, NavyBlue] (3.25,.15) -- (3.25,.45); 
\end{scope}

\begin{scope}[xshift=11cm]
\tgyoung(0cm,0cm,::::::;;;,:::::;;,:;;;;,;;)
\remove{9}{1}
\remove{6}{2}
\remove{5}{3}
\remove{1}{4}
\draw[thick, red, pattern=north west lines, pattern color=red] (0.5,1.5) rectangle (1,2);
\draw[thick, red, pattern=north west lines, pattern color=red] (3.5,.5) rectangle (3,1);
\draw[line width=1pt] (4.5,0) -- (3,0) -- (3,.5) -- (2.5,.5) -- (2.5,1) -- (.5,1) -- (.5,1.5) -- (0,1.5) -- (0,2) -- (1,2) -- (1,1.5) -- (2.5,1.5) -- (2.5,1) -- (3.5,1) -- (3.5,.5) -- (4.5,.5) -- (4.5,0) -- (3,0);
\end{scope}

\end{tikzpicture}
\caption{\label{fig:example of BK} On the left, the partition $\la=(8,6,3,1) \in \mathcal{S}^{\BK}(\mu,\nu,4)$. In the middle, we applied (\texttt{BK1}) to $\la$. On the right, the resulting partition $\rho \in \mathcal{R}^{\BK}(\mu,\nu,4)$ after applying (\texttt{BK2}). Note that we used the same colouring convention as in \cref{fig:conventions}.}
\end{figure}

We describe the \emph{Bender--Knuth correspondence} 
\[
\BK_{\mu,\nu,k}\colon \mathcal{S}^{\BK}(\mu,\nu,k) \to \mathcal{R}^{\BK}(\mu,\nu,k)
\]
 as a sliding algorithm of the free cells representing the partitions. For $\lambda \in \mathcal{S}^{\BK}(\mu,\nu,k)$, we compute $\BK_{\mu,\nu,k}(\lambda)$ by performing the following steps.
\begin{enumerate}
    \item[(\texttt{BK1})] Move each fixed cell  in $\lambda$ to the cell directly above.
    \item[(\texttt{BK2})]  Move the free cells maximally right in their corresponding rows.  
\end{enumerate}
Compare to \cref{fig:example of BK} for an example.
This is indeed a bijection since the process we just described is invertible. The fixed cells from $\lambda$ become the fixed cells of $\rho$ and the sliding of the free cells can be reversed.

The $i$th classical Bender--Knuth involution maps a semistandard Young tableaux $T$ of shape $\lambda$ and content $\alpha = c(T)$ to a tableaux $T'$ of the same shape and with content $c(T') = s_i\alpha = (\ldots,\alpha_{i-1},\alpha_{i+1},\alpha_{i},\alpha_{i+2},\ldots)$. We can recover this involution from the sliding procedure defined before by setting $\mu$, $\lambda$, and $\nu$ as the shapes of $T^{(i-1)}$, $T^{(i)}$, and $T^{(i+1)}$, respectively and define $T^\prime$ as the SSYT by replacing $T^{(i)}$ with $\rho$, i.e., the outcome of the sliding operation.\medskip

\subsubsection{Lascoux--Sch\"utzenberger}

Similar to the previous section, we describe the \emph{Lascoux--Sch\"utzenberger correspondence} 
\[\LS_{\mu,\nu,k}\colon \mathcal{S}^{\BK}(\mu,\nu,k) \to \mathcal{R}^{\BK}(\mu,\nu,k)\] as an algorithm acting on the cells representing the partitions. In contrast to the Bender--Knuth description, this one is not a sliding algorithm. For a skew shape $\nu/\mu$, the reverse reading order is to go through the rows from bottom to top and in each row from right to left.
For $\lambda \in \mathcal{S}^{\BK}(\mu,\nu,k)$, we compute $\LS_{\mu,\nu,k}(\lambda)$ by performing the following steps; analogously to the Bender--Knuth correspondence, fixed cells have to be moved one step up and it therefore suffices to describe the algorithm just for free cells.
\begin{enumerate}
    \item[(\texttt{LS1})]   Go through the free cells of $\nu/\mu$ in reverse reading order and pair each free cell in $\la/\mu$ with the closest free unpaired cell in $\nu/\la$ thereafter if possible.
    \item[(\texttt{LS2})]   Move the paired cells to occupy their paired spot above them and the remaining unpaired free cells of $\lambda/\mu$ to occupy the south-east most free cells of $\nu/\mu$ while avoiding cells that were part of the pairing from Step (\texttt{LS1}).
\end{enumerate}
It is not difficult to see that after the first step, $\nu/\mu$ restricted to the unpaired free cells consists of a single block of cells in $\la$ at the top left followed by a single block of cells not in $\la$, compare for example to \cite[Section 2]{RemmelShimozono98}.
Denote by $\rho$ the result of the above algorithm. For the inverse of the LS correspondence, we perform the steps described next.
\begin{enumerate}
\item[(\texttt{LS${}^{-1}$1})] Go through the free cells of $\nu/\mu$ in reading order (i.e., from top to bottom and left to right in each row) and pair each free cell in $\rho/\mu$ with the closest unpaired free cell in $\nu/\rho$ appearing before if possible.
\item[(\texttt{LS${}^{-1}$2})] Move the paired cells in $\nu/\rho$ to occupy their paired spots in $\rho$ and move the remaining unpaired free cells of $\nu/\rho$ to occupy the north-east most free cells in $\nu/\mu$ while avoiding cells that were part of the pairing from Step (\texttt{LS${}^{-1}$1}).
\end{enumerate}

\begin{figure}
\begin{tikzpicture}
\tgyoung(0cm,0cm,::::::;;;,:::::;;,:;;;;,;;)
\add{8}{1}
\add{6}{2}
\add{3}{3}
\add{1}{4}
\draw[thick, NavyBlue, pattern=north east lines, pattern color=NavyBlue] (0.5,1.5) rectangle (1,1);
\draw[thick, NavyBlue, pattern=north east lines, pattern color=NavyBlue] (3.5,.5) rectangle (3,0);
\draw[line width=1pt] (4.5,0) -- (3,0) -- (3,.5) -- (2.5,.5) -- (2.5,1) -- (.5,1) -- (.5,1.5) -- (0,1.5) -- (0,2) -- (1,2) -- (1,1.5) -- (2.5,1.5) -- (2.5,1) -- (3.5,1) -- (3.5,.5) -- (4.5,.5) -- (4.5,0) -- (3,0);
\draw[->, thick, NavyBlue] (3.75,.5) to[out=90,in=45,looseness=1.75] (2.25,1.25); 
\draw[->, thick, NavyBlue] (2.75,1) to[out=90,in=45,looseness=2.3] (1.75,1.25);

\begin{scope}[xshift=5.5cm]
\tgyoung(0cm,0cm,::::::;;;,:::::;;,:;;;;,;;)
\remove{4}{3}
\remove{5}{3}
\add{3}{3}
\add{1}{4}
\draw[thick, red, pattern=north west lines, pattern color=red] (0.5,1.5) rectangle (1,2);
\draw[thick, red, pattern=north west lines, pattern color=red] (3.5,.5) rectangle (3,1);
\draw[line width=1pt] (4.5,0) -- (3,0) -- (3,.5) -- (2.5,.5) -- (2.5,1) -- (.5,1) -- (.5,1.5) -- (0,1.5) -- (0,2) -- (1,2) -- (1,1.5) -- (2.5,1.5) -- (2.5,1) -- (3.5,1) -- (3.5,.5) -- (4.5,.5) -- (4.5,0) -- (3,0);
\draw[->, thick, NavyBlue] (3.75,.25) to[out=90,in=45,looseness=1.5] (2.4,1.6); 
\draw[->, thick, NavyBlue] (2.75,.75) to[out=90,in=45,looseness=2] (2,1.6); 
\draw[->, thick, red] (1.25,1) to[out=270,in=225,looseness=1.1] (4.25,.25); 
\draw[->, thick, red] (.25,1.5) to[out=270,in=245,looseness=2] (1.1,.9); 
\end{scope}

\begin{scope}[xshift=11cm]
\tgyoung(0cm,0cm,::::::;;;,:::::;;,:;;;;,;;)
\remove{4}{3}
\remove{5}{3}
\remove{3}{3}
\remove{9}{1}
\draw[thick, red, pattern=north west lines, pattern color=red] (0.5,1.5) rectangle (1,2);
\draw[thick, red, pattern=north west lines, pattern color=red] (3.5,.5) rectangle (3,1);
\draw[line width=1pt] (4.5,0) -- (3,0) -- (3,.5) -- (2.5,.5) -- (2.5,1) -- (.5,1) -- (.5,1.5) -- (0,1.5) -- (0,2) -- (1,2) -- (1,1.5) -- (2.5,1.5) -- (2.5,1) -- (3.5,1) -- (3.5,.5) -- (4.5,.5) -- (4.5,0) -- (3,0);
\draw[->, thick, red] (1.25,1) to[out=270,in=245,looseness=.9] (4.15,-.1); 
\draw[->, thick, red] (.25,1.5) to[out=270,in=245,looseness=2] (1.1,.9); 
\end{scope}

\end{tikzpicture}
\caption{\label{fig:example of LS} On the left, the partition $(8,6,3,1) \in \mathcal{S}^{\BK}(\mu,\nu,4)$ with blue arrows indicate the pairing of the step (\texttt{LS${}^{-1}$1}). In the middle, the fixed cells moved up, the paired cells moved according to step (\texttt{LS${}^{-1}$2}) and the red arrows indicate the move of the unpaired free cells in step (\texttt{LS${}^{-1}$2}). On the right, the resulting partition $\rho \in \mathcal{R}^{\BK}(\mu,\nu,4)$ after applying (\texttt{LS${}^{-1}$2}). Note that we used the same colouring convention as in \cref{fig:conventions}.}
\end{figure}
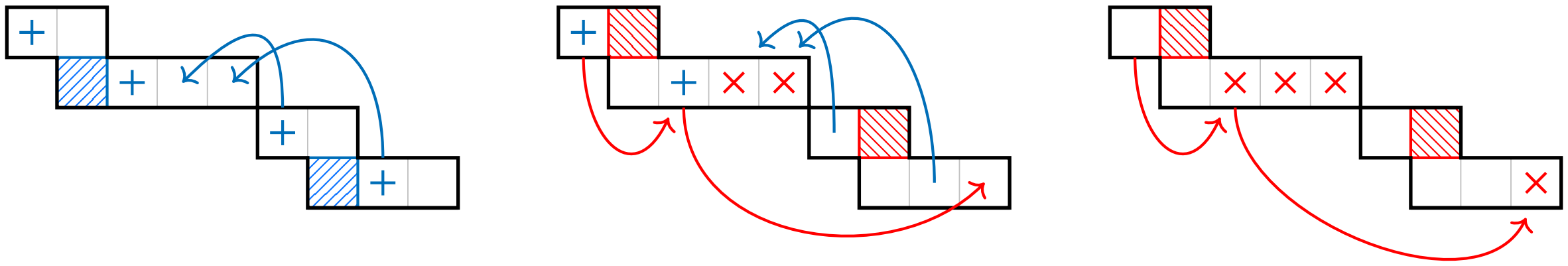

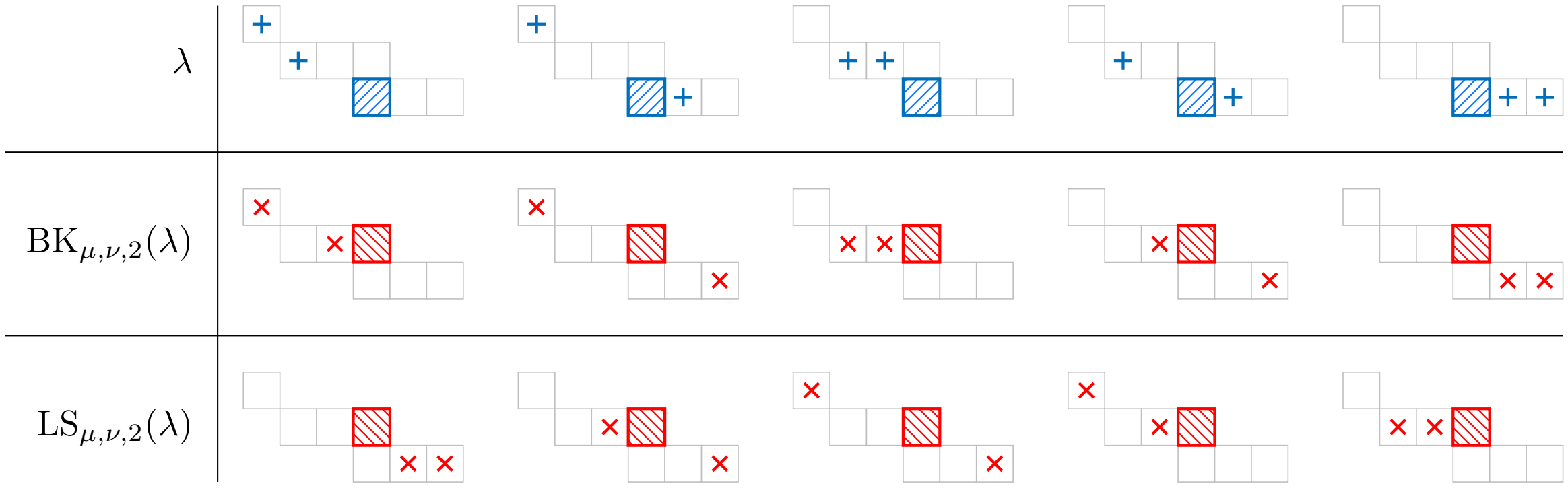
\begin{figure}
\begin{center}
\begin{tikzpicture}[scale=.72]

\node at (-.5,.75)[left] {\small{$\la$}}; 	
\tgyoung(0cm,0cm,:::;;;,:;;;,;)
\draw[thick, NavyBlue, pattern=north east lines, pattern color=NavyBlue] (1.5,.5) rectangle (2,0);
\add{1}{3}
\add{2}{2}

\begin{scope}[xshift=3.75cm]
\tgyoung(0cm,0cm,:::;;;,:;;;,;)
\draw[thick, NavyBlue, pattern=north east lines, pattern color=NavyBlue] (1.5,.5) rectangle (2,0);
\add{1}{3}
\add{5}{1}
\end{scope}

\begin{scope}[xshift=7.5cm]
\tgyoung(0cm,0cm,:::;;;,:;;;,;)
\draw[thick, NavyBlue, pattern=north east lines, pattern color=NavyBlue] (1.5,.5) rectangle (2,0);
\add{2}{2}
\add{3}{2}
\end{scope}

\begin{scope}[xshift=11.25cm]
\tgyoung(0cm,0cm,:::;;;,:;;;,;)
\draw[thick, NavyBlue, pattern=north east lines, pattern color=NavyBlue] (1.5,.5) rectangle (2,0);
\add{2}{2}
\add{5}{1}
\end{scope}

\begin{scope}[xshift=15cm]
\tgyoung(0cm,0cm,:::;;;,:;;;,;)
\draw[thick, NavyBlue, pattern=north east lines, pattern color=NavyBlue] (1.5,.5) rectangle (2,0);
\add{5}{1}
\add{6}{1}
\end{scope}

\begin{scope}[yshift=-2.5cm]	
\node at (-.5,.75)[left] {\small{$\BK_{\mu,\nu,2}(\la)$}};
\tgyoung(0cm,0cm,:::;;;,:;;;,;)
\draw[thick, red, pattern=north west lines, pattern color=red] (1.5,.5) rectangle (2,1);
\remove{1}{3}
\remove{3}{2}

\begin{scope}[xshift=3.75cm]
\tgyoung(0cm,0cm,:::;;;,:;;;,;)
\draw[thick, red, pattern=north west lines, pattern color=red] (1.5,.5) rectangle (2,1);
\remove{1}{3}
\remove{6}{1}
\end{scope}

\begin{scope}[xshift=7.5cm]
\tgyoung(0cm,0cm,:::;;;,:;;;,;)
\draw[thick, red, pattern=north west lines, pattern color=red] (1.5,.5) rectangle (2,1);
\remove{2}{2}
\remove{3}{2}
\end{scope}

\begin{scope}[xshift=11.25cm]
\tgyoung(0cm,0cm,:::;;;,:;;;,;)
\draw[thick, red, pattern=north west lines, pattern color=red] (1.5,.5) rectangle (2,1);
\remove{3}{2}
\remove{6}{1}
\end{scope}

\begin{scope}[xshift=15cm]
\tgyoung(0cm,0cm,:::;;;,:;;;,;)
\draw[thick, red, pattern=north west lines, pattern color=red] (1.5,.5) rectangle (2,1);
\remove{5}{1}
\remove{6}{1}
\end{scope}
\end{scope}

\begin{scope}[yshift=-5cm]	
\node at (-.5,.75)[left] {\small{$\LS_{\mu,\nu,2}(\la)$}};
\tgyoung(0cm,0cm,:::;;;,:;;;,;)
\draw[thick, red, pattern=north west lines, pattern color=red] (1.5,.5) rectangle (2,1);
\remove{5}{1}
\remove{6}{1}

\begin{scope}[xshift=3.75cm]
\tgyoung(0cm,0cm,:::;;;,:;;;,;)
\draw[thick, red, pattern=north west lines, pattern color=red] (1.5,.5) rectangle (2,1);
\remove{3}{2}
\remove{6}{1}
\end{scope}

\begin{scope}[xshift=7.5cm]
\tgyoung(0cm,0cm,:::;;;,:;;;,;)
\draw[thick, red, pattern=north west lines, pattern color=red] (1.5,.5) rectangle (2,1);
\remove{1}{3}
\remove{6}{1}
\end{scope}

\begin{scope}[xshift=11.25cm]
\tgyoung(0cm,0cm,:::;;;,:;;;,;)
\draw[thick, red, pattern=north west lines, pattern color=red] (1.5,.5) rectangle (2,1);
\remove{1}{3}
\remove{3}{2}
\end{scope}

\begin{scope}[xshift=15cm]
\tgyoung(0cm,0cm,:::;;;,:;;;,;)
\draw[thick, red, pattern=north west lines, pattern color=red] (1.5,.5) rectangle (2,1);
\remove{2}{2}
\remove{3}{2}
\end{scope}
\end{scope}

\draw (-3.25,-.5) -- (18,-.5);
\draw (-3.25,-3) -- (18,-3);
\draw (-.35,1.5) -- (-.35,-5);
\end{tikzpicture}
\caption{\label{fig:comparison BK and LS} For $\mu=(3,1)$ and $\nu=(6,4,1)$ a comparison between the maps $\BK_{\mu,\nu,2}$ and  $\LS_{\mu,\nu,2}$.}
\end{center}
\end{figure}

The $i$th classical Lascoux-Sch\"utzenberger involution coincides with the crystal reflection of the tableaux $T$ and it can be computed using evacuation \cite{BumpSchilling17}. By taking $\mu$, $\lambda$, and $\nu$ as the shapes of $T^{(i-1)}$, $T^{(i)}$, and $T^{(i+1)}$ as before, the procedure described above is just a reinterpretation of the parenthesis matching algorithm and the subsequent reflection in the reading word of the tableaux. 
In order to compare the differences of the two algorithms, see \cref{fig:comparison BK and LS}.

\begin{rem}
It is worth mentioning that both bijections can be interpreted as local growth rules for a diamond as shown next. Beside the analogy and connection to growth diagrams in the RSK setting, which will be mentioned in the next section, this allows one to realise or define algorithms such as jeu de taquin in a graphical way using such a diamond as a basic building block, compare for example to \cite[Section A 1.2]{Stanley99}.
\begin{center}
\begin{tikzpicture}
\node at (0,2) {$\mu$};
\node at (0,0) {$\nu$};

\node at (-1,1) {$\la$};
\node at (-.5,1.5) {\rotatebox{45}{$\succ$}};
\node at (-.5,.5) {\rotatebox{-45}{$\prec$}};

\node at (1,1) {$\rho$};
\node at (.5,.5) {\rotatebox{45}{$\succ$}};
\node at (.5,1.5) {\rotatebox{-45}{$\prec$}};

\draw[|->, thick] (-.5,1) -- (.5,1);
\end{tikzpicture}
\end{center}
\end{rem}

\subsection{Row and column insertion}\label{sec:RSK-row-col}
It is a well-known fact that the Schur polynomials satisfy the \emph{Cauchy identity}
\[
\sum_{\lambda} s_\lambda(\x_n)s_\lambda(\y_m) = \prod_{\substack{1\leq i \leq n\\1\leq j\leq m}} \frac{1}{1-x_iy_j},
\] 
and, more generally, the \emph{skew Cauchy identity} for fixed partitions $\lambda$ and $\rho$
\begin{equation}
\label{eq:skew cauchy}
\sum_{\nu} s_{\nu/\rho}(\x_n)s_{\nu/\la}(\y_m) = \prod_{\substack{1\leq i \leq n\\1\leq j\leq m}} \frac{1}{1-x_iy_j}\sum_{\mu} s_{\la/\mu}(\x_n)s_{\rho/\mu}(\y_m). 
\end{equation}
In terms of the up and down operators, \eqref{eq:skew cauchy} is equivalent to the commutation relation 
\begin{equation}
    \label{eq:comm_rel_up_down-down_up}
    D_yU_x = \frac{1}{1-xy}U_xD_y.
\end{equation}
This can be seen by computing the inner product $\langle D_{y_m}\ldots D_{y_1}U_{x_n}\ldots U_{x_1}\rho,\la \rangle$ in two different ways; for more details compare for example to \cite[Section 2.2]{SchreierAigner26}.
A combinatorial proof of \eqref{eq:comm_rel_up_down-down_up} can be found by counting how many times a partition $\lambda$ is obtained when applying both sides of \eqref{eq:comm_rel_up_down-down_up} to a partition $\rho$. Explicitly, notice that 
\begin{equation}
    D_yU_x\, \rho = D_y \,\sum_{\nu \succ \rho} x^{|\nu / \rho|} \nu = \sum_{\nu \succ \rho} x^{|\nu / \rho|} D_y\,\nu = \sum_{\nu \succ \rho} \sum_{\la \prec \nu} x^{|\nu / \rho|} y^{|\nu / \lambda|} \lambda,
\end{equation}
and
\begin{multline}
    \frac{1}{1-xy}U_xD_y\,\rho = \frac{1}{1-xy}U_x \, \sum_{\mu \prec \rho} y^{|\rho / \mu|} \mu = \frac{1}{1-xy}\sum_{\mu \prec \rho} y^{|\rho / \mu|} U_x \,\mu \\
     = \frac{1}{1-xy}\sum_{\mu \prec \rho}\sum_{\lambda \succ \mu} y^{|\rho / \mu|}  x^{|\lambda / \mu|} \lambda = \sum_{\mu \prec \rho}\sum_{\lambda \succ \mu} \sum_{j=0}^{\infty} y^{|\rho / \mu|+j}  x^{|\lambda / \mu|+j} \lambda.
\end{multline}
Comparing the powers of $x$ and $y$ in the previous equation we see that a combinatorial proof of \eqref{eq:comm_rel_up_down-down_up} is equivalent to finding a bijection between the sets $\{\nu\;:\; \lambda\prec\nu\succ\rho \; , \; |\nu/\rho| = k\}$ and $\bigcup_{0\leq i \leq k}\{\mu\;:\; \lambda\succ\mu\prec\rho \; , \; |\lambda/\mu| = k\}$. As in the case of Bender--Knuth, we use a slightly different formulation of these sets to simplify the formulas in later sections.

Let $\lambda$ and $\rho$ be partitions. Note that $|\lambda / (\lambda \cap \rho)| = |(\lambda \cup \rho) / \rho|$. Now, for $\mu$, $\nu$ partitions satisfying $\lambda\succ\mu\prec\rho$ and $\lambda\prec\nu\succ\rho$, we have that $|\lambda/\mu| = |\lambda/(\lambda\cap\rho)|+|(\lambda\cap\rho)/\mu|$ and also $|\nu/\rho| = |\nu/(\lambda\cup\rho)| + |(\lambda\cup\rho)/\rho|$. Hence, we can restrict ourselves to the following sets.
Let $\lambda$ and $\rho$ be fixed partitions and let $k\in\mathbb{N}$. Define the sets\footnote{Analogously to before, partitions in $\mc{R}$ are connected to \textit{removable} cells as described later, and partitions in $\mc{S}$ to \textit{supplementable} (addable) cells.} 
    \begin{align}
        \mathcal{S}^{\RSK}(\lambda,\rho,k) &= \{\nu\;:\; \lambda\prec\nu\succ\rho \; , \; |\nu/(\lambda\cup\rho)| = k\}, \\
        \mathcal{R}^{\RSK}(\lambda,\rho,k) &= \{\mu\;:\; \lambda\succ\mu\prec\rho \; , \; |(\lambda\cap\nu)/\mu| = k\}.
    \end{align}

To obtain a diagrammatically representation of the bijections, we identify the sets ${S}^{\RSK}(\lambda,\rho,k)$ and ${R}^{\RSK}(\lambda,\rho,k)$ with certain subsets of cells defined in terms of $\lambda\cup\rho$ and $\lambda\cap\rho$, respectively. \medskip

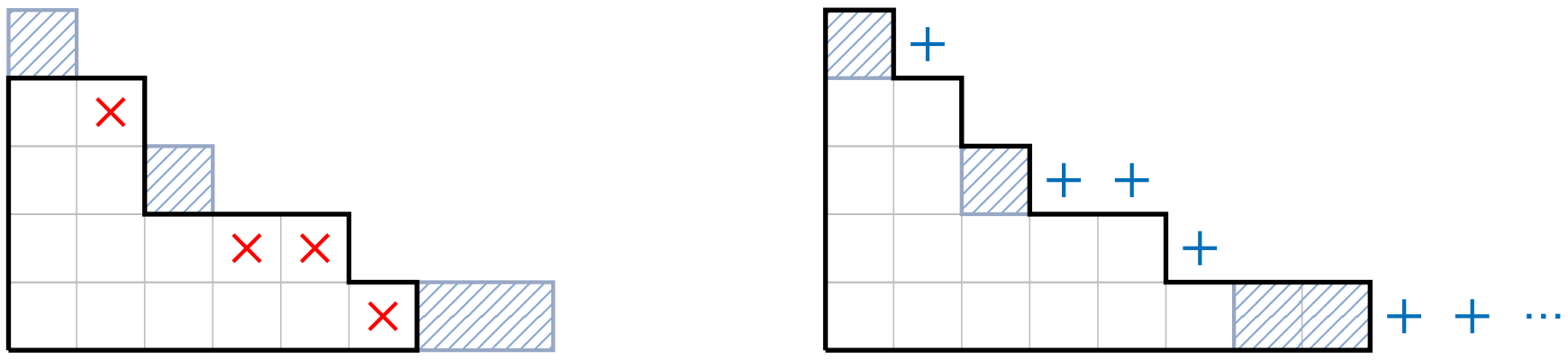
\begin{figure}
\begin{tikzpicture}
\tyng(0cm,0cm,6,5,2,2)
\remove{2}{4}
\remove{4}{2}
\remove{5}{2}
\remove{6}{1}
\draw[thick, NavyBlue!30!lightgray, pattern=north east lines, pattern color=NavyBlue!30!lightgray] (0.5,2) rectangle (0,2.5);
\draw[thick, NavyBlue!30!lightgray, pattern=north east lines, pattern color=NavyBlue!30!lightgray] (1.5,1.5) rectangle (1,1);
\draw[thick, NavyBlue!30!lightgray, pattern=north east lines, pattern color=NavyBlue!30!lightgray] (3,.5) rectangle (4,0);
\draw[line width=1pt,black] (0,0) -- (3,0) -- (3,0.5) -- (2.5,0.5) -- (2.5,1) -- (1,1) -- (1,2) -- (0,2) -- (0,0);

\begin{scope}[xshift=6cm]
\tyng(0cm,0cm,8,5,3,2,1)
\draw[line width=1pt, dotted, NavyBlue] (5.15,0.25) -- (5.45,0.25);
\add{2}{5}
\add{4}{3}
\add{5}{3}
\add{6}{2}
\add{9}{1}
\add{10}{1}
\draw[thick, NavyBlue!30!lightgray, pattern=north east lines, pattern color=NavyBlue!30!lightgray] (0.5,2) rectangle (0,2.5);
\draw[thick, NavyBlue!30!lightgray, pattern=north east lines, pattern color=NavyBlue!30!lightgray] (1.5,1.5) rectangle (1,1);
\draw[thick, NavyBlue!30!lightgray, pattern=north east lines, pattern color=NavyBlue!30!lightgray] (3,.5) rectangle (4,0);
\draw[line width=1pt,black] (0,0) -- (4,0) -- (4,0.5) -- (2.5,0.5) -- (2.5,1) -- (1.5,1) -- (1.5,1.5) -- (1,1.5) -- (1,2) -- (0.5,2) -- (0.5,2.5) -- (0,2.5) -- (0,0);
\end{scope}
\end{tikzpicture}
\caption{ \label{fig:addable-removable} For $\la=(8,5,2,2,1)$ and $\rho=(6,5,3,2)$ the left shows $\la\cap\rho$ drawn with a thick boundary, together with the cells in $(\la \cup \rho)/(\la \cap \rho)$ shaded in light gray, and all $\{\la,\rho\}$-removable cells marked by an $\times$ symbol. On the right, $\la\cup\rho$ drawn with a thick boundary, together with the cells in $(\la \cup \rho)/(\la \cap \rho)$ shaded in light gray, and all $\{\la,\rho\}$-addable cells marked by a + symbol.}
\end{figure}

Fix a partition $\lambda$. We say that a cell $c$ is \emph{$\{\lambda,\rho\}$-addable} if there exists a partition $\nu$ with $c \in \nu/(\la \cup \rho)$ such that $\nu \succ \la,\rho$. We say that a cell in $c$ is \emph{$\{\lambda,\rho\}$-removable} if there exists a partition $\mu\prec \la,\rho$ such that $c \in (\la \cap \rho)/\mu$, see \cref{fig:addable-removable} for an example.
If $\la,\rho$ are clear from the context, we will use the terms \emph{addable} and \emph{removable} instead.  We call a cell $c$ an \emph{inner corner} or \emph{outer corner} respectively, if it is $\{\lambda,\rho\}$-removable or $\{\lambda,\rho\}$-addable, and $(\la \cap \rho)/\mu=\{c\}$ or $\nu/(\la \cap\rho)=\{c\}$ respectively. 
Finally, we identify a partition $\nu \in \mathcal{S}^{\RSK}(\lambda,\rho,k)$ with its set of $\{\lambda,\rho\}$-addable cells of size $k$, namely $\nu/(\la \cup \rho)$, and a partition $\mu \in \mathcal{R}^{\RSK}(\lambda,\rho,k)$ with its set of $\{\lambda,\rho\}$-removable cells of size $k$, namely $(\la \cap \rho)/\mu$. 

In the following subsections we describe two bijective proofs of \eqref{eq:comm_rel_up_down-down_up} related to the row- and column-insertion of RSK. More particularly, the described bijections are the so-called local growth rules. Compare for example to \cite[Lemma 2.10]{SchreierAigner26} for an explicit description of translating a local growth rule into an insertion algorithm. For the ease of exposition, instead of calling these bijections the \textit{local growth rule for row-insertion RSK} (resp., col-insertion RSK), we just call them row- and column-insertion RSK respectively.

\subsubsection{Row Robinson--Schensted--Knuth correspondence} 
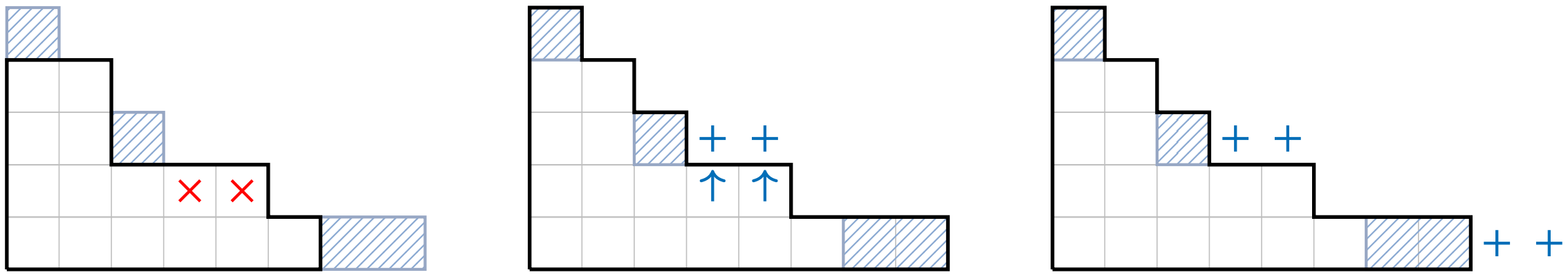
\begin{figure}
\begin{tikzpicture}
\tyng(0cm,0cm,6,5,2,2)
\remove{4}{2}
\remove{5}{2}
\draw[thick, NavyBlue!30!lightgray, pattern=north east lines, pattern color=NavyBlue!30!lightgray] (0.5,2) rectangle (0,2.5);
\draw[thick, NavyBlue!30!lightgray, pattern=north east lines, pattern color=NavyBlue!30!lightgray] (1.5,1.5) rectangle (1,1);
\draw[thick, NavyBlue!30!lightgray, pattern=north east lines, pattern color=NavyBlue!30!lightgray] (3,.5) rectangle (4,0);
\draw[line width=1pt,black] (0,0) -- (3,0) -- (3,0.5) -- (2.5,0.5) -- (2.5,1) -- (1,1) -- (1,2) -- (0,2) -- (0,0);

\begin{scope}[xshift=5cm]
\tyng(0cm,0cm,8,5,3,2,1)
\add{4}{3}
\add{5}{3}
\draw[thick, NavyBlue!30!lightgray, pattern=north east lines, pattern color=NavyBlue!30!lightgray] (0.5,2) rectangle (0,2.5);
\draw[thick, NavyBlue!30!lightgray, pattern=north east lines, pattern color=NavyBlue!30!lightgray] (1.5,1.5) rectangle (1,1);
\draw[thick, NavyBlue!30!lightgray, pattern=north east lines, pattern color=NavyBlue!30!lightgray] (3,.5) rectangle (4,0);
\draw[line width=1pt,black] (0,0) -- (4,0) -- (4,0.5) -- (2.5,0.5) -- (2.5,1) -- (1.5,1) -- (1.5,1.5) -- (1,1.5) -- (1,2) -- (0.5,2) -- (0.5,2.5) -- (0,2.5) -- (0,0);
\draw[->, thick, NavyBlue] (1.75,.65) -- (1.75,.95); 
\draw[->, thick, NavyBlue] (2.25,.65) -- (2.25,.95); 
\end{scope}

\begin{scope}[xshift=10cm]
\tyng(0cm,0cm,8,5,3,2,1)
\add{4}{3}
\add{5}{3}
\add{9}{1}
\add{10}{1}
\draw[thick, NavyBlue!30!lightgray, pattern=north east lines, pattern color=NavyBlue!30!lightgray] (0.5,2) rectangle (0,2.5);
\draw[thick, NavyBlue!30!lightgray, pattern=north east lines, pattern color=NavyBlue!30!lightgray] (1.5,1.5) rectangle (1,1);
\draw[thick, NavyBlue!30!lightgray, pattern=north east lines, pattern color=NavyBlue!30!lightgray] (3,.5) rectangle (4,0);
\draw[line width=1pt,black] (0,0) -- (4,0) -- (4,0.5) -- (2.5,0.5) -- (2.5,1) -- (1.5,1) -- (1.5,1.5) -- (1,1.5) -- (1,2) -- (0.5,2) -- (0.5,2.5) -- (0,2.5) -- (0,0);
\end{scope}
\end{tikzpicture}
\caption{\label{fig:row insertion ex}  For $\la=(8,5,2,2,1)$ and $\rho=(6,5,3,2)$ as in \cref{fig:addable-removable}, the left shows the partition $\mu=(6,3,2,2)$ where cells in $(\la \cap \rho)/\mu$ are marked by an $x$ symbol. In the middle, the partition obtained by applying the step (\texttt{Row1}). On the right, the result of $\RSK^{\row}_{\la,\rho,4}(\mu)=\nu$ where cells in $\nu/(\la \cup \rho)$ are marked by a + symbol.}
\end{figure}

We define the \emph{row-insertion RSK} 
\[
\RSK^{\row}_{\lambda,\rho,k} \colon \bigcup_{0\leq i \leq k} \mc{R}^{\RSK}(\lambda,\rho,i) \to \mc{S}^{\RSK}(\lambda,\rho,k)
 \]
diagrammatically in terms of $\{\lambda,\rho\}$-removable and $\{\lambda,\rho\}$-addable cells. 
For $0\leq i \leq k$, given $\mu \in \mc{R}^{\RSK}(\lambda,\rho,i)$, we obtain $\RSK^{\row}_{\lambda,\rho,k}(\mu)$ as the result of the following steps.
\begin{enumerate}
    \item[(\texttt{Row1})] Add for each cell in $(\la \cap \rho)/\mu$ a cell to the row above in $\la \cup \rho$, and
    \item[(\texttt{Row2})] add further $k-i$ cells to the first row. 
\end{enumerate}
See \cref{fig:row insertion ex} for an example.

\subsubsection{Column Robinson--Schensted--Knuth correspondence}

\begin{figure}
\begin{tikzpicture}
\tyng(0cm,0cm,6,5,2,2)
\remove{4}{2}
\remove{5}{2}
\draw[very thick, red] (1.75,1.25) circle (.125cm);
\draw[very thick, red] (2.25,1.25) circle (.125cm);
\draw[thick, NavyBlue!30!lightgray, pattern=north east lines, pattern color=NavyBlue!30!lightgray] (0.5,2) rectangle (0,2.5);
\draw[thick, NavyBlue!30!lightgray, pattern=north east lines, pattern color=NavyBlue!30!lightgray] (1.5,1.5) rectangle (1,1);
\draw[thick, NavyBlue!30!lightgray, pattern=north east lines, pattern color=NavyBlue!30!lightgray] (3,.5) rectangle (4,0);
\draw[line width=1pt,black] (0,0) -- (3,0) -- (3,0.5) -- (2.5,0.5) -- (2.5,1) -- (1,1) -- (1,2) -- (0,2) -- (0,0);

\begin{scope}[xshift=5cm]
\tyng(0cm,0cm,8,5,3,2,1)
\add{6}{2}
\add{9}{1}
\draw[very thick, red] (1.75,1.25) circle (.125cm);
\draw[very thick, red] (2.25,1.25) circle (.125cm);
\draw[thick, NavyBlue!30!lightgray, pattern=north east lines, pattern color=NavyBlue!30!lightgray] (0.5,2) rectangle (0,2.5);
\draw[thick, NavyBlue!30!lightgray, pattern=north east lines, pattern color=NavyBlue!30!lightgray] (1.5,1.5) rectangle (1,1);
\draw[thick, NavyBlue!30!lightgray, pattern=north east lines, pattern color=NavyBlue!30!lightgray] (3,.5) rectangle (4,0);
\draw[line width=1pt,black] (0,0) -- (4,0) -- (4,0.5) -- (2.5,0.5) -- (2.5,1) -- (1.5,1) -- (1.5,1.5) -- (1,1.5) -- (1,2) -- (0.5,2) -- (0.5,2.5) -- (0,2.5) -- (0,0);
\draw[->, thick, NavyBlue] (2.15,.75) -- (2.45,.75); 
\draw[->, thick, NavyBlue] (1.75,.75) to[out=270,in=245,looseness=.8] (4.25,0); 

\end{scope}

\begin{scope}[xshift=10.5cm]
\tyng(0cm,0cm,8,5,3,2,1)
\add{2}{5}
\add{6}{2}
\add{9}{1}
\add{10}{1}
\draw[thick, NavyBlue!30!lightgray, pattern=north east lines, pattern color=NavyBlue!30!lightgray] (0.5,2) rectangle (0,2.5);
\draw[thick, NavyBlue!30!lightgray, pattern=north east lines, pattern color=NavyBlue!30!lightgray] (1.5,1.5) rectangle (1,1);
\draw[thick, NavyBlue!30!lightgray, pattern=north east lines, pattern color=NavyBlue!30!lightgray] (3,.5) rectangle (4,0);
\draw[line width=1pt,black] (0,0) -- (4,0) -- (4,0.5) -- (2.5,0.5) -- (2.5,1) -- (1.5,1) -- (1.5,1.5) -- (1,1.5) -- (1,2) -- (0.5,2) -- (0.5,2.5) -- (0,2.5) -- (0,0);
\end{scope}
\end{tikzpicture}
\caption{\label{fig:col insertion ex} For $\la=(8,5,2,2,1)$ and $\rho=(6,5,3,2)$ as in \cref{fig:addable-removable} and conventions as in \cref{fig:row insertion ex}, the left shows the partition $\mu=(6,3,2,2)$ and paired cells from the step (\texttt{Col1}) are marked by a red circle. In the middle, the partition obtained by applying the step (\texttt{Col2}) together with the paired cells marked as circles. On the right, the result of $\RSK^{\col}_{\la,\rho,4}(\mu)=\nu$.}
\end{figure}
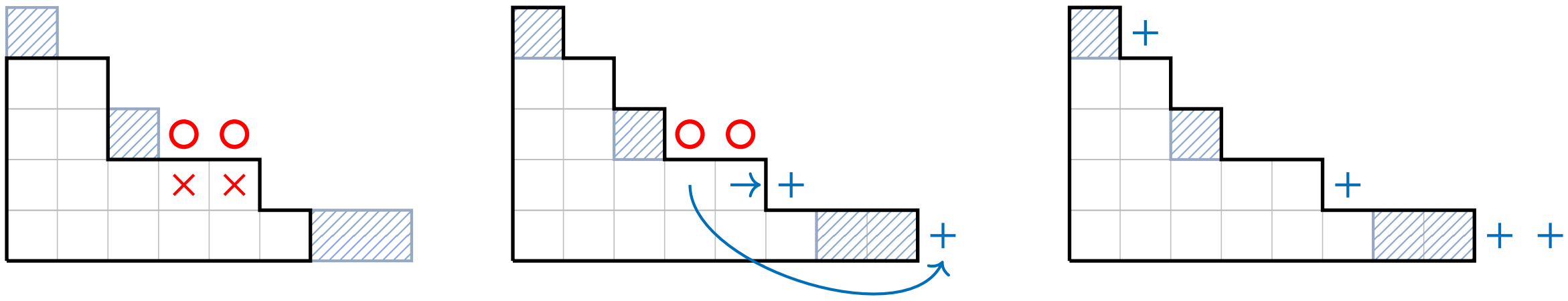

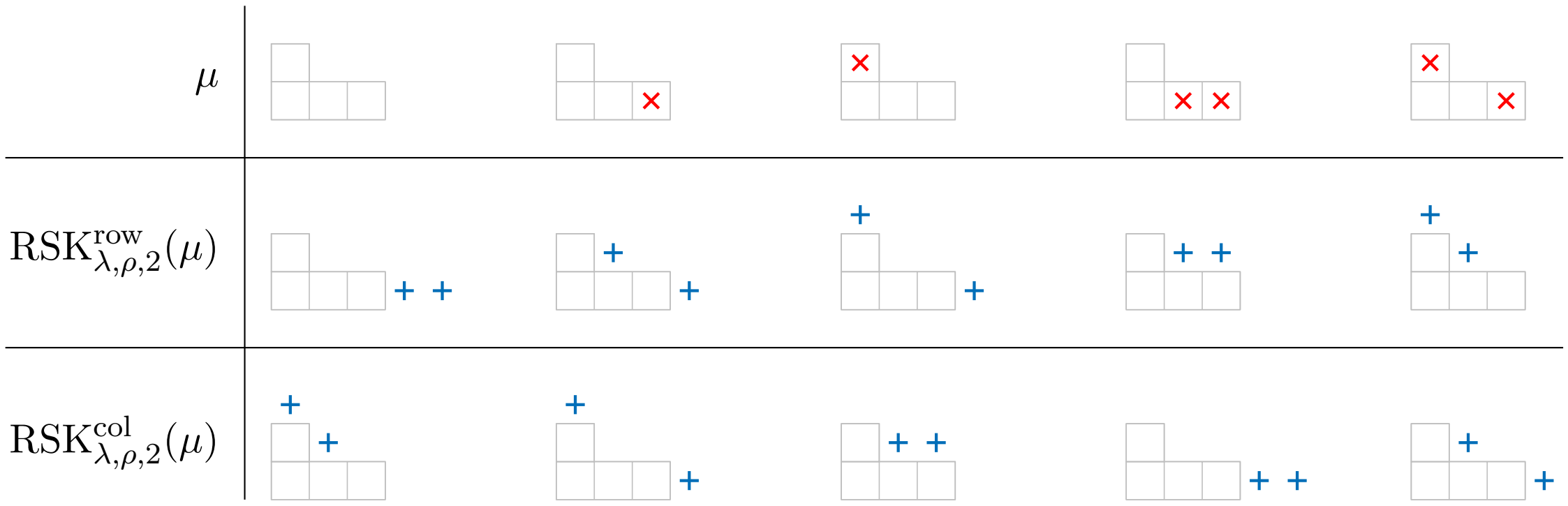
\begin{figure}
\begin{center}
\begin{tikzpicture}[scale=.72]

\node at (-.5,.5)[left] {$\mu$}; 	
\tyng(0cm,0cm,3,1)

\begin{scope}[xshift=3.75cm]
\tyng(0cm,0cm,3,1)
\remove{3}{1}
\end{scope}

\begin{scope}[xshift=7.5cm]
\tyng(0cm,0cm,3,1)
\remove{1}{2}
\end{scope}

\begin{scope}[xshift=11.25cm]
\tyng(0cm,0cm,3,1)
\remove{2}{1}
\remove{3}{1}
\end{scope}

\begin{scope}[xshift=15cm]
\tyng(0cm,0cm,3,1)
\remove{1}{2}
\remove{3}{1}
\end{scope}

\begin{scope}[yshift=-2.5cm]	
\node at (-.5,.75)[left] {$\RSK^{\row}_{\la,\rho,2}(\mu)$};;
\tyng(0cm,0cm,3,1)
\add{4}{1}
\add{5}{1}

\begin{scope}[xshift=3.75cm]
\tyng(0cm,0cm,3,1)
\add{4}{1}
\add{2}{2}
\end{scope}

\begin{scope}[xshift=7.5cm]
\tyng(0cm,0cm,3,1)
\add{1}{3}
\add{4}{1}
\end{scope}

\begin{scope}[xshift=11.25cm]
\tyng(0cm,0cm,3,1)
\add{2}{2}
\add{3}{2}
\end{scope}

\begin{scope}[xshift=15cm]
\tyng(0cm,0cm,3,1)
\add{1}{3}
\add{2}{2}
\end{scope}
\end{scope}

\begin{scope}[yshift=-5cm]	
\node at (-.5,.75)[left] {$\RSK^{\col}_{\la,\rho,2}(\mu)$};
\tyng(0cm,0cm,3,1)
\add{1}{3}
\add{2}{2}

\begin{scope}[xshift=3.75cm]
\tyng(0cm,0cm,3,1)
\add{1}{3}
\add{4}{1}
\end{scope}

\begin{scope}[xshift=7.5cm]
\tyng(0cm,0cm,3,1)
\add{2}{2}
\add{3}{2}
\end{scope}

\begin{scope}[xshift=11.25cm]
\tyng(0cm,0cm,3,1)
\add{4}{1}
\add{5}{1}
\end{scope}

\begin{scope}[xshift=15cm]
\tyng(0cm,0cm,3,1)
\add{2}{2}
\add{4}{1}
\end{scope}
\end{scope}

\draw (-3.5,-.5) -- (17,-.5);
\draw (-3.5,-3) -- (17,-3);
\draw (-.35,1.5) -- (-.35,-5);
\end{tikzpicture}
\caption{\label{fig:comparison row and col} For $\la=\rho=(3,1)$ a comparison between the maps $\RSK^{\row}_{\la,\rho,2}$ and  $\RSK^{\col}_{\la,\rho,2}$.}
\end{center}
\end{figure}

As in the previous part, we describe the \emph{column-insertion RSK} 
\[\RSK^{\col}_{\lambda,\rho,k} \colon \bigcup_{0\leq i \leq k} \mc{R}^{\RSK}(\lambda,\rho,i) \to \mc{S}^{\RSK}(\lambda,\rho,k) \]
in terms of removable and addable cells.
For $0\leq i \leq k$, given $\mu \in \mc{R}^{\RSK}(\lambda,\rho,i)$, we obtain $\RSK^{\col}_{\lambda,\rho,k}(\mu)$ as the result of the following steps.
\begin{enumerate}
\item[(\texttt{Col1})] Pair each removable cell $c$ of $(\la\cap \rho)/\mu$ with the addable cell directly above $c$.
\item[(\texttt{Col2})] Starting from the bottom row, add for each removable cell $c$ of $(\la\cap \rho)/\mu$ the closest unpaired addable cell to the right of $c$ to $\la\cup\rho$ which was not added before.
\item[(\texttt{Col3})] Further, add the left-most $k-i$ addable cells to which are unpaired and have not been added in the previous step. 
\end{enumerate}
See \cref{fig:col insertion ex} for an example of column-insertion RSK and \cref{fig:comparison row and col} for a comparison of row- and column-insertion in an example.

\subsection{Partitions at infinity}
\label{sec:infinity}

For a partition $\la=(\la_1,\ldots,\la_k)$ and an integer $l \geq \la_1$, we define $\la^{(l)}:= (l,\la_1,\ldots,\la_k)$ and denote by $\la^{(\infty)} = \lim_{l \rightarrow \infty} \left( \la^{(l)}\right) = (\infty,\la_1,\ldots,\la_k)$ its limit with respect to the componentwise topology.
We extend the size $|\cdot|$ in the obvious way, namely for two partitions $\la \subseteq \nu$ we set
\[
|\nu^{(\infty)}/\la| := \infty, \qquad \qquad 
|\nu^{(\infty)}/\la^{(\infty)}| := |\nu/\la|.
\]
We will first observe how the sets $\mc{R},\mc{S}$ defined in the previous sections behave when taking the limit of one of the partitions, and thereafter relate them in \cref{lem:bij between limits} to their classical counterparts.\medskip

For the following paragraph, compare to \cref{fig:BK to infinity}.
Let $\mu\subseteq \nu$ be partitions and fix a non-negative integer $k$.
For $l \geq \nu_1+k$, the equality $\mc{S}^{\BK}(\mu,\nu^{(l)},k)=\mc{S}^{\BK}(\mu,\nu^{(l+1)},k)$ holds since we can add at most $k$ cells into the first row and hence any partition in $\mc{S}^{\BK}(\mu,\nu^{(l+1)},k)$ is also part of $\mc{S}^{\BK}(\mu,\nu^{(l)},k)$; the converse is obvious. Hence we obtain
\begin{equation}
\label{eq:lim of SBK}
\lim_{l \rightarrow \infty} \left( \mc{S}^{\BK}(\mu,\nu^{(l)},k)\right) =
\mc{S}^{\BK}(\mu,\nu^{(\infty)},k).
\end{equation}
Each partition in $\mc{R}^{\BK}(\mu,\nu^{(l)},k)$ is of the form $\rho^{(l-i)}$ where $\rho\in\mc{R}^{\BK}(\mu^{\downarrow},\nu,k-i)$, $i$ is the number of boxes missing in the first row compared to $\nu^{(l)}$ and $\mu^{\downarrow}=(\mu_2,\mu_3,\ldots)$, i.e., $\mu$ with its first part removed. Conversely for each $0 \leq i \leq k$ and $\rho\in\mc{R}^{\BK}(\mu^{\downarrow},\nu,k-i)$ it is immediate that $\rho^{(l-i)} \in \mc{R}^{\BK}(\mu,\nu^{(l)},k)$.
Hence we have
\[
\mc{R}^{\BK}(\mu,\nu^{(l)},k) = 
\bigcup_{0 \leq i \leq k}\left\{
\rho^{(l-i)}: \rho \in \mc{R}^{\BK}(\mu^{\downarrow},\nu,k-i) 
\right\}.
\]
It is immediate for $l \geq \nu_1+k$, that the map $\rho^{(l-i)} \mapsto \rho^{(l+1-i)}$ is a bijection between $\mc{R}^{\BK}(\mu,\nu^{(l)},k)$ and $\mc{R}^{\BK}(\mu,\nu^{(l+1)},k)$ and therefore implies
\begin{equation}
\label{eq:lim of RBK}
\lim_{l \rightarrow \infty} \left( \mc{R}^{\BK}(\mu,\nu^{(l)},k) \right)
=
\bigcup_{0 \leq i \leq k}  \mc{R}^{\BK}(\mu,\nu^{(\infty)},i).
\end{equation}
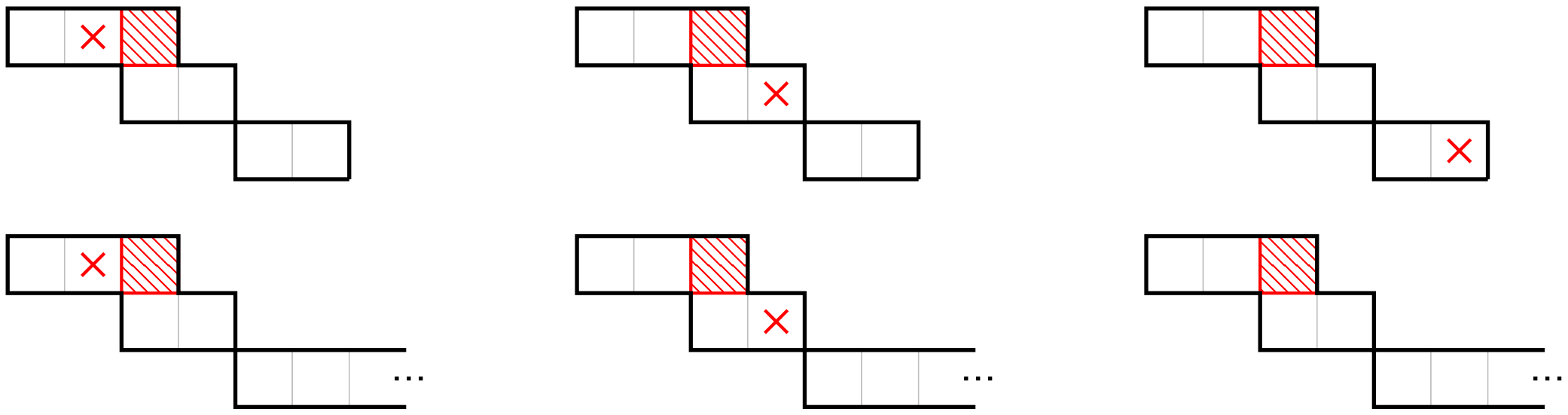
\begin{figure}
\begin{tikzpicture}
\tgyoung(0cm,0cm,::::;;,::;;,;;;)
\draw[thick, red, pattern=north west lines, pattern color=red] (1,1.5) rectangle (1.5,1);
\draw[line width=1pt] (3,0) -- (2,0) -- (2,.5) -- (1,.5) -- (1,1) -- (0,1) -- (0,1.5) -- (1.5,1.5) -- (1.5,1) -- (2,1) -- (2,.5) -- (3,.5) -- (3,0);
\remove{2}{3}

\begin{scope}[xshift=5cm]
\tgyoung(0cm,0cm,::::;;,::;;,;;;)
\draw[thick, red, pattern=north west lines, pattern color=red] (1,1.5) rectangle (1.5,1);
\draw[line width=1pt] (3,0) -- (2,0) -- (2,.5) -- (1,.5) -- (1,1) -- (0,1) -- (0,1.5) -- (1.5,1.5) -- (1.5,1) -- (2,1) -- (2,.5) -- (3,.5) -- (3,0);
\remove{4}{2}
\end{scope}

\begin{scope}[xshift=10cm]
\tgyoung(0cm,0cm,::::;;,::;;,;;;)
\draw[thick, red, pattern=north west lines, pattern color=red] (1,1.5) rectangle (1.5,1);
\draw[line width=1pt] (3,0) -- (2,0) -- (2,.5) -- (1,.5) -- (1,1) -- (0,1) -- (0,1.5) -- (1.5,1.5) -- (1.5,1) -- (2,1) -- (2,.5) -- (3,.5) -- (3,0);
\remove{6}{1}
\end{scope}

\begin{scope}[yshift=-2cm]
\tgyoung(0cm,0cm,::::;;,::;;,;;;)
\draw[thick, red, pattern=north west lines, pattern color=red] (1,1.5) rectangle (1.5,1);
\draw[line width=1pt] (3.5,0) -- (2,0) -- (2,.5) -- (1,.5) -- (1,1) -- (0,1) -- (0,1.5) -- (1.5,1.5) -- (1.5,1) -- (2,1) -- (2,.5) -- (3.5,.5);
\draw[line width=1pt, dotted] (3.4,.25) -- (3.65,.25);
\remove{2}{3}

\begin{scope}[xshift=5cm]
\tgyoung(0cm,0cm,::::;;,::;;,;;;)
\draw[thick, red, pattern=north west lines, pattern color=red] (1,1.5) rectangle (1.5,1);
\draw[line width=1pt] (3.5,0) -- (2,0) -- (2,.5) -- (1,.5) -- (1,1) -- (0,1) -- (0,1.5) -- (1.5,1.5) -- (1.5,1) -- (2,1) -- (2,.5) -- (3.5,.5);
\draw[line width=1pt, dotted] (3.4,.25) -- (3.65,.25);
\remove{4}{2}
\end{scope}

\begin{scope}[xshift=10cm]
\tgyoung(0cm,0cm,::::;;,::;;,;;;)
\draw[thick, red, pattern=north west lines, pattern color=red] (1,1.5) rectangle (1.5,1);
\draw[line width=1pt] (3.5,0) -- (2,0) -- (2,.5) -- (1,.5) -- (1,1) -- (0,1) -- (0,1.5) -- (1.5,1.5) -- (1.5,1) -- (2,1) -- (2,.5) -- (3.5,.5);
\draw[line width=1pt, dotted] (3.4,.25) -- (3.65,.25);
\end{scope}
\end{scope}
\end{tikzpicture}
\caption{\label{fig:BK to infinity} For $\mu=(4,2)$ and $\nu=(4,3)$ we see the three elements of $\mc{R}^{\BK}(\mu,\nu^{(6)},1)$ at the top and the three elements of $\mc{R}^{\BK}(\mu,\nu^{(\infty)},1) \cup \mc{R}^{\BK}(\mu,\nu^{(\infty)},0)$ at the bottom. In both cases we mark fixed cells of $\nu^{(i)}/\rho$ by shaded boxes and the free cells in $\nu^{(i)}/\rho$  by an $\times$ symbol, where $i \in \{6,\infty\}$ and $\rho$ denotes a partition of the corresponding set.}
\end{figure}

For the RSK setting we have analogous observations as in the paragraph above, however with the roles of $\mc{R}$ and $\mc{S}$ swapped, compare to \cref{fig:RSK to infinity}.
Let $\la,\rho$ be two partitions and $k$ a non-negative integer. For $l\geq \max(\la_1,\rho_1)$ we have $\mc{R}^{\RSK}(\la,\rho^{(l)},k)=\mc{R}^{\RSK}(\la,\rho^{(l+1)},k)$ since a partition in any of these sets has to be included in $\la \cap \rho^{(l)} = \la \cap \rho^{(l+1)}$. Hence we obtain 
\begin{equation}
\label{eq:lim of RRSK}
\lim_{l \rightarrow \infty} \left( \mc{R}^{\RSK}(\la,\rho^{(l)},k)\right) =
\mc{R}^{\RSK}(\la,\rho^{(\infty)},k).
\end{equation}
Each partition $\mc{S}^{\RSK}(\la,\rho^{(l)},k)$ is of the form $\nu^{(l+i)}$ with $\nu \in \mc{S}^{\RSK}(\la^\downarrow,\rho,k-i)$ and $i$ being the number of boxes added to the first row of $\la \cup \rho^{(l)}$. Conversely, for each $0 \leq i \leq k$ and $\nu \in \mc{S}^{\RSK}(\la^\downarrow,\rho,k-i)$, the partition $\nu^{(l+i)}$ is an element of $\mc{S}^{\RSK}(\la,\rho^{(l)},k)$ implying
\[
\mc{S}^{\RSK}(\la,\rho^{(l)},k)= 
\bigcup_{0 \leq i \leq k}  
\left\{
\nu^{(l+i)}: \nu \in \mc{S}^{\RSK}(\la^\downarrow,\rho,k-i)
\right\}.
\]
Analogously to before, the map $\nu^{(l+x)} \mapsto \nu^{(l+1+x)}$ is a bijection from $\mc{S}^{\RSK}(\la,\rho^{(l)},k)$ to $\mc{S}^{\RSK}(\la,\rho^{(l+1)},k)$ implying 
\begin{equation}
\label{eq:lim of SRSK}
\lim_{l \rightarrow \infty} \left( \mc{S}^{\RSK}(\la,\rho^{(l)},k) \right)
=
\bigcup_{0 \leq i \leq k}  \mc{S}^{\RSK}(\la,\rho^{(\infty)},i).
\end{equation}
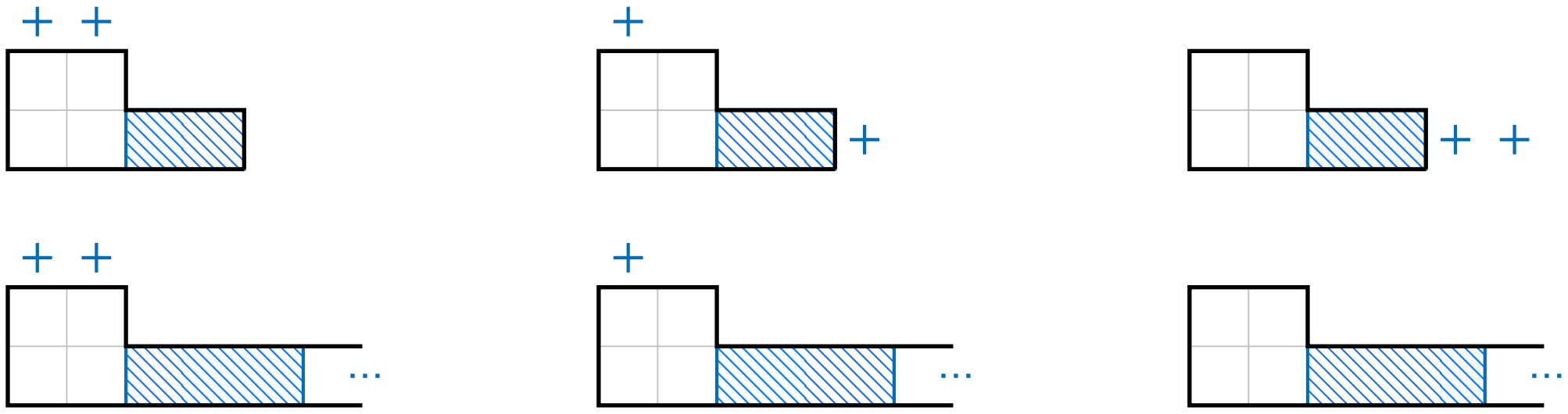
\begin{figure}
\begin{tikzpicture}
\tgyoung(0cm,0cm,;;,;;)
\draw[thick, NavyBlue, pattern=north west lines, pattern color=NavyBlue] (1,.5) rectangle (2,0);
\draw[line width=1pt] (2,0) -- (0,0) -- (0,1) -- (1,1) -- (1,.5) -- (2,.5)  -- (2,0);
\add{1}{3}
\add{2}{3}

\begin{scope}[xshift=5cm]
\tgyoung(0cm,0cm,;;,;;)
\draw[thick, NavyBlue, pattern=north west lines, pattern color=NavyBlue] (1,.5) rectangle (2,0);
\draw[line width=1pt] (2,0) -- (0,0) -- (0,1) -- (1,1) -- (1,.5) -- (2,.5)  -- (2,0);
\add{1}{3}
\add{5}{1}
\end{scope}

\begin{scope}[xshift=10cm]
\tgyoung(0cm,0cm,;;,;;)
\draw[thick, NavyBlue, pattern=north west lines, pattern color=NavyBlue] (1,.5) rectangle (2,0);
\draw[line width=1pt] (2,0) -- (0,0) -- (0,1) -- (1,1) -- (1,.5) -- (2,.5)  -- (2,0);
\add{5}{1}
\add{6}{1}
\end{scope}

\begin{scope}[yshift=-2cm]
\tgyoung(0cm,0cm,;;,;;)
\draw[thick, NavyBlue, pattern=north west lines, pattern color=NavyBlue] (1,.5) rectangle (2.5,0);
\draw[line width=1pt] (3,0) -- (0,0) -- (0,1) -- (1,1) -- (1,.5) -- (3,.5);
\draw[line width=1pt, dotted, NavyBlue] (2.9,.25) -- (3.15,.25);
\add{1}{3}
\add{2}{3}

\begin{scope}[xshift=5cm]
\tgyoung(0cm,0cm,;;,;;)
\draw[thick, NavyBlue, pattern=north west lines, pattern color=NavyBlue] (1,.5) rectangle (2.5,0);
\draw[line width=1pt] (3,0) -- (0,0) -- (0,1) -- (1,1) -- (1,.5) -- (3,.5);
\draw[line width=1pt, dotted, NavyBlue] (2.9,.25) -- (3.15,.25);
\add{1}{3}
\end{scope}

\begin{scope}[xshift=10cm]
\tgyoung(0cm,0cm,;;,;;)
\draw[thick, NavyBlue, pattern=north west lines, pattern color=NavyBlue] (1,.5) rectangle (2.5,0);
\draw[line width=1pt] (3,0) -- (0,0) -- (0,1) -- (1,1) -- (1,.5) -- (3,.5);
\draw[line width=1pt, dotted, NavyBlue] (2.9,.25) -- (3.15,.25);
\end{scope}
\end{scope}
\end{tikzpicture}
\caption{\label{fig:RSK to infinity} For $\la=(2,2)$ and $\rho=(2)$ the three elements of $\mc{S}^{\RSK}(\la,\rho^{(4)},2)$ at top and their limits in $\bigcup_{0\leq i \leq 2}\mc{S}^{\RSK}(\la,\rho^{(\infty)},i)$ below. In both cases we mark cells in $(\la \cup \rho^{(i)})/(\la \cap \rho^{(i)})$ by shaded boxes and cells in $\la/(\la \cap \rho^{(i)})$ by a $+$ symbol for $i \in \{4,\infty\}$ and $\la$ being a partition of the respective sets.}
\end{figure}

The next lemma relates the limits described above of BK-type (resp., RSK-type) sets to the usual RSK-type (resp., BK-type) sets.
\begin{lem}
\label{lem:bij between limits}

\begin{enumerate}
\item[(i)] For two partitions  $\la,\rho$ and a non-negative integer $k$ holds the equality
\begin{equation}
\label{eq:RSK=LBK}
\mc{S}^{\BK}(\rho, \la^{(\infty)},k) = \mc{S}^{\RSK}(\la,\rho,k).
\end{equation} 
Further, the map $\mu \mapsto \mu^{(\infty)}$ is a bijection between the sets $\mc{R}^{\RSK}(\la,\rho,k)$ and $\mc{R}^{\BK}(\rho, \la^{(\infty)},k)$.

\item[(ii)] For two partitions  $\mu \subseteq \nu$ and a non-negative integer $k$ holds the equality
\begin{equation}
\label{eq:BK=LRSK}
\mc{R}^{\BK}(\mu,\nu,k) = \mc{R}^{\RSK}(\nu, \mu^{(\infty)},k).
\end{equation} 
Further, the map $\la \mapsto \la^{(\infty)}$ is a bijection between the sets $\mc{S}^{\BK}(\mu,\nu,k)$ and $\mc{S}^{\RSK}(\nu, \mu^{(\infty)},k)$.
\end{enumerate}
\end{lem}
\begin{proof}
We prove in all cases that the free cells of the BK-type sets correspond to the addable or removable cells respectively of the RSK-type sets and vice-versa.

\textbf{Ad (i).} 
The columns of the cells in $\la/(\la \cap \rho)$ are exactly fixed columns of $\la^{(\infty)}/\rho$. Hence $\la\cup\rho$ is the unique element of $\mc{S}^{\BK}(\rho, \la^{(\infty)},0)$ and $(\la \cap \rho)^{(\infty)}$ is the unique element in $\mc{R}^{\BK}(\rho, \la^{(\infty)},0)$. By definition, a cell $c$ is free in $\la^{(\infty)}/\rho$ if it is the only cell of the skew shape within this column. This implies that neither $\la$ nor $\rho$ can contain $c$, but must contain the cell below $c$ unless if $c$ is in the bottom row. It is easy to check that these two conditions also imply that $c$ is free in $\la^{(\infty)}/\rho$.  These conditions are furthermore equivalent to $c$ being $\{\la,\rho\}$-addable, proving \eqref{eq:RSK=LBK}. Since the removable cells in $\mc{R}^{\RSK}(\la,\rho,k)$ are directly below the addable cells in $\mc{S}^{\RSK}(\la,\rho,k)$, the previous discussion also proves the second claim, compare to \cref{fig:lim of BK=RSK}.
\begin{figure}[h]
\begin{tikzpicture}
\tyng(0,0,9,6,2)
\remove{2}{3}
\remove{5}{2}
\remove{6}{2}
\remove{8}{1}
\remove{9}{1}
\draw[thick, red, pattern=north west lines, pattern color=red] (3,.5) rectangle (3.5,1);
\filldraw[white] (3.25,.75) circle (.17cm);
\node at (3.25,.75) {$\rho$};
\draw[thick, red, pattern=north west lines, pattern color=red] (1,1.5) rectangle (2,1);
\draw[thick, red, pattern=north west lines, pattern color=red] (0,1.5) rectangle (.5,2);
\draw[line width=1pt] (4.5,0) -- (4.5,.5) -- (3.5,.5) -- (3.5,1) -- (1,1) -- (1,1.5) -- (0,1.5) -- (0,0) -- (4.5,0	);

\begin{scope}[xshift=6cm]
\tgyoung(0cm,0cm,:::::::::;;,:::::::;;,::;;;;,;;;;,;)
\draw[line width=1pt, dotted] (5.65,.25) -- (5.9,.25);
\remove{2}{4}
\remove{5}{3}
\remove{6}{3}
\remove{8}{2}
\remove{9}{2}
\draw[thick, red, pattern=north west lines, pattern color=red] (0,2.5) rectangle (.5,2);
\draw[thick, red, pattern=north west lines, pattern color=red] (1,2) rectangle (2,1.5);
\draw[line width=1pt] (0,2.5) -- (.5,2.5) -- (.5,2) -- (2,2) -- (2, 1.5) -- (3,1.5) -- (3,1) -- (4.5,1) -- (4.5,.5) -- (5.75,.5);
\draw[line width=1pt] (5.75,0) -- (4.5,0) -- (4.5,.5) -- (3.5,.5) -- (3.5,1) -- (1,1) -- (1,1.5) -- (0,1.5)-- (0,2.5) ;
\end{scope}
\end{tikzpicture}
\caption{\label{fig:lim of BK=RSK} Left: for the partitions $\la=(9,6,4,1)$ and $\rho=(9,7,2)$, the partition $\la\cap\rho$ has a thick boundary, the cells in $(\la \cup\rho)/(\la \cap \rho)$ are shaded where the unique box in $\rho/(\la \cap \rho)$ has a $\rho$ symbol and the removable cells are marked by an x. Right: the skew shape $\la^{(\infty)}/\rho$ where the top fixed cells are shaded red and free cells which can be removed are marked by an x.
}
\end{figure}
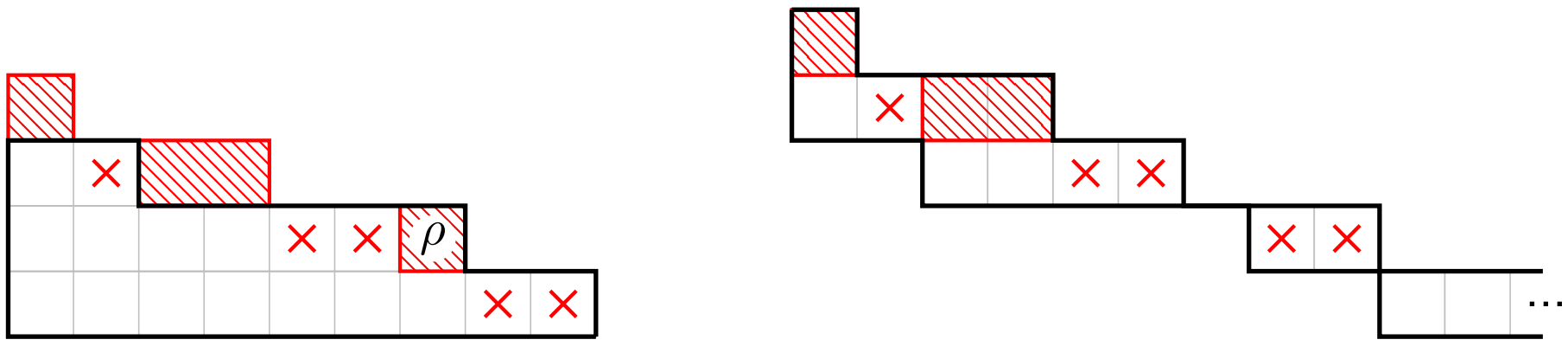

\textbf{Ad (ii).} It is immediate that $\mu^{(\infty)}\cap\nu$ is the unique element of $\mc{R}^{\BK}(\mu,\nu,0)$. A cell $c$ is free in $\nu/\mu$ if it is either in the first row or directly above a cell in $\mu$, i.e., it is $\{\mu^{(\infty)},\nu\}$-removable; it is an easy exercise to check the converse implication. Hence we obtain \eqref{eq:BK=LRSK}. The second claim follows from the fact that the addable cells in $\mc{S}^{\RSK}(\nu, \mu^{(\infty)},k)$ are either in the first row or directly above a removable cell in $\mc{R}^{\RSK}(\nu, \mu^{(\infty)},k)$; for an example compare to \cref{fig:lim of RSK=BK}.
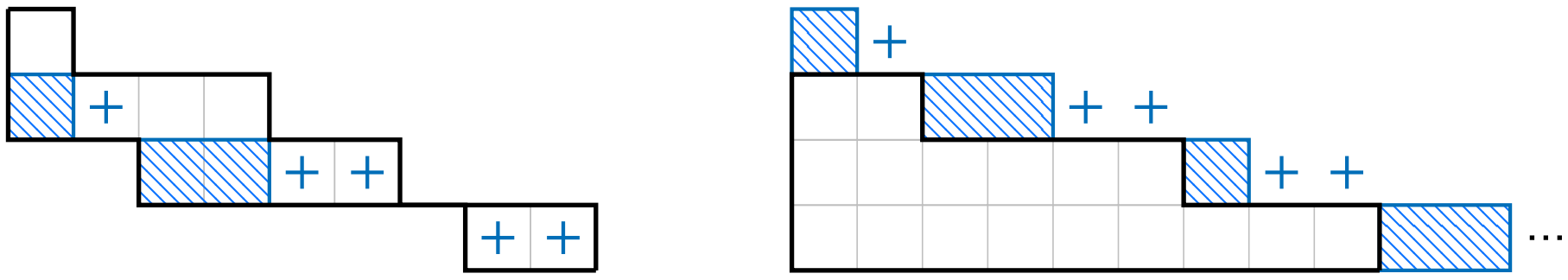
\begin{figure}
\begin{tikzpicture}
\tgyoung(0cm,0cm,:::::::;;,::;;;;,;;;;,;)
\add{2}{3}
\add{5}{2}
\add{6}{2}
\add{8}{1}
\add{9}{1}
\draw[thick, NavyBlue, pattern=north west lines, pattern color=NavyBlue] (0,1.5) rectangle (.5,1);
\draw[thick, NavyBlue, pattern=north west lines, pattern color=NavyBlue] (1,1) rectangle (2,.5);
\draw[line width=1pt]  (0,2) -- (.5,2) -- (.5,1.5) -- (2,1.5) -- (2,1) -- (3,1) -- (3,.5) -- (4.5,.5) -- (4.5,0);
\draw[line width=1pt] (4.5,0) --  (3.5,0) -- (3.5,.5) -- (1,.5) -- (1,1) -- (0,1) -- (0,2);

\begin{scope}[xshift=6cm]
\tyng(0,0,9,6,2)
\add{2}{4}
\add{5}{3}
\add{6}{3}
\add{8}{2}
\add{9}{2}
\draw[line width=1pt, dotted] (5.65,.25) -- (5.9,.25);
\draw[thick, NavyBlue, pattern=north west lines, pattern color=NavyBlue] (3,.5) rectangle (3.5,1);
\draw[thick, NavyBlue, pattern=north west lines, pattern color=NavyBlue] (1,1.5) rectangle (2,1);
\draw[thick, NavyBlue, pattern=north west lines, pattern color=NavyBlue] (0,1.5) rectangle (.5,2);
\draw[thick, NavyBlue, pattern=north west lines, pattern color=NavyBlue] (5.5,.5) rectangle (4.5,0);
\draw[line width=1pt] (4.5,0) -- (4.5,.5) -- (3,.5) -- (3,1) -- (1,1) -- (1,1.5) -- (0,1.5) -- (0,0) -- (4.5,0);
\end{scope}
\end{tikzpicture}
\caption{\label{fig:lim of RSK=BK} 
Left: for $\mu=(7,2)$ and $\nu=(9,6,4,1)$ we shaded the bottom cells of the fixed columns 
in blue and marked all free cells with a $+$ symbol. Right: the partition $\mu^{(\infty)} \cap \nu$ has a thick boundary, the cells of $(\mu^{(\infty)} \cup \nu)/(\mu^{(\infty)} \cap \nu)$ are shaded blue and addable cells w.r.t. $(\mu^{(\infty)},\nu)$ are marked by a $+$ symbol.}
\end{figure}
\end{proof}

Building on the previous considerations, we can define the limit of both the Bender--Knuth and Lascoux--Schützenberger correspondences as
\[
F_{\mu,\nu^{(\infty)},k} = \lim_{l \rightarrow \infty} \left(
F_{\mu,\nu^{(l)},k}:  \mathcal{S}^{\BK}(\mu,\nu^{(l)},k) \to \mathcal{R}^{\BK}(\mu,\nu^{(l)},k)
\right),
\]
where $F$ is replaced by $\BK$ or $\LS$ respectively, 
and of row- and column-insertion
\[
\RSK^{\bullet}_{\lambda,\rho^{(\infty)},k} = \lim_{l \rightarrow \infty} \left(
\RSK^{\bullet}_{\lambda,\rho^{(l)},k} \colon \bigcup_{0\leq i \leq k} \mc{R}^{\RSK}(\lambda,\rho^{(l)},i) \to \mc{S}^{\RSK}(\lambda,\rho^{(l)},k)
\right),
\]
where $\bullet$ is replaced by $\row$ or $\col$ respectively.
It is not difficult to see that the limits can be described using the description in \cref{sec:BK-LS} and \cref{sec:RSK-row-col} with the following differences.
 For the limit of BK, boxes in the first row of $\la/\la^+$ will move in the image to infinity and hence vanish while for LS, unpaired boxes of $\la$ will move to infinity and hence vanish in the image. 
 Analogously for the limit of row- and column-insertion RSK, boxes added to the first row of $\la\cap \rho^{(l)}$ will move to infinity and hence no boxes will be added to the first row in the limit.

\begin{prop}
\label{prop:RSK=BK}
Let $\la,\rho$ be partitions and $k$ a non-negative integer. Then the following hold
\begin{align}
\label{eq:BK implies row}
\RSK^{\row}_{\la,\rho,k}(\mu) = \nu 
\qquad &\Leftrightarrow \qquad
\BK_{\rho,\la^{(\infty)},k}(\nu) = \mu^{(\infty)},\\
\label{eq:LS implies col}
\RSK^{\col}_{\la,\rho,k}(\mu) = \nu 
\qquad &\Leftrightarrow \qquad
\LS_{\rho,\la^{(\infty)},k}(\nu) = \mu^{(\infty)}.
\end{align}
\end{prop}
\begin{proof}
\textbf{Ad \eqref{eq:BK implies row}.} By definition, \eqref{eq:lim of SBK}, and \eqref{eq:lim of RBK}, the limit of BK is a map of the form
\[
\BK_{\rho,\la^{(\infty)},k}: 
\mc{S}^{\BK}(\rho,\la^{(\infty)},k) \rightarrow
\bigcup_{0 \leq i \leq k}  \mc{R}^{\BK}(\rho,\la^{(\infty)},i).
\]
By \cref{lem:bij between limits}, the $\{\la,\rho\}$-addable cells coincide with the free cells of $\la^{(\infty)}/\rho$. Since both algorithms move free cells or addable cells respectively in the same way, the assertion follows immediately.

\textbf{Ad \eqref{eq:LS implies col}.}
Let $l > k+ \max(\la_1,\rho_1)$ and $\mu^{(l-i)}$ in the image of $\LS_{\rho,\la^{(l)},k}$, i.e., compared to $\la^{(l)}$ it has $i$ cells missing in the first row. 
 In order to obtain the preimage $\nu$ of $\mu^{(l-i)}$, we first read the cells of $\la^{(l)}/\rho$ from top to bottom and within each row from left to right, and pair, if possible, each free cell in $\mu^{(l-i)}/\rho$ with the closest unpaired free cell in $\la^{(l)}/\mu^{(l-i)}$. Note that the first row of $\la^{(l)}/\rho$ has more than $k$ free cells and $\la^{(l)}/\mu^{(l-i)}$ has exactly $k$ free cells. Since the unpaired free cells appear always on the right\footnote{Compare to the comment after the definition of LS.}, this implies the unpaired free cells are exactly the $i$ cells in the first row of $\la^{(l)}/\mu^{(l-i)})$ which further vanish in the limit $l \rightarrow \infty$. 
As a consequence, all free cells in $\la^{(l)}/\mu^{(l-i)}$ above the first row will be paired in the algorithm for the inverse of LS.

Note that by \cref{lem:bij between limits}, the $\{\la,\rho\}$-addable cells coincide with the free cells of $\la^{(\infty)}/\rho$ and the $\{\la,\rho\}$-removable cells are the cells directly below the free cells of $\la^{(\infty)}/\rho$.
Let $c$ be a free cell in $\la^{(l)}/\mu^{(l-i)}$ above the first row, i.e., it will be paired. By definition, $c$ can not be part of the preimage $\nu$, i.e., this corresponds to the blocking of the according addable cell in the definition of column-insertion. Furthermore, the position $c$ is moving to corresponds to the next unpaired addable cell in the same way as for column-insertion.
Finally, the $i$ free cells of the first row of $\la^{(l)}/\mu^{(l-i)}$, which vanish in the limit $l \rightarrow \infty$ will be placed on the unoccupied spots starting on the left, which corresponds to the last step of column-insertion.
\end{proof}

In the above proof, we showed that for all partitions $\la,\rho$ and non-negative integers $k$, the diagram
\begin{center}
   \begin{tikzpicture}
      \node (A) at (0,0) {$\bigcup\limits_{0 \leq i \leq k}\mc{R}^{\RSK}(\la,\rho,i)$};
      \node (B) at (6.5,0) {$\mc{S}^{\RSK}(\la,\rho,k)$};
      \node (C) at (0,-2.5) {$\lim\limits_{l \rightarrow \infty}\left(\mc{R}^{\BK}(\rho,\la^{(l)},k)\right)$};
      \node (D) at (6.5,-2.5) {$\lim\limits_{l \rightarrow \infty}\left(\mc{S}^{\BK}(\rho,\la^{(l)},k)\right)$};

      \draw[->] (A) to node[above]{\small $\RSK_{\la,\rho,k}^{\bullet}$} (B); 
      \draw[->] (A) to node[left]{\small $\mu\,\mapsto \mu^{(\infty)}$} (C); 
      \draw[->] (B) to node[right]{\small $\id$} (D);   
      \draw[->] (D) to node[above]{\small $F_{\rho,\la^{(\infty)},k}$} (C);    
   \end{tikzpicture}
\end{center}
commutes where $(F,\bullet)$ is either $(\BK,\row)$ or $(\LS,\col)$.
Notice that the arrows from the top and the bottom part of the diagram are in opposite direction.\medskip

We define the \emph{extended BK correspondence} $\wh{\BK}$ and the \emph{extended LS correspondence} $\wh{\LS}$ as the maps from $\bigcup_{0\leq i \leq k}\mathcal{S}^{\BK}(\mu,\nu,i)$ to $\bigcup_{0\leq i \leq k}\mathcal{R}^{\BK}(\mu,\nu,i)$ obtained from the limits of row- or column-insertion, i.e.,
\[
\wh{F}_{\mu,\nu,k}(\la) = \rho \quad \Leftrightarrow \quad  
\RSK^{\bullet}_{\nu,\mu^{(\infty)},k}(\rho) = \la^{(\infty)},
\]
where $(F,\bullet)$ stands for $(\BK,\row)$ or $(\LS,\col)$ respectively.
It turns out that $\wh{\BK}$ is obtained by `gluing' several $\BK$ together for various $k$. While the same is not true for $\wh{\LS}$, we can recover $\LS$ from the extended LS by a simple trick as described in the proof of the next proposition. The trick consists on sequentially peeling off a bijection between the last two sets of the unions based on the complete map between the unions and the previous bijections found for previous pairs of sets.
More explicitly, given $\la \in \mathcal{S}^{\BK}(\mu,\nu,k)$. For $\wh{\LS}_{\mu,\nu,k}(\la)=\rho_1 \in \mathcal{R}^{\BK}(\mu,\nu,i_1)$, we define $\LS_{\mu,\nu,k}(\la)=\rho_1$ if $i_1 =k$. Otherwise, if $i_1<k$, we consider $\wh{\LS}_{\mu,\nu,k}\left(\LS^{-1}_{\mu,\nu,i_1}(\rho_1)\right)=\rho_2 \in \mathcal{R}^{\BK}(\mu,\nu,i_2)$. Again, if $i_2=k$, we define $\LS_{\mu,\nu,k}(\la)=\rho_2$ and otherwise define $\rho_3$ analogously. Since all maps are bijections and all sets are finite, this procedure must stop. 
It turns out, that for the extended LS, this process stops at most at the second step.

\begin{prop}
\label{prop:RSK=BK LS2}
Let $\mu \subseteq \nu$ be partitions and $k$ a non-negative integer. Then the following hold
\begin{align}
\label{eq:row implies BK}
\BK_{\mu,\nu,k}(\la) &= \wh{\BK}_{\mu,\nu,k}(\la) , \\
\label{eq:col implies LS}
\LS_{\mu,\nu,k}(\la) &= 
\wh{\LS}_{\mu,\nu,k}\left(
\LS_{\mu,\,\nu,\,|\rhom/\wh{\LS}_{\mu,\nu,k}(\la)|}^{-1}\left(
\wh{\LS}_{\mu,\nu,k}(\la)
\right)\right).
\end{align}
\end{prop}
\begin{proof}
\textbf{Ad \eqref{eq:row implies BK}.}
As a consequence of \eqref{eq:lim of RRSK} and \eqref{eq:lim of SRSK}, the limit of row insertion is defined as a map of the form
\[
\RSK^{\row}_{\nu,\mu^{(\infty)},k}: 
\bigcup_{0 \leq i \leq k}\mc{R}^{\RSK}(\nu,\mu^{(\infty)},i) \rightarrow
\bigcup_{0 \leq i \leq k}  \mc{S}^{\RSK}(\nu,\mu^{(\infty)},i).
\]
By \cref{lem:bij between limits}, the $\{\nu,\mu^{(\infty)}\}$-removable cells coincide with the free cells of $\mu/\nu$. The assertion is therefore again a direct consequence from the fact that both algorithms move free cells or removable cells respectively in the same way.

\textbf{Ad \eqref{eq:col implies LS}.}
Notice that the map $\wh{\LS}_{\mu,\nu,0}\colon \mc{S}^{\BK}(\mu,\nu,0) \to \mc{R}^{\BK}(\mu,\nu,0)$ is completely determined as there is only one partition in each of the sets, and it coincides with the LS correspondence for $k=0$. We claim that we can recover ${\LS}_{\mu,\nu,k}$ inductively from $\wh{\LS}_{\mu,\nu,k}$, or equivalently from $\RSK^{\col}_{\nu,\mu^{(\infty)},k}$, and ${\LS}_{\mu,\nu,i}$ with $0\leq i<k$.

Let $\lambda \in \mc{S}^{\BK}(\mu,\nu,k)$. Notice that $\wh{\LS}_{\mu,\nu,k}(\la) = \rho \in \mc{R}^{\BK}(\mu,\nu,i)$ for $0\leq i<k$ if and only if $\la$ has exactly $k-i$ unpaired boxes. Indeed, if that is the case, those boxes are maximally to the north west in the diagram of $\nu/\mu$ and they correspond to the boxes that $\RSK^{\col}_{\nu,\mu^{(\infty)},k}$ adds to $\rho$. 
By induction, we already recovered the map ${\LS}_{\mu,\nu,i}\colon \mc{S}^{\BK}(\mu,\nu,i) \to \mc{R}^{\BK}(\mu,\nu,i)$, so consider $\lambda_1 = {\LS}_{\mu,\nu,i}^{-1}(\rho).$ Notice that $\lambda_1$ has $i$ free cells, all of which are paired in the first step of the computation of the Lascoux--Schützenberger correspondence. Then consider $\rho_1\in \mc{S}^{\BK}(\mu,\nu,k)$ to be the partition obtained by moving these free cells from $\la_1$ up to their respective paired empty cell, and then adding $k-i$ cells as far to the south-east as possible without using spots from the free cells of $\la_1$. By construction, $\RSK^{\col}_{\nu,\mu^{(\infty)},k}(\rho_1) = \lambda_1$ since the $k-i$ cells added in the end vanish in the limit of the first row. Finally, notice that ${\LS}_{\mu,\nu,k}(\la) = \rho_1$ by our original definition. 
\end{proof}

\begin{rem}
\label{rem:sym implies Cauchy}
In \cref{prop:RSK=BK} we proved, that given BK or LS respectively, we obtain the row- or column-insertion RSK. On the other hand, in \cref{prop:RSK=BK} we proved, that starting with row- or column-insertion RSK we obtain BK or LS respectively. Hence, a bijective proof of the symmetry of Schur polynomials yields a bijective proof for the skew Cauchy identity for Schur polynomials and vice-versa. In particular this implies that Schur polynomials satisfy the following intriguing phenomena:\medskip
\begin{center}
The family $f_\la(\x_n)$ of polynomials is symmetric if and only if\\ it satisfies a skew Cauchy identity.
\end{center}
\end{rem}

\begin{figure}

\begin{center}
\begin{tikzpicture}[scale=.72]

\node at (-.5,.75)[left] {\small{$\la$}}; 	
\tgyoung(0cm,0cm,:::;;;,:;;;,;)
\draw[thick, NavyBlue, pattern=north east lines, pattern color=NavyBlue] (1.5,.5) rectangle (2,0);
\add{1}{3}
\add{2}{2}

\begin{scope}[xshift=3.75cm]
\tgyoung(0cm,0cm,:::;;;,:;;;,;)
\draw[thick, NavyBlue, pattern=north east lines, pattern color=NavyBlue] (1.5,.5) rectangle (2,0);
\add{1}{3}
\add{5}{1}
\end{scope}

\begin{scope}[xshift=7.5cm]
\tgyoung(0cm,0cm,:::;;;,:;;;,;)
\draw[thick, NavyBlue, pattern=north east lines, pattern color=NavyBlue] (1.5,.5) rectangle (2,0);
\add{2}{2}
\add{3}{2}
\end{scope}

\begin{scope}[xshift=11.25cm]
\tgyoung(0cm,0cm,:::;;;,:;;;,;)
\draw[thick, NavyBlue, pattern=north east lines, pattern color=NavyBlue] (1.5,.5) rectangle (2,0);
\add{2}{2}
\add{5}{1}
\end{scope}

\begin{scope}[xshift=15cm]
\tgyoung(0cm,0cm,:::;;;,:;;;,;)
\draw[thick, NavyBlue, pattern=north east lines, pattern color=NavyBlue] (1.5,.5) rectangle (2,0);
\add{5}{1}
\add{6}{1}
\end{scope}

\begin{scope}[yshift=-2.5cm]	
\node at (-.5,.75)[left] {\small{$\wh{\LS}_{\mu,\nu,2}(\la)$}};
\tgyoung(0cm,0cm,:::;;;,:;;;,;)
\draw[thick, red, pattern=north west lines, pattern color=red] (1.5,.5) rectangle (2,1);

\begin{scope}[xshift=3.75cm]
\tgyoung(0cm,0cm,:::;;;,:;;;,;)
\draw[thick, red, pattern=north west lines, pattern color=red] (1.5,.5) rectangle (2,1);
\remove{3}{2}
\end{scope}

\begin{scope}[xshift=7.5cm]
\tgyoung(0cm,0cm,:::;;;,:;;;,;)
\draw[thick, red, pattern=north west lines, pattern color=red] (1.5,.5) rectangle (2,1);
\remove{1}{3}
\end{scope}

\begin{scope}[xshift=11.25cm]
\tgyoung(0cm,0cm,:::;;;,:;;;,;)
\draw[thick, red, pattern=north west lines, pattern color=red] (1.5,.5) rectangle (2,1);
\remove{1}{3}
\remove{3}{2}
\end{scope}

\begin{scope}[xshift=15cm]
\tgyoung(0cm,0cm,:::;;;,:;;;,;)
\draw[thick, red, pattern=north west lines, pattern color=red] (1.5,.5) rectangle (2,1);
\remove{2}{2}
\remove{3}{2}
\end{scope}
\end{scope}

\draw (-3.25,-.5) -- (18,-.5);
\draw (-.35,1.5) -- (-.35,-2.5);
\end{tikzpicture}
\end{center}
\caption{\label{fig:extended LS} For $\mu=(3,1)$ and $\nu=(6,4,1)$ the map $\wh{\LS}_{\mu,\nu,2}$. By comparing to \cref{fig:comparison BK and LS} we see that it differs from $\LS_{\mu,\nu,2}$.}
\end{figure}
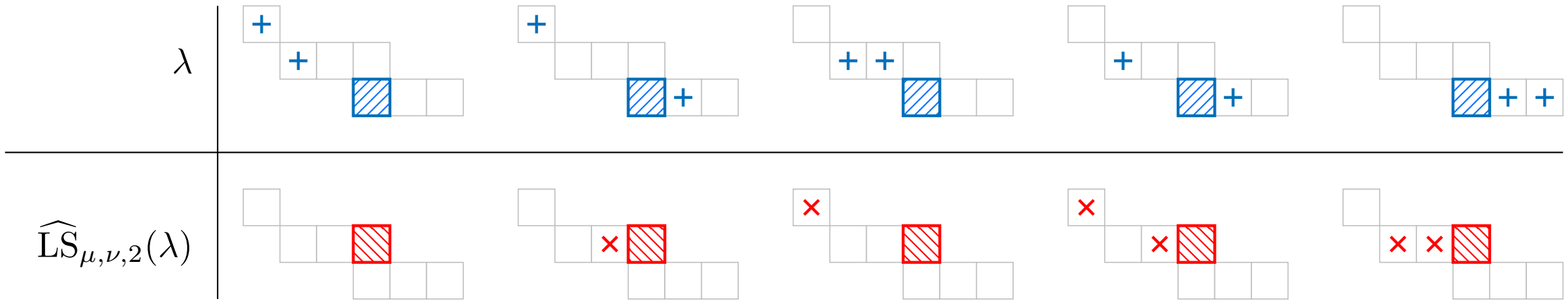

\section{Background on Macdonald polynomials}
\label{sec:Macdonalds}

\begin{figure}
\begin{center}
\begin{tikzpicture}
\Yboxdim{16 pt}
\Ylinecolour{lightgray}
\tyng(0,0,8,6,3,3)
\Ylinecolour{black}
\tgyoung(0pt,0pt,:;)
\node at (24pt,8pt) {$c$};
\node at (80pt,8pt) {$a_\lambda(c)$};
\draw[->] (94pt,8pt) -- (122pt,8pt);
\draw[->] (66pt,8pt) -- (38pt,8pt);
\node at (24pt,40pt) {$\ell_\lambda(c)$};
\draw[<-] (24pt,20pt) -- (24pt,30pt);
\draw[->] (24pt,50pt) -- (24pt,60pt);
\end{tikzpicture}
\end{center}
\caption{\label{fig:Young diagram}The Young diagram of the partition $\la = (8,6,3,3)$ with the cell $c=(2,1)$ marked. The arm length is $a_\la(c)=6$ and the leg length $\ell_\la(c)=3$.}
\end{figure}
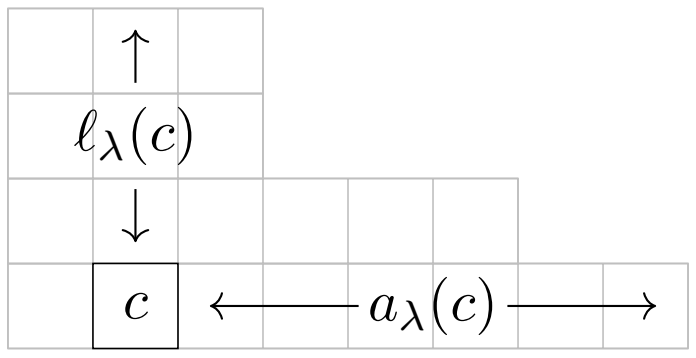

Similarly to Schur polynomials, the original definition of the \emph{Macdonald symmetric polynomial} $P_\la(\x_n;q,t)$ and their dual $Q_\la(\x_n;q,t)$ by Macdonald \cite{Macdonald88} was not combinatorial: they were defined as the orthogonal basis obtained by applying the Gram--Schmidt orthogonalisation to the monomial symmetric polynomials with respect to the dominance ordering and the Macdonald inner product $\langle \cdot , \cdot\rangle_{q,t}$. Their importance is partially due to the fact that they can be seen as \textit{master symmetric polynomials}, as they specialise to multiple families of symmetric polynomials, among others \emph{Hall--Littlewood polynomials} $P_\la(\x;t)$, \emph{$q$-Whittaker polynomials} $W_\la(\x;q)$, \emph{Jack polynomials} $P_\la(\x;\alpha)$, and Schur polynomials $s_\la(\x)$
\begin{align*}
P_\la(\x;t)&= P_\la(\x;0,t),\\
W_\la(\x;q)&= P_\la(\x;q,0), \\
P_\la(\x;\alpha)&= \lim_{t\rightarrow 1}P_\la(\x;t^\alpha,t), \\
s_\la(\x)&= P_\la(\x;q,q).
\end{align*} 
As we explain next, there is a combinatorial description using SSYTs for Macdonald polynomials; we follow the notation used in \cite[Chapter VI]{Macdonald95}.
For a partition $\la$ and a cell\footnote{Note that we use Cartesian coordinates.} $c=(x,y) \in \la$ define $a_\la(c)$ as the \emph{arm length} of $c$ and $\ell_\la(c)$ as the \emph{leg length} of $c$ with respect to $\la$
\[
a_\lambda(c)= \lambda_y-x, \qquad \qquad
\ell_\lambda(c)=\lambda_x^\prime-y,
\]
compare to \cref{fig:Young diagram} for an example.
For a cell $c \in \la$ we define the \emph{$(q,t)$-hook lengths}
\[
h_\la^\ell(c) = 1- q^{a_\la(c)}t^{\ell_\la(c)+1} \qquad
h_\la^a(c) =  1- q^{a_\la(c)+1}t^{\ell_\la(c)},
\]
and $h_\la^\ell(c) =h_\la^a(c) = 1$ for $c \notin \la$ and denote their ratio $b_\la(c)$ as
\[
b_\la(c) = \frac{h_\la^\ell(c)}{h_\la^a(c)}.
\]
For two partitions $\mu \subseteq \la$  define $\psi_{\la/\mu}(q,t)$ and  $\varphi_{\la/\mu}(q,t)$ as
\[
\psi_{\la/\mu}(q,t) = \prod_{c \in \mc{R}_{\la/\mu}-\mc{C}_{\la/\mu}} \frac{b_\mu(c)}{b_\la(c)}, \qquad \qquad
\varphi_{\la/\mu}(q,t) = \prod_{c \in \mc{C}_{\la/\mu}} \frac{b_\la(c)}{b_\mu(c)},
\]
where $\mc{R}_{\la/\mu}$ (resp., $\mc{C}_{\la/\mu}$) is the set of all cells $c\in \la$ lying in the same row (resp., column) as a cell of $\la/\mu$.

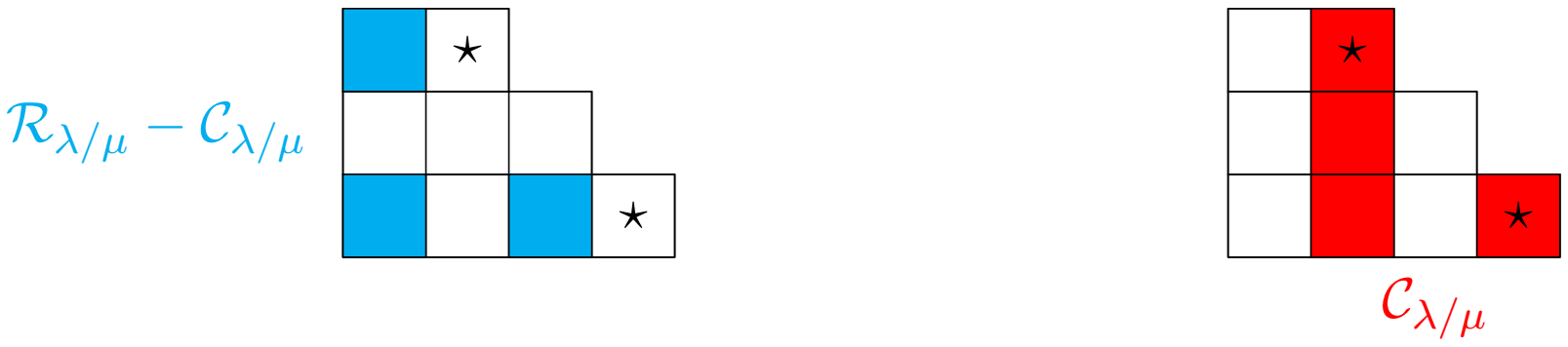
\begin{figure}
\begin{center}
\begin{tikzpicture}
	\Yboxdim{16 pt}
	\Ylinecolour{black}
	
\tyng(0,0,4,3,2)
\Ycyan \tgyoung(0pt,0pt,;:;,,;)
\node at (3.5*16pt,.5*16pt) {$\star$};
\node at (1.5*16pt,2.5*16pt) {$\star$};
\node at (-36pt,1.5*16pt) {\color{cyan}{$\mc{R}_{\la/\mu}-\mc{C}_{\la/\mu}$}};	
	
\begin{scope}[xshift=6cm]
\Ywhite
\tyng(0,0,4,3,2)
\Yred \tgyoung(0pt,0pt,:;:;,:;,:;)
\node at (3.5*16pt,.5*16pt) {$\star$};
\node at (1.5*16pt,2.5*16pt) {$\star$};
\node at (2.5*16pt,-10pt) {\color{red}{$\mc{C}_{\la/\mu}$}};
\end{scope}	
\end{tikzpicture}
\end{center}
\caption{\label{fig: lambda mu} For $\la=(4,3,2)$ and $\mu=(3,3,1)$ the skew diagram $\la/\mu$ consists of the cells with a $\,\star\,$ entry. The cells of $\mc{R}_{\lambda/\mu}-\mc{C}_{\lambda/\mu}$ and $\mc{C}_{\lambda/\mu}$ are coloured blue (left) and red (right), respectively.}
\end{figure}
\begin{ex}
For $\la = (4,3,2)$ and $\mu = (3,3,1)$ as in \cref{fig: lambda mu}, we have
\[
\psi_{\la/\mu}(q,t)= 
\dfrac{b_{\mu}(1,1)b_{\mu}(1,3)b_{\mu}(3,1)}{b_{\la}(1,1)b_{\la}(1,3)b_{\la}(3,1)}
=\dfrac{(1-t)(1-q^{2})(1-t^{2})(1-q^{2}t)(1-q^{2}t^{3})(1-q^{4}t^{2})}
{(1-q)(1-qt)^2((1-q^{3}t^{2})1-qt^{2})(1-q^{3}t^{3})},
\]
\[
\vp_{\la/\mu}(q,t) = \dfrac{b_\la(2,1)b_\la(2,2)b_\la(2,3)b_\la(4,1)}{b_\mu(2,1)b_\mu(2,2)}=
\dfrac{(1-t)^2(1-q^2)(1-q^2t^3)}{(1-q)^2(1-qt)(1-q^3t^2)}.
\]
\end{ex}

Given a semistandard Young tableaux $T$, we define the rational functions
\[
\psi_T(q,t):=\prod_{i\geq 1}\psi_{T^{(i)}/T^{(i-1)}}(q,t), \qquad
\varphi_T(q,t):=\prod_{i\geq 1}\varphi_{T^{(i)}/T^{(i-1)}}(q,t),
\]
where $T^{(i)}$ denotes the shape of $T$ restricted to entries at most $i$, as in previous sections.
\begin{thm}[{\cite[Chapter VI (7.13, 7.13')]{Macdonald95}}]
The Macdonald symmetric polynomials can be expressed using semistandard Young tableaux as
\begin{align}
P_\la(\x_n;q,t) = \sum_{T \in \SSYT(\la,n)}\psi_T(q,t) \x^T, \\
Q_\la(\x_n;q,t) = \sum_{T \in \SSYT(\la,n)}\varphi_T(q,t) \x^T.
\end{align}
\end{thm}
While the above is a consequence of the original definition of Macdonald symmetric functions, we aim to take a combinatorial approach and therefore view it as their definition.
Analogously to Schur polynomials, we rephrase the definition of Macdonald polynomials, i.e., a Macdonald symmetric polynomials in a finite number of variables, by using up and down operators.
Define the \emph{$(q,t)$-up operator} $U_x(q,t)$ and \emph{$(q,t)$-down operator} $D_y(q,t)$ as 
\begin{equation}
U_x(q,t) \la = \sum_{\nu \succ \la} \psi_{\nu/\la}(q,t) \x^{|\nu/\la|}, \qquad \qquad
D_y(q,t) \la = \sum_{\mu \prec \la} \varphi_{\la/\mu}(q,t) \y^{|\la/\mu|}.
\end{equation}
It is immediate that Macdonald polynomials satisfy
\begin{align}
\label{eq:P via up}
P_\la(\x_n;q,t) &= \left\langle U_{x_n}(q,t) \cdots U_{x_1}(q,t) \emptyset,\la  \right\rangle, \\
\label{eq:Q via up}
Q_\la(\x_n;q,t) &= \left\langle D_{x_1}(q,t) \cdots D_{x_n}(q,t) \la,\emptyset \right\rangle.
\end{align}
\begin{thm}
\label{thm:qt commuations}
The up and down operators satisfy the commutation relations
\begin{align}
\label{eq:upup commutation}
U_{y}(q,t) U_{x}(q,t) &= U_{x}(q,t)U_{y}(q,t), \\
\label{eq:dodo commutation}
D_{y}(q,t) D_{x}(q,t) &= D_{x}(q,t)D_{y}(q,t), \\
\label{eq:updo commutation}
D_{y}(q,t) U_{x}(q,t) &= \frac{(txy;q)_\infty}{(xy;q)_\infty}U_{x}(q,t)D_{y}(q,t), 
\end{align}
where $(\alpha,q)_\infty= (1-\alpha)(1-q \alpha)(1-q^2 \alpha)\cdots$ is the \emph{infinite Pochhammer symbol}.
\end{thm}

Again, this theorem is a well known consequence of the original definition of Macdonald polynomials. Our aim is however a combinatorial proof.
Note that each equation of the above theorem is equivalent to a certain known property of the Macdonald polynomials as we now explain.  It is immediate that \eqref{eq:upup commutation} and \eqref{eq:dodo commutation} are equivalent to the symmetry of $P_\la(\x;q,t)$ and $Q_\la(\x;q,t)$ respectively. Furthermore it is not difficult to see that \eqref{eq:upup commutation} and \eqref{eq:dodo commutation} are actually equivalent to each other. Indeed,  for two partitions $\mu \prec \la$ we have
\[
\langle U_x \mu,\la \rangle = 
\frac{b_\mu}{b_\la}
\langle D_x \la,\mu \rangle,
\]
with $b_\la:=\prod_{c \in \la}b_\la(c)$. Hence we have for each pair  $\mu \subseteq \nu$
\[
\langle U_yU_x \mu,\nu \rangle =
 \sum_{\mu \prec \la \prec \nu}
 \langle U_x \mu,\la \rangle \langle U_y \la,\nu \rangle
 =
 \sum_{\mu \prec \la \prec \nu} 
 \frac{b_\mu}{b_\la}\langle D_x \la,\mu \rangle
 \frac{b_\la}{b_\nu} \langle D_y \nu,\la \rangle
 = \frac{b_\mu}{b_\nu}\langle D_yD_x \nu,\mu \rangle.
\]
As a consequence, the commutativity of the up operators implies the commutativity of the down operators. Analogously to the paragraph after \eqref{eq:comm_rel_up_down-down_up}, Equation \eqref{eq:updo commutation} is equivalent to the skew Cauchy identity \cite[Chapter VI, Example 6(a)]{Macdonald95}
\[
\sum_{\nu} P_{\nu/\rho}(\x_n;q,t) Q_{\nu/\la}(\y_m;q,t) = 
\prod_{\substack{1 \leq i \leq n \\ 1 \leq j \leq m}} 
\frac{(tx_iy_j;q)_\infty}{(x_iy_j;q)_\infty}
\sum_{\mu} P_{\la/\mu}(\x_n;q,t)Q_{\rho/\mu}(\y_m;q,t),
\]
where the sums are over all partitions $\nu$ and $\mu$ respectively.\medskip

In order to prove \cref{thm:qt commuations} combinatorially, it suffices to show that 
\begin{equation}
\label{eq:UU inner prod}
\langle U_{y}(q,t) U_{x}(q,t)\mu, \nu\rangle
=
\langle U_{x}(q,t)U_{y}(q,t) \mu, \nu\rangle,
\end{equation}
for all partitions $\mu \subseteq \nu$ and
\begin{equation}
\label{eq:UD inner prod}
\langle D_{y}(q,t) U_{x}(q,t) \rho,\la\rangle
=
 \frac{(txy;q)_\infty}{(xy;q)_\infty}\langle U_{x}(q,t)D_{y}(q,t) \rho,\la\rangle,
\end{equation}
for all partitions $\la,\rho$. 
We also consider the following variation of \eqref{eq:UU inner prod} which might seem artificial, but leads us to a $(q,t)$-generalisation of $\wh{\BK}$ instead of $\BK$
\begin{equation}
\label{eq:UU inner prod hat}
\left\langle \frac{(txy^{-1};q)_\infty}{(xy^{-1};q)_\infty} U_{y}(q,t) U_{x}(q,t)\mu, \nu\right\rangle
=
\left\langle \frac{(txy^{-1};q)_\infty}{(xy^{-1};q)_\infty} U_{x}(q,t)U_{y}(q,t) \mu, \nu\right\rangle.
\end{equation}
As described in the introduction, these identities can not be proven using weight-preserving bijections, which leads us to our next section.

\section{Equivalence of probabilistic bijections}
\label{sec:equivalence}

\subsection{Probabilistic bijections}

The following concept was first defined by Bufetov and Petrov \cite{BufetovPetrov19} using the term `bijectivization'. Let $X$ and $Y$ be finite sets equipped with weight functions $\omega : X \rightarrow A$, $\ov{\omega} : Y \rightarrow A$, where $A$ is an algebra. A \emph{probabilistic bijection} from $(X,\omega)$ to $(Y,\ov{\omega})$ is a pair of maps $\mc{P},\ov{\mc{P}} : X \times Y \rightarrow A$ satisfying the following conditions.
\begin{enumerate}
\item For each $x \in X$, $\displaystyle \sum_{y \in Y} \mc{P}(x,y) = 1$.
\item For each $y \in Y$, $\displaystyle \sum_{x \in X} \ov{\mc{P}}(x,y) = 1$.
\item For each $x \in X$ and $y \in Y$, $\displaystyle \omega(x)\mc{P}(x,y) = \ov{\mc{P}}(x,y)\ov{\omega}(y)$. 
\end{enumerate}
We refer to the third condition as the \emph{compatibility condition}.
We follow the convention of \cite{AignerFrieden22} and write $\mc{P}(x \rightarrow y)$ for $\mc{P}(x,y)$ and $\ov{\mc{P}}(x \leftarrow y)$ for $\ov{\mc{P}}(x,y)$ and call them the \emph{forward probability} and \emph{backward probability} respectively. The intuition for a probabilistic bijection is that it generalises the notion of a bijection and its inverse map. The forward probability describes the formal probability of $x$ being mapped to $y$, and the backwards probability the formal probability that $y$ is mapped back to $x$. The next lemma underlines this intuition since a probabilistic bijection implies that the underlying sets have the same weighted sums.

\begin{lem}
\label{lem:prob bij}
If $\mc{P},\ov{\mc{P}}$ is a probabilistic bijection between $(X,\omega)$ and $(Y,\ov{\omega})$, then
\[
\sum_{x \in X}\omega(x) = \sum_{y \in Y}\ov{\omega}(y).
\]
\end{lem}
\begin{proof}
Using properties (1), (3), and (2) successively, we compute
\[
\sum_{x \in X} \omega(x) = \sum_{x \in X} \sum_{y \in Y} \omega(x) \mc{P}(x \rightarrow y) = \sum_{y \in Y} \sum_{x \in X} \ov{\mc{P}}(x \leftarrow y) \ov{\omega}(y) = \sum_{y \in Y} \ov{\omega}(y). \qedhere
\]
\end{proof}

In the remainder of this subsection, we translate \cref{thm:qt commuations} into the language of weighted sets.
Denote by $\fqt{k}$ the fraction $\fqt{k}:=\frac{(t;q)_{k}}{(q;q)_{k}}$ where $(\alpha;q)_k=(1-\alpha)(1-q \alpha)\cdots (1-q^{k-1}\alpha)$ is the Pochhammer symbol. For readability we omit the indices $q,t$ if they are clear from context and write $\f{k}$ instead.
For partitions $\mu \prec \la,\rho \prec \nu$ we define the weights for the Bender--Knuth setting 
\begin{align*}
\omega_{\mu,\nu}^{\BK}(\la) &= \psi_{\nu/\la}(q,t) \psi_{\la/\mu}(q,t), \qquad \qquad
 \omega_{\mu,\nu,k}^{\wh{\BK}}(\la) =  \omega_{\mu,\nu}^{\BK}(\la) \f{k-|\la/\lap|},
\\
\ov{\omega}_{\mu,\nu}^{\BK}(\rho) &= \psi_{\nu/\rho}(q,t) \psi_{\rho/\mu}(q,t),  \qquad \qquad
 \ov{\omega}_{\mu,\nu,k}^{\wh{\BK}}(\rho) =  \ov{\omega}_{\mu,\nu}^{\BK}(\rho) \f{k-|\rhom/\rho|},
\end{align*}
and for the RSK setting
\begin{align*}
\omega_{\la,\rho,k}^{\RSK}(\mu) &= \psi_{\la/\mu}(q,t)\vp_{\rho/\mu}(q,t)
\f{k-|(\la\cap \rho)/\mu|},
\\
\ov{\omega}_{\la,\rho,k}^{\RSK}(\nu) &= \psi_{\nu/\rho}(q,t)\vp_{\nu/\la}(q,t).
\end{align*}
By using the sets defined in \cref{sec:BK-LS}, we can rewrite \eqref{eq:UU inner prod}, \eqref{eq:UD inner prod}, and \eqref{eq:UU inner prod hat} using weighted sets as follows. By taking the coefficient of $x^{|\lap/\mu|+k}y^{|\rhom/\mu|-k}$ in \eqref{eq:UU inner prod}, we obtain 
    \begin{equation}
    \label{eq:UU weighted set version}
    \sum_{\la \in \mc{S}^{\BK}(\mu,\nu,k)} \omega_{\mu,\nu}^{\BK}(\la)
    = 
    \sum_{\rho \in \mc{R}^{\BK}(\mu,\nu,k)} \ov{\omega}_{\mu,\nu}^{\BK}(\rho).
    \end{equation}
The coefficient of $x^{|(\la \cup \rho)/\rho|+k}y^{|(\la \cup \rho)/\la|+k}$ in \eqref{eq:UD inner prod} yields
    \begin{equation}
    \label{eq:UD weighted set version}
    \sum_{\mu \in \bigcup\limits_{0 \leq i \leq k}\mc{R}^{\RSK}(\la,\rho,i)} \omega_{\la,\rho,k}^{\RSK}(\mu)
    = 
    \sum_{\nu \in \mc{S}^{\RSK}(\la,\rho,k)} \ov{\omega}_{\la,\rho,k}^{\RSK}(\nu),
    \end{equation}
    where we used that $\frac{(tz;q)_\infty}{(z;q)_\infty} = \sum_{k \geq 0 } \fqt{k}z^k$ (c.f. \cite[Chapter VI.2, Exercise 1]{Macdonald95}).
By taking the coefficient of $x^{|\lap/\mu|+k}y^{|\rhom/\mu|-k}$ in \eqref{eq:UU inner prod hat}, we obtain
    \begin{equation}
    \label{eq:UU weighted set version hat}
    \sum_{\la \in \bigcup\limits_{0 \leq i \leq k} \mc{S}^{\BK}(\mu,\nu,i)} \omega_{\mu,\nu,k}^{\wh{\BK}}(\la)
    = 
    \sum_{\rho \in \bigcup\limits_{0 \leq i \leq k}\mc{R}^{\BK}(\mu,\nu,i)} \ov{\omega}_{\mu,\nu,k}^{\wh{\BK}}(\rho).
    \end{equation}

\subsection{Taking Macdonald weights to infinity}
To extend \cref{prop:RSK=BK} to the Macdonald polynomial setting, we first have to show that there is a well-defined extension of the weights $\psi,\vp$ to shapes with first part being $\infty$. In the following lemma we actually take one more step and express the relevant limits of the Macdonald weights using the usual weights. Note that we are using the $(q)$-adic topology on the ring of formal power series, i.e., $\lim_{l \rightarrow \infty}q^l =0$.

\begin{lem}
\label{lem:limit of weights}
Let $\mu \prec \la$ be two partitions and $m$ a non-negative integer, then
\begin{align}
\label{eq:psi double lim}
\lim_{l \rightarrow \infty} \left(\psi_{\la^{(l+m)}/\mu^{(l)}}(q,t) \right) &= \psi_{\la/\mu}(q,t)\f{m}, \\
\label{eq:psi lim}
\lim_{l \rightarrow \infty} \left(\psi_{\mu^{(l)}/\la}(q,t) \right) &= \vp_{\la/\mu}(q,t), \\
\label{eq:phi lim}
\lim_{l \rightarrow \infty} \left(\vp_{\mu^{(l)}/\la}(q,t) \right) &= 
\psi_{\la/\mu}(q,t)\f{\infty},
\end{align}
\end{lem}
\begin{proof}
\textbf{Ad \eqref{eq:psi double lim}.} 
We decompose the cells of $\la^{(l+m)}$ into three zones, compare to \cref{fig:Zones},
\begin{itemize}
\item Zone 1: all cells $ c=(i,j)$ with $j \geq 2$,
\item Zone 2: all cells $c=(i,1)$ with $i \leq \la_1$,
\item Zone 3: all cells $c=(i,1)$ with $i > \la_1$.
\end{itemize}
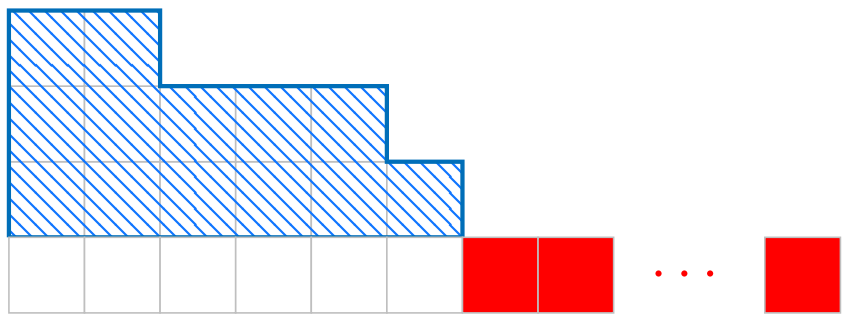
\begin{figure}
\begin{center}
\begin{tikzpicture}
\tgyoung(0cm,0cm,,;;;;;;,;;;;;,;;)
\draw[thick, NavyBlue, pattern=north west lines, pattern color=NavyBlue] (0,.5) -- (0,2) -- (1,2) -- (1,1.5) -- (2.5,1.5) -- (2.5,1) -- (3,1) -- (3,.5) -- (0,.5);
\Ywhite
\tgyoung(0cm,0cm,;;;;;;)
\Yred
\tgyoung(0cm,0cm,::::::;;::;)
\node[red] at (4.5,.25) {$\cdots$};
\end{tikzpicture}
\caption{\label{fig:Zones} The three zones for $\la=(6,5,2)$, where the zones are shaded blue, left empty and coloured red respectively.}
\end{center}
\end{figure}
It is immediate that restricting the product in the definition of $\psi_{\la^{(l+m)}/\mu^{(l)}}(q,t)$ to cells in the first zone yields  $\psi_{\la/\mu}(q,t)$.
The contribution to $\psi_{\la^{(l+m)}/\mu^{(l)}}(q,t)$ of a cell $c$ in the second zone is of the form
\begin{multline*}
\frac{b_{\mu^{(l)}}(c)}{b_{\la^{(l+m)}}(c)} = 
\frac{(1-q^{l-\alpha}t^{\beta+1})(1-q^{l+m-\alpha+1}t^{\beta+\delta})}
{(1-q^{l-\alpha+1}t^{\beta})(1-q^{l+m-\alpha}t^{\beta+\delta+1})} \\=
1+q^{l-\alpha}t^{\beta}\left( 
-t+q+q^{m}t^{\delta+1}-q^{m+1}t^{\delta} \pm \text{higher order terms in }q
\right),
\end{multline*}
for appropriate values $\alpha,\beta,\delta \in \bb{N}$. Hence the contribution of a cell in the second zone is in the limit $l \rightarrow \infty$ equal to $1$. Since there are only finitely many cells in this zone, the contribution of the second zone is equal to $1$.
For the third zone, label the cells from right to left by $c_1,\ldots c_{l+m-\la_1}$. Then the contribution of the third zone is equal to
\[
\prod_{i=1}^{l-\la_1} \frac{b_{\mu^{(l)}}(c_{m+i})}{b_{\la^{(l+m)}}(c_{m+i})}
= \prod_{i=1}^{l-\la_1}  \frac{(1-q^{i-1}t)(1-q^{m+i})}{(1-q^i)(1-q^{m+i-1}t)} \xrightarrow{l \rightarrow \infty }
\fqt{m}.
\]
Combining the contributions of the three zones yields the assertion.
\medskip

\textbf{Ad \eqref{eq:psi lim}.}
For a cell $c \notin (\mc{C}_{\mu^{(l)}/\la} \cup \mc{R}_{\mu^{(l)}/\la})$ holds $\ell_{\mu^{(l)}}(c)=\ell_{\la}(c)$ and $a_{\mu^{(l)}}(c)=a_\la(c)$, i.e., $b_{\mu^{(l)}}(c)=b_{\la}(c)$. We can therefore replace the condition $c \in \mc{R}_{\mu^{(l)}/\la}-\mc{C}_{\mu^{(l)}/\la}$ in the definition of $\psi_{\mu^{(l)}/\la}(q,t)$ through $c \notin \mc{C}_{\mu^{(l)}/\la}$. Since both $\la/\mu$ and $\mu^{(l)}/\la$ are horizontal strips, $c \notin \mc{C}_{\mu^{(l)}/\la}$ is equivalent to $c \in \mc{C}_{\la/\mu}$.
We can therefore write
\begin{multline*}
\psi_{\mu^{(l)}/\la}(q,t) =
\prod_{c \in \mc{C}_{\la/\mu}} \frac{b_{\la}(c)}{b_{\mu^{(l)}}(c)}
=
\prod_{c \in \mc{C}_{\la/\mu}} \frac{b_{\la}(c)}{b_{\mu}(c)}
\prod_{(i,1) \in \mc{C}_{\la/\mu}} \frac{1}{b_{\mu^{(l)}}(i,1)}
\\=
\vp_{\la/\mu}(q,t)
\prod_{(i,1) \in \mc{C}_{\la/\mu}} \frac{1}{b_{\mu^{(l)}}(i,1)},
\end{multline*}
where we used the fact $b_{\mu^{(l)}}(\wh{c})=b_{\mu}(c)$ whenever $\wh{c}$ is the cell directly above $c$. Note that the last product is finite and each term is of the form 
\[
\frac{1-q^{l-\alpha+1}t^\beta}{1-q^{l-\alpha}t^{\beta+1}},
\]
with appropriate $\alpha,\beta \in \bb{N}$. Hence this product becomes $1$ in the limit $l\rightarrow \infty$ which yields the assertion.
\medskip

\textbf{Ad \eqref{eq:phi lim}.}
Using the equivalence of $c \in \mc{C}_{\mu^{(l)}/\la}$ and $c \notin \mc{C}_{\la/\mu}$, and the fact $b_{\mu^{(l)}}(\wh{c})=b_{\mu}(c)$, both stated above,
we obtain
\begin{equation}
\label{eq:phi lim intermediate}
\vp_{\mu^{(l)}/\la}(q,t) = \prod_{c \in \mc{C}_{\mu^{(l)}/\la}} \frac{b_{\mu^{(l)}}(c)}{b_\la(c)}
= 
 \prod_{c \in \la - \mc{C}_{\la/\mu}} \frac{b_\mu(c)}{b_\la(c)}
 \prod_{(i,1) \in \la - \mc{C}_{\la/\mu}} b_{\mu^{(l)}}(i,1)
 \prod_{i=\la_1+1}^{l} b_{\mu^{(l)}}(i,1).
\end{equation}
For a cell $c\in \la$ which is not in $\mc{R}_{\la/\mu} \cup \mc{C}_{\la/\mu}$, we have $b_\la(c)=b_\mu(c)$. Hence the first product on the right-hand side of \eqref{eq:phi lim intermediate} is equal to $\psi_{\la/\mu}(q,t)$. The second product is finite and the limit $l\rightarrow \infty$ is analogously to above equal to $1$. The third product can be rewritten as
\[
\prod_{i=\la_1+1}^{l} b_{\mu^{(l)}}(i,1) = 
\prod_{i=\la_1+1}^{l} \frac{1-q^{l-i} t}{1-q^{l-i+1}} =
\fqt{l-\la_1}
\xrightarrow{l \rightarrow \infty}
\fqt{\infty}. \qedhere
\]
\end{proof}

We obtain relations between the various weight fractions as a direct consequence of the above  lemma.
\begin{cor}
\label{cor:limit of weight frac}
Let $\mu \prec \la,\rho \prec \nu$ be partitions and $k$ a positive integer, then
\begin{equation}
\label{eq:lim of BK weights}
 \lim_{l \rightarrow \infty} \left(
\frac{\omega^{\BK}_{\rho,\la^{(l)}}(\nu)}{\ov{\omega}^{\BK}_{\rho,\la^{(l)}}\left(\mu^{(l-m)}\right)} \right)
=
\frac{\ov{\omega}^{\RSK}_{\la,\rho,k}(\nu)}{\omega^{\RSK}_{\la,\rho,k}(\mu)},
\end{equation}
holds for $m=k-|(\la\cap \rho)/\mu|$, and 
\begin{equation}
\label{eq:lim of RSK weights}
 \lim_{l \rightarrow \infty} \left(
\frac{\omega^{\RSK}_{\nu,\mu^{(l)},k}(\rho)}
{\ov{\omega}^{\RSK}_{\nu,\mu^{(l)},k}\left(\la^{(l+m)}\right)} \right)
=
\frac{\ov{\omega}_{\mu,\nu,k}^{\wh{\BK}}(\rho)}
{\omega_{\mu,\nu,k}^{\wh{\BK}}(\la) },
\end{equation}
holds for $m=k-|\la/\lap|$.
\end{cor}
\begin{proof}
Using the definitions of the weights and the previous lemma, we obtain
\begin{multline*}
 \lim_{l \rightarrow \infty} \left(
\frac{\omega^{\BK}_{\rho,\la^{(l)}}(\nu)}{\ov{\omega}^{\BK}_{\rho,\la^{(l)}}(\mu^{(l-m)})} \right)
=
 \lim_{l \rightarrow \infty} \left(
\frac{\psi_{\la^{(l)}/\nu}(q,t) \psi_{\nu/\rho}(q,t)}{\psi_{\la^{(l)}/\mu^{(l-m)}}(q,t) \psi_{\mu^{(l-m)}/\rho}(q,t)}
\right)\\
= \frac{\vp_{\nu/\la}(q,t)\psi_{\nu/\rho}(q,t)}{\f{m}\psi_{\la/\mu}(q,t) \vp_{\rho/\mu}(q,t)}
= \frac{\ov{\omega}^{\RSK}_{\la,\rho,k}(\nu)}{\omega^{\RSK}_{\la,\rho,k}(\mu)},
\end{multline*}
and further
\begin{multline*}
 \lim_{l \rightarrow \infty} \left(
\frac{\omega^{\RSK}_{\nu,\mu^{(l)}}(\rho)}{\ov{\omega}^{\RSK}_{\nu,\mu^{(l)}}\left(\la^{(l+m)}\right)} \right)
=
 \lim_{l \rightarrow \infty} \left(
\frac{\psi_{\nu/\rho}(q,t)\vp_{\mu^{(l)}/\rho}(q,t)\f{k-|(\nu \cap \mu^{(l)})/\rho|}}
{
\psi_{\la^{(l+m)}/\mu^{(l)}}(q,t)\vp_{\la^{(l+m)}/\nu}(q,t)
}
\right) \\
=
\frac{\psi_{\nu/\rho}(q,t)\psi_{\rho/\mu}(q,t)\f{k-|\rhom/\rho|}}
{\psi_{\la/\mu}(q,t)\psi_{\nu/\la}(q,t)\f{k-|\la/\lap|}}
=
\frac{\ov{\omega}_{\mu,\nu,k}^{\wh{\BK}}(\rho)}
{\omega_{\mu,\nu,k}^{\wh{\BK}}(\la) },
\end{multline*}
where we used $\nu \cap \mu^{(l)}= \rhom$ for the second equality.
\end{proof}

\subsection{Proof of the main theorem}
 In order to formulate our main theorem, we have to define what we mean with a $(q,t)$-lift of RSK or Bender--Knuth respectively.\medskip

A \emph{$(q,t)$-Bender--Knuth correspondence}, or $(q,t)$-$\BK$ for short, is a probabilistic bijection $\mc{P}^{\BK},\ov{\mc{P}}^{\BK}$ between the weighted sets
\[
\Big( \mc{S}^{\BK}(\mu,\nu,k) , \omega^{\BK}_{\mu,\nu}  \Big), \qquad
\Big( \mc{R}^{\BK}(\mu,\nu,k) , \ov{\omega}^{\BK}_{\mu,\nu}  \Big);
\] 
a \emph{$(q,t)$-RSK} is a probabilistic bijection $\mc{P}^{\RSK},\ov{\mc{P}}^{\RSK}$ between the weighted sets
\[
\Big( \bigcup_{0 \leq i \leq k}\mc{R}^{\RSK}(\la,\rho,i) , \omega^{\RSK}_{\la,\rho,k}  \Big), \qquad
\Big( \mc{S}^{\RSK}(\la,\rho,k) , \ov{\omega}^{\RSK}_{\la,\rho,k}  \Big);
\]
and a \emph{$(q,t)$-$\wh{\BK}$} is a probabilistic bijection $\mc{P}^{\wh{\BK}},\ov{\mc{P}}^{\wh{\BK}}$ between the weighted sets
\[
\Big( \bigcup_{0 \leq i \leq k}\mc{S}^{\BK}(\mu,\nu,i) , \omega^{\wh{\BK}}_{\mu,\nu,k}  \Big), \qquad
\Big( \bigcup_{0 \leq i \leq k}\mc{R}^{\BK}(\mu,\nu,i) , \ov{\omega}^{\wh{\BK}}_{\mu,\nu,k}  \Big).
\]
Moreover, we call any of these probabilistic bijections \emph{extendable} if their limits $l\rightarrow \infty$ exists whenever we replace $(\mu,\nu)$ by $(\mu,\nu^{(l)})$ or $(\la,\rho)$ by $(\la,\rho^{(l)})$ respectively.\medskip

Although currently, there is no explicit $(q,t)$-BK, $(q,t)$-RSK, or $(q,t)$-$\wh{\BK}$ known, our main theorem shows that such probabilistic bijections, are related to each other.

\begin{thm}
\label{thm:main}
\begin{enumerate}
\item[(i)]
Let $\la, \rho$ be partitions, $k$ a non-negative integer and $\mc{P}^{\BK},\ov{\mc{P}}^{\BK}$ an extendable $(q,t)$-BK. Then $\mc{P}^{\RSK},\ov{\mc{P}}^{\RSK}$ defined as
\begin{align}
\mc{P}^{\RSK}_{\la,\rho,k}(\mu \rightarrow \nu) &:=
\lim_{l \rightarrow \infty} \left( 
\ov{\mc{P}}^{\BK}_{\rho, \la^{(l)}}\left(\nu \leftarrow \mu^{(l-m(\mu))}\right)\right) , \\
\ov{\mc{P}}^{\RSK}_{\la,\rho,k}(\mu \leftarrow \nu) &:=
\lim_{l \rightarrow \infty} \left( 
\mc{P}^{\BK}_{\rho, \la^{(l)}}\left(\nu \rightarrow \mu^{(l-m(\mu))}\right)\right),
\end{align}
with $m(\mu)=k-|(\la\cap \rho)/\mu|$ is a $(q,t)$-RSK.

\item[(ii)]
Let $\mu,\nu$ be two partitions, $k$ a non-negative integer and $\mc{P}^{\RSK},\ov{\mc{P}}^{\RSK}$ an extendable $(q,t)$-RSK. Then $\mc{P}^{\wh{\BK}},\ov{\mc{P}}^{\wh{\BK}}$ defined as
\begin{align}
\mc{P}^{\wh{\BK}}_{\mu,\nu,k}(\la \rightarrow \rho) &:=
\lim_{l \rightarrow \infty} \left( 
\ov{\mc{P}}^{\RSK}_{\nu, \mu^{(l)},k}\left(\rho \leftarrow \la^{(l+\wh{m}(\la))}\right)\right) , \\
\ov{\mc{P}}^{\wh{\BK}}_{\mu,\nu,k}(\la \leftarrow \rho) &:=
\lim_{l \rightarrow \infty} \left( 
\mc{P}^{\RSK}_{\nu, \mu^{(l)},k}\left(\rho \rightarrow \la^{(l+\wh{m}(\la))}\right)\right) ,
\end{align}
with $\wh{m}(\la)=k-|\la/\lap|$ is a $(q,t)$-$\wh{BK}$.
\end{enumerate}.
\end{thm}
\begin{proof}
\textbf{Ad (i).}
By assumption the limits $l \rightarrow \infty$ are well-defined and hence we have to show that both $\mc{P}^{\RSK}$ and $\ov{\mc{P}}^{\RSK}$ form a probabilistic bijection. First we prove the compatibility condition. Since all weights are non-zero, the compatibility condition of $\mc{P}^{\BK}_{\rho, \la^{(l)}},\ov{\mc{P}}^{\BK}_{\rho, \la^{(l)}}$ imply that $\mc{P}^{\RSK}_{\la,\rho,k}(\mu \rightarrow \nu) =0$ if and only if $\ov{\mc{P}}^{\RSK}_{\la,\rho,k}(\mu \leftarrow \nu) =0$. If both are equal to $0$, they satisfy the compatibility condition, hence we assume that they are non-zero. From \cref{cor:limit of weight frac} we obtain
\begin{multline*}
\frac{\mc{P}^{\RSK}_{\la,\rho,k}(\mu \rightarrow \nu)}{\ov{\mc{P}}^{\RSK}_{\la,\rho,k}(\mu \leftarrow \nu) }
=
 \lim_{l \rightarrow \infty} \left(
\frac{\ov{\mc{P}}^{\BK}_{\rho, \la^{(l)}}\left(\nu \leftarrow \mu^{(l-m(\mu))}\right)}{\mc{P}^{\BK}_{\rho, \la^{(l)}}\left(\nu \rightarrow \mu^{(l-m(\mu))}\right)} \right)
=
 \lim_{l \rightarrow \infty} \left(
\frac{\omega^{\BK}_{\rho,\la^{(l)}}(\nu)}{\ov{\omega}^{\BK}_{\rho,\la^{(l)}}\left(\mu^{(l-m(\mu))}\right)} \right)
=
\frac{\ov{\omega}^{\RSK}_{\la,\rho,k}(\nu)}{\omega^{\RSK}_{\la,\rho,k}(\mu)},
\end{multline*}
and therefore implies the compatibility condition.
For each $\mu \in \bigcup_{0 \leq i \leq k} \mc{R}^{\RSK}(\la,\rho,i)$, we have
\begin{multline*}
\sum_{\nu \in \mc{S}^{\RSK}(\la,\rho,k)} \mc{P}^{\RSK}_{\la,\rho,k}(\mu \rightarrow \nu) 
=
\sum_{\nu \in \mc{S}^{\RSK}(\la,\rho,k)}
\lim_{l \rightarrow \infty} \left( 
\ov{\mc{P}}^{\BK}_{\rho, \la^{(l)}}\left(\nu \leftarrow \mu^{(l-m(\mu))}\right)\right) \\
=
\lim_{l \rightarrow \infty} \left( 
\sum_{\nu \in \mc{S}^{\BK}(\rho,\la^{(l)},k)}
\ov{\mc{P}}^{\BK}_{\rho, \la^{(l)}}\left(\nu \leftarrow \mu^{(l-m(\mu))}\right)
\right) 
=1,
\end{multline*}
where we used \cref{lem:bij between limits}, \eqref{eq:lim of SBK}, and the fact that $\mc{P}^{\BK}, \ov{\mc{P}}^{\BK}$ is a $(q,t)$-BK.
For each $\nu \in \mc{S}^{\RSK}(\la,\rho,k)$, we have
\begin{multline*}
\sum_{\mu \in \bigcup\limits_{0 \leq i \leq k} \mc{R}^{\RSK}(\la,\rho,i)} \ov{\mc{P}}^{\RSK}_{\la,\rho,k}(\mu \leftarrow \nu) 
=
\sum_{\mu \in \bigcup\limits_{0 \leq i \leq k} \mc{R}^{\RSK}(\la,\rho,i)}
\lim_{l \rightarrow \infty} \left( 
\mc{P}^{\BK}_{\rho, \la^{(l)}}\left(\nu \rightarrow \mu^{(l-m(\mu))}\right)\right) \\
=
\lim_{l \rightarrow \infty} \left( 
\sum_{\mu \in \mc{R}^{\BK}(\rho,\la^{(l)},k)} \mc{P}^{\BK}_{\rho, \la^{(l)}}\left(\nu \rightarrow \mu\right)
\right) 
=1,
\end{multline*}
where we used \cref{lem:bij between limits}, \eqref{eq:lim of RBK}, and the fact that $\mc{P}^{\BK}, \ov{\mc{P}}^{\BK}$ is a $(q,t)$-BK.

\textbf{Ad (ii).} The proof is analogous to the first part. First, the limits $l \rightarrow \infty$ exist by definition and $\mc{P}^{\wh{\BK}}_{\mu,\nu,k}(\la \rightarrow \rho)=0$ is equivalent to $\ov{\mc{P}}^{\wh{\BK}}_{\mu,\nu,k}(\la \leftarrow \rho)=0$ since $\mc{P}^{\RSK},\ov{\mc{P}}^{\RSK}$ form a probabilistic bijection. Hence, we assume $\ov{\mc{P}}^{\wh{\BK}}_{\mu,\nu,k}(\la \leftarrow \rho) \neq 0$. Then \cref{cor:limit of weight frac} implies
\[
\frac{\mc{P}^{\wh{\BK}}_{\mu,\nu,k}(\la \rightarrow \rho) }{\ov{\mc{P}}^{\wh{\BK}}_{\mu,\nu,k}(\la \leftarrow \rho) }
=
 \lim_{l \rightarrow \infty} \left(
 \frac{\ov{\mc{P}}^{\RSK}_{\nu, \mu^{(l)},k}\left(\rho \leftarrow \la^{(l+\wh{m}(\la))}\right)}{\mc{P}^{\RSK}_{\nu, \mu^{(l)},k}\left(\rho \rightarrow \la^{(l+\wh{m}(\la))}\right)}
 \right)
=
 \lim_{l \rightarrow \infty} \left(
\frac{\omega^{\RSK}_{\nu,\mu^{(l)},k}(\rho)}
{\ov{\omega}^{\RSK}_{\nu,\mu^{(l)},k}\left(\la^{(l+\wh{m}(\la))}\right)} \right)
=
\frac{\ov{\omega}_{\mu,\nu,k}^{\wh{\BK}}(\rho)}
{\omega_{\mu,\nu,k}^{\wh{\BK}}(\la) },
\]
and hence proves the compatibility condition for $\mc{P}^{\wh{\BK}},\ov{\mc{P}}^{\wh{\BK}}$.
For each $\la \in \bigcup_{0 \leq i \leq k}\mc{S}^{\BK}(\mu,\nu,i)$ we have
\begin{multline*}
\sum_{\rho \in \bigcup\limits_{0 \leq i \leq k}\mc{R}^{\BK}(\mu,\nu,i)} \mc{P}^{\wh{\BK}}_{\mu,\nu,k}(\la \rightarrow \rho) =
\sum_{\rho \in \bigcup\limits_{0 \leq i \leq k}\mc{R}^{\BK}(\mu,\nu,i)}
\lim_{l \rightarrow \infty} \left( 
\ov{\mc{P}}^{\RSK}_{\nu, \mu^{(l)},k}\left(\rho \leftarrow \la^{(l+\wh{m}(\la))}\right)\right)
\\ =
\lim_{l \rightarrow \infty} \left( 
\sum_{\rho \in \bigcup\limits_{0 \leq i \leq k}\mc{R}^{\RSK}(\nu,\mu^{(l)},i)}
\ov{\mc{P}}^{\RSK}_{\nu, \mu^{(l)},k}\left(\rho \leftarrow \la^{(l+\wh{m}(\la))}\right)
\right)=1,
\end{multline*}
where we used \cref{lem:bij between limits}, \eqref{eq:lim of RRSK}, and the fact that $\mc{P}^{\RSK}, \ov{\mc{P}}^{\RSK}$ is a $(q,t)$-RSK. For each $\rho \in  \bigcup_{0 \leq i \leq k}\mc{R}^{\BK}(\mu,\nu,i)$ holds
\begin{multline*}
\sum_{\la \in \bigcup\limits_{0 \leq i \leq k}\mc{S}^{\BK}(\mu,\nu,i)} 
\ov{\mc{P}}^{\wh{\BK}}_{\mu,\nu,k}(\la \leftarrow \rho) =
\sum_{\la \in \bigcup\limits_{0 \leq i \leq k}\mc{S}^{\BK}(\mu,\nu,i)} 
\lim_{l \rightarrow \infty} \left( 
\mc{P}^{\RSK}_{\nu, \mu^{(l)},k}\left(\rho \rightarrow \la^{(l+\wh{m}(\la))}\right)\right)
\\ =
\lim_{l \rightarrow \infty} \left( 
\sum_{\la \in \mc{S}^{\RSK}(\nu,\mu^{(l)},k)}
\mc{P}^{\RSK}_{\nu, \mu^{(l)},k}\left(\rho \rightarrow \la\right)
\right) =1,
\end{multline*}
where we used \cref{lem:bij between limits}, \eqref{eq:lim of SRSK}, and the fact that $\mc{P}^{\RSK}, \ov{\mc{P}}^{\RSK}$ is a $(q,t)$-RSK.
\end{proof}

\begin{rem}
The above theorem implies that \cref{rem:sym implies Cauchy} can be lifted to the Macdonald polynomial setting under the assumption that the $(q,t)$-lifts of BK/LS and RSK are extendable, namely that  
    Macdonald polynomials are symmetric if and only if they satisfy the skew Cauchy identity. 

\end{rem}

\subsection{Closing the circle}
The goal of this subsection is to construct a $(q,t)$-BK correspondence given a $(q,t)$-$\wh{\BK}$ one. Beforehand, we need to introduce another approach for probabilistic bijections based on graphs.\medskip

We call a bipartite graph $G=(A\cup B,E)$ together with an edge weight $\omega_E$ which is non-zero for all edges a \emph{pb-graph} (probabilistic bijection graph).
For each probabilistic bijection $\mc{P},\ov{\mc{P}}$ between two weighted sets $(A,\omega)$ and $(B,\ov{\omega})$ we
 construct its corresponding pb-graph with vertex set $A\cup B$ and edges $(a,b)$ if $\mc{P}(a \rightarrow b) \neq 0$ or equivalently $\ov{\mc{P}}(a \leftarrow b) \neq 0$. Its edge weights are defined as $\omega_E(a,b) := \omega(a) \mc{P}(a \rightarrow b) =  \ov{\omega}(b) \ov{\mc{P}}(a \leftarrow b)$.
 On the other hand given a pb-graph $(A\cup B,E)$, we define its associated probabilistic bijection as follows. The weighted sets are $(A,\omega)$ and $(B,\ov{\omega})$ where we define
\[
\omega(a) = \sum_{b \in B}\omega_E(a,b), \qquad\qquad
\ov{\omega}(b) = \sum_{a \in A} \omega_E(a,b).
\]
Further, define the maps $\mc{P},\ov{\mc{P}}$ via
\[
\mc{P}(a \rightarrow b) = \begin{cases}
\omega_E(a,b)\omega(a)^{-1} & (a,b) \in E,\\
0 & (a,b) \notin E,
\end{cases} \qquad \quad
\ov{\mc{P}}(a \leftarrow b) = \begin{cases}
\omega_E(a,b)\ov{\omega}(b)^{-1} & (a,b) \in E,\\
0 & (a,b) \notin E,
\end{cases}
\]
It is immediate that $\mc{P},\ov{\mc{P}}$ is a probabilistic bijection from $(A,\omega)$ to $(B,\ov{\omega})$.\medskip

\begin{ex} In the graph below, we show the pb-graph for the weighted sets $(\{(2),(1,1)\},\omega_{(3,1)/(1)}^{\BK})$ and $(\{(2,1),(3)\},\ov{\omega}_{(3,1)/(1)}^{\BK})$ and the probabilistic bijection as described in \cref{tab:BK weight ex}.
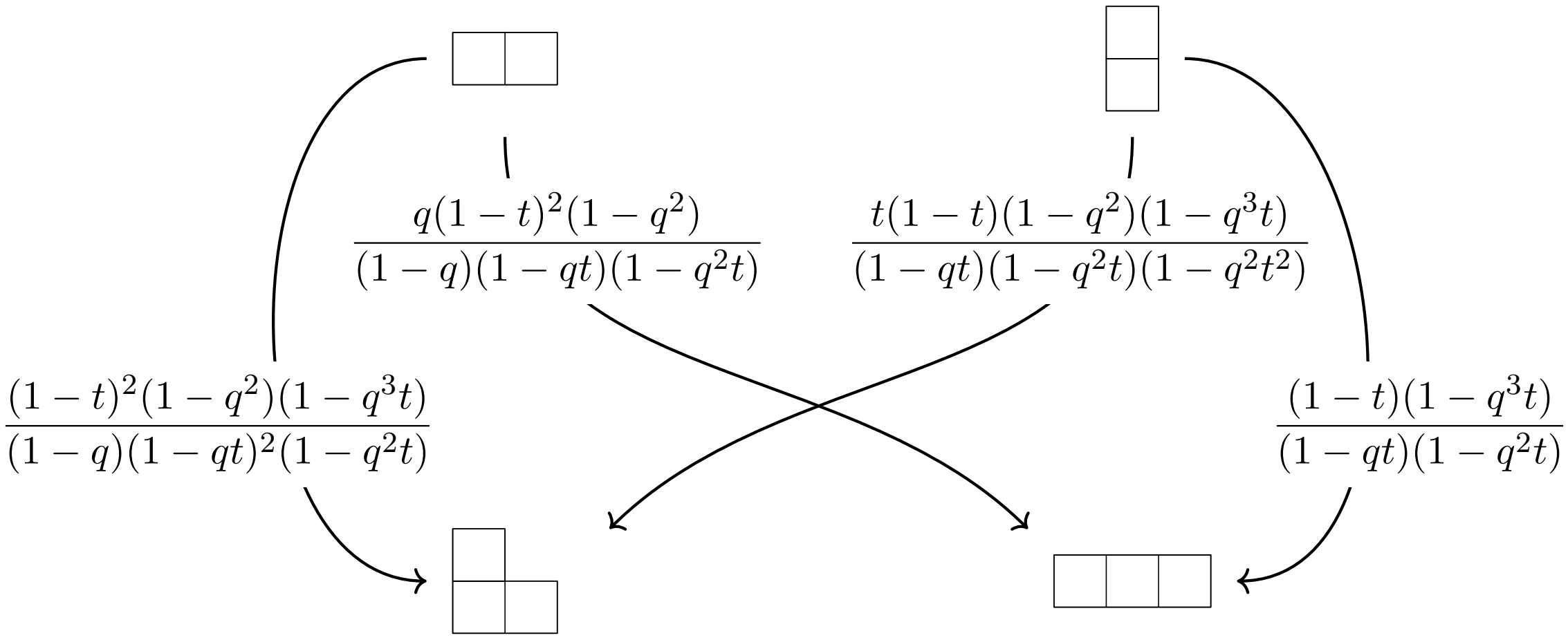
\begin{center}
\begin{tikzpicture}
\Yblack
\node at (0,5) {\yng(2)};
\node at (6,5) {\yng(1,1)};
\node at (0,0) {\yng(2,1)};
\node at (6,0) {\yng(3)};
\draw[thick,->] (-.75,5) to[out=180,in=180] (-.75,0);
\draw[thick,->] (0,4.25) to[out=270,in=135] (5,.5);
\node[fill=white] at (-2.75,1.5) {$\dfrac{(1-t)^2(1-q^2)(1-q^3t)}{(1-q)(1-qt)^2(1-q^2t)}$}; 
\node[fill=white] at (.5,3.25) {$\dfrac{q(1-t)^2(1-q^2)}{(1-q)(1-qt)(1-q^2t)}$}; 
\draw[thick,->] (6.5,5) to[out=0,in=0] (7,0);
\draw[thick,->] (6,4.25) to[out=270,in=45] (1,.5);
\node[fill=white] at (5.5,3.25) {$\dfrac{t(1-t)(1-q^2)(1-q^3t)}{(1-qt)(1-q^2t)(1-q^2t^2)}$}; 
\node[fill=white] at (8.75,1.5) {$\dfrac{(1-t)(1-q^3t)}{(1-qt)(1-q^2t)}$}; 
\end{tikzpicture}
\end{center}
\end{ex}

Given two weighted sets $(A_1,\omega_1)$, $(A_2,\omega_2)$ we define their disjoint union $(A_1 \cup A_2,\omega_{1}\cup \omega_2)$ via
\[
(\omega_{1}\cup \omega_2) (a) = \begin{cases}
\omega_1(a) & a \in A_1, \\
\omega_2(a) & a \in A_2.
\end{cases}
\]
In order to obtain an analogue of \cref{prop:RSK=BK LS2}, we have to solve the following problem. Given probabilistic bijections $\mc{P}_{1},\ov{\mc{P}}_{1}$ between $(A_1,\omega_1)$ and $(B_1,\ov{\omega}_1)$, and $\mc{P}_{1,2},\ov{\mc{P}}_{1,2}$ between $(A_1 \cup A_2,\omega_{1}\cup \omega_2)$ and $(B_1\cup B_2,\ov{\omega}_{1}\cup \ov{\omega}_2)$, we need to construct a probabilistic bijection $\mc{P}_{2},\ov{\mc{P}}_{2}$ between $(A_2,\omega_2)$ and $(B_2,\ov{\omega}_2)$ based on the given ones.

 Let $\wh{G}=(A_1 \cup A_2,B_1\cup B_2,E)$ be the pb-graph associated to $\mc{P}_{1,2},\ov{\mc{P}}_{1,2}$, where all edges $(a,b)\in E$ with $a \in A_1 \cup A_2$ and $b \in B_1\cup B_2$ are directed from $a$ to $b$. We add directed edges $(b,a)$ with $(a,b) \in A_1 \times B_1$ and define their weight $\omega_E(b,a) =\ov{\omega}_1(b) \ov{\mc{P}}(a \leftarrow b)$, i.e., directed versions of the edges in the pb-graph associated to $\mc{P}_1,\ov{\mc{P}}_1$.
Any cycle of $\wh{G}$ contains only vertices in $A_1$ and $B_1$ since there are no edges from $B_2$ and none to $A_2$, hence it contains at least one $(a_1,b_1)$ with $a_1 \in A_1$ and $b_1 \in B_1$. Given a cycle, we remove one edge $(a_1,b_1)$ from $\wh{G}$ and subtract its weight $\omega_E(b_1,a_1)$ from all other edges within this cycle. We continue this process until there are no cycles left in $\wh{G}$. Since the initial graph has finitely many edges, this stops after finitely many steps.
Call the resulting cycle-free graph $H$, its edge set $E_H$, and its edge weight $\omega_H$. By abuse of notation, we define further for a vertex $v$ in $H$ its outgoing weight $\omega_H(v)$ and incoming weight $\ov{\omega}_H(v)$ as 
\[
\omega_H(v) =\sum_{(v,w) \in E_H} \omega_H(v,w), \qquad \qquad
\ov{\omega}_H(v) =\sum_{(u,v) \in E_H} \omega_H(u,v).
\]
 Since no edges incident to $A_2$ or $B_2$ were removed and they were not part in any cycle, we have
$ \omega_2(a_2) = \omega_H(a_2)$ and $\ov{\omega}_2(b_2) = \ov{\omega}_H(b_2)$ 
for all $a_2 \in A_2$ and $b_2 \in B_2$. Furthermore, the construction of $H$ preserves the property $\omega_H(v) = \ov{\omega}_H(v)$ for all vertices $v \in A_1 \cup B_1$. In the following we assume that $\omega_H(v)$ is non-zero for all $v \in H$. We call $\wh{G}$ \emph{cycle reducible} if an $H$ with this property exists.
For a path $p=(v_1,.\ldots,v_n)$ in $H$ we define two weights $\omega_H$ and $\ov{\omega}_H$ via
\[
\omega_H(p) = \prod_{i=1}^{n-1}\frac{\omega_H(v_i,v_{i+1})}{\omega_H(v_i)}, \qquad\qquad
\ov{\omega}_H(p) = \prod_{i=1}^{n-1}\frac{\omega_H(v_i,v_{i+1})}{\ov{\omega}_H(v_{i+1})}.
\]
Note that for a single vertex $v$, the fraction $\frac{\omega_H(v,w)}{\omega_H(v)}$ yields a formal probability distribution on all vertices of $H$, i.e., we can interpret it as the probability of going from $v$ to $w$. This implies that the weight $\omega_H(p)$ of a path $p$ of length $n$ is the formal probability that a random walk in $H$ starting at $v_1$ is at $v_n$ after $n-1$ steps. Analogously, the fraction $\frac{\omega_H(v,w)}{\ov{\omega}_H(w)}$ is also a formal probability distribution. The deduced weight $\ov{\omega}(p)$ can be interpreted as the formal probability that a random walk of length $n-1$ ending at $v_n$ has started at $v_1$.
Finally we define for $a_2 \in A_2$ and $b_2 \in B_2$ the probabilities
\begin{align}
\mc{P}_2 (a_2 \rightarrow b_2) = 
\sum_{p: a_2 \rightarrow b_2} \omega_H(p),\\
\ov{\mc{P}}_2 (a_2 \leftarrow b_2) = 
\sum_{p: a_2 \rightarrow b_2} \ov{\omega}_H(p),
\end{align}
where both sums are over all paths $p$ from $a_2$ to $b_2$.
By the above considerations, $\mc{P}_2 (a_2 \rightarrow b_2)$ is therefore the formal probability to end at $b_2$ after finitely many steps when starting from $a_2$. Analogously $\ov{\mc{P}}_2 (a_2 \leftarrow b_2)$ is the formal probability to start at $a_2$ if we know that we end at $b_2$.
We claim that $\mc{P}_2, \ov{\mc{P}}_2$ form a probabilistic bijection between $(A_2,\omega_2)$ and $(B_2,\ov{\omega}_2)$. 

Indeed for each path $p=(a_2=v_1,\ldots,v_n=b_2)$ holds
\[
\omega_2(a_2) \omega_H(p) = \omega_H(v_1) \prod_{i=1}^{n-1}\frac{\omega_H(v_i,v_{i+1})}{\omega_H(v_i)}
= \ov{\omega}_H(v_n) \prod_{i=1}^{n-1}\frac{\omega_H(v_i,v_{i+1})}{\ov{\omega}_H(v_{i+1})}
= \ov{\omega}_2(b_2) \ov{\omega}_H(p),
\]
which implies the compatibility condition.
For each element $a_2 \in A_2$ the sum $\sum_{b_2 \in B_2} \mc{P}_2(a_2 \rightarrow b_2)$ is by above consideration the formal probability that a path starting at $a_2$ eventually ends in $B_2$. Since $H$ is cycle free, all maximal paths are finite. Further since $\omega_H(v)=\ov{\omega}_H(v) \neq 0$ for all $v \in A_1,B_1$, each path which ends not in $B_2$ can actually be continued. Therefore each path starting at $a_2$ will eventually end in $B_2$ implying
$\sum_{b_2 \in B_2} \mc{P}_2(a_2 \rightarrow b_2) =1$.
Since the equation 
$\sum_{a_2 \in A_2} \ov{\mc{P}}_2(a_2 \leftarrow b_2) = 1$,
follows analogously, we have proved the following lemma.

\begin{lem}
\label{lem:dropA}
Given four finite weighted sets $(A_1,\omega_1)$, $(A_2,\omega_2)$, $(B_1,\ov{\omega}_1)$ and $(B_2,\ov{\omega}_2)$ and two probabilistic bijections $\mc{P}_{1},\ov{\mc{P}}_1$ between $(A_1,\omega_1)$ and $(B_1,\ov{\omega}_1)$ and $\mc{P}_{1,2},\ov{\mc{P}}_{1,2}$ between $(A_1 \cup A_2,\omega_{1}\cup \omega_2)$ and $(B_1\cup B_2,\ov{\omega}_{1}\cup \ov{\omega}_2)$. If the graph $\wh{G}$ associated to these probabilistic bijections is cycle reducible, the above construction yields a probabilistic bijection $\mc{P}_{2},\ov{\mc{P}}_{2}$ between $(A_2,\omega_2)$ and $(B_2,\ov{\omega}_2)$.
\end{lem}

By applying the previous construction to $\mc{P}^{\wh{\BK}},\ov{\mc{P}}^{\wh{\BK}}$ and the weighted sets 
\begin{align*}
\left(\mc{S}^{\BK}(\mu,\nu,k),\omega^{\wh{\BK}}_{\mu,\nu,k}\right) \cup \left( \bigcup\limits_{0 \leq i \leq k-1} \mc{S}^{\BK}(\mu,\nu,i), \omega^{\wh{\BK}}_{\mu,\nu,k}\right),
\\
\left(\mc{R}^{\BK}(\mu,\nu,k),\ov{\omega}^{\wh{\BK}}_{\mu,\nu,k}\right) \cup \left( \bigcup\limits_{0 \leq i \leq k-1} \mc{R}^{\BK}(\mu,\nu,i), \ov{\omega}^{\wh{\BK}}_{\mu,\nu,k}\right),
\end{align*}
we obtain a probabilistic bijection between $\left(\mc{S}^{\BK}(\mu,\nu,k),\omega^{\wh{\BK}}_{\mu,\nu,k}\right)$ and $\left(\mc{R}^{\BK}(\mu,\nu,k),\ov{\omega}^{\wh{\BK}}_{\mu,\nu,k}\right)$. For the later sets holds $\omega^{\wh{\BK}}_{\mu,\nu,k}=\omega^{\BK}_{\mu,\nu}$ and $\ov{\omega}^{\wh{\BK}}_{\mu,\nu,k}=\ov{\omega}^{\BK}_{\mu,\nu}$. Hence the obtained probabilistic bijection is a $(q,t)$-Bender--Knuth correspondence.

\begin{rem}
The above observation implies, under some mild assumptions, that by finding an explicit description for one of the three probabilistic bijections we are interested in --- $(q,t)$-BK, $(q,t)$-RSK or $(q,t)$-$\wh{\BK}$ --- one obtains all three of them.
\end{rem}

\section{$(q,t)$-lifts related to RS for words}
\label{sec:k=1}

We will present explicit $(q,t)$-lifts for the case $k=1$. From a logical point of view, we start by the explicit formula for the $\qrst$ correspondence by Frieden and the first author introduced in \cite[Section 7]{FriedenSchreierAigner24plus}. In the notation of this paper this corresponds to the $k=1$ case of a $(q,t)$-RSK. We derive a $(q,t)$-$\wh{\BK}$ correspondence for $k=1$ by using \cref{thm:main}. Intriguingly, it turns out that it splits into a $(q,t)$-BK for $k=0$ and $k=1$ analogously to the classical $\wh{\BK}$ as stated in \cref{prop:RSK=BK LS2}, i.e., we can avoid using \cref{lem:dropA}. Finally, by applying \cref{thm:main} we show that we obtain the initial $\qrst$. 

For the presentation of the paper, we start from an explicit $(q,t)$-BK for $k=1$, derive the corresponding $(q,t)$-RSK which turns out to coincide with $\qrst$ and finally a $(q,t)$-$\wh{\BK}$ coinciding with the initial $(q,t)$-BK. Note that for this section we switch to using Quebecois notation for our partitions. In particular directions with respect to cells should be understood using this convention.
Furthermore, squares of the Young diagrams are unit squares and we place the origin of our coordinate system at a corner of a Young diagram\footnote{As we will see, for our purpose the explicit position of the origin is irrelevant as we are interested in homogeneous rational functions in the coordinates of degree $0$.}. This allows us to identify points with coordinates $(x,y)$ with the Laurent monomial $q^xt^y$.

\subsection{Explicit BK probabilities}

\begin{figure}
\begin{tikzpicture}[xscale=-1, scale=1.25]
\tgyoung(0cm,0cm,:::::::;;,::;;;;,;;;;,;)
\remove{2}{3}
\add{2}{3}
\add{5}{2}
\remove{6}{2}
\add{8}{1}
\remove{9}{1}
\draw[thick, NavyBlue!30!lightgray, pattern=north west lines, pattern color=NavyBlue!30!lightgray] (0,1.5) rectangle (.5,1);
\draw[thick, NavyBlue!30!lightgray, pattern=north west lines, pattern color=NavyBlue!30!lightgray] (1,1) rectangle (2,.5);
\draw[line width=.8pt] (4.5,0) -- (3.5,0) -- (3.5,.5) -- (1,.5) -- (1,1) -- (0,1) -- (0,2) -- (.5,2) -- (.5,1.5) -- (2,1.5) -- (2,1) -- (3,1) -- (3,.5) -- (4.5,.5) -- (4.5,0);

\filldraw[NavyBlue] (3.5,.5) circle (1.5pt);
\filldraw[NavyBlue] (4,1) circle (1.5pt);
\filldraw[NavyBlue] (2,1) circle (1.5pt);
\filldraw[NavyBlue] (2.5,1.5) circle (1.5pt);
\filldraw[NavyBlue] (0.5,1.5) circle (1.5pt);
\filldraw[NavyBlue] (1,2) circle (1.5pt);
\node[NavyBlue] at (4.25,1.25) {$S_1$};
\node[NavyBlue] at (2.75,1.75) {$S_2$};
\node[NavyBlue] at (1.25,2.25) {$S_3$};
\node[NavyBlue] at (3.25,.75) {$\ov{S}_1$};
\node[NavyBlue] at (1.75,1.25) {$\ov{S}_2$};
\node[NavyBlue] at (.25,1.75) {$\ov{S}_3$};

\filldraw[red] (4,0) circle (1.5pt);
\filldraw[red] (4.5,.5) circle (1.5pt);
\filldraw[red] (2.5,.5) circle (1.5pt);
\filldraw[red] (3,1) circle (1.5pt);
\filldraw[red] (0.5,1) circle (1.5pt);
\filldraw[red] (1,1.5) circle (1.5pt);
\node[red] at (4.75,.75) {$R_1$};
\node[red] at (3.25,1.25) {$R_2$};
\node[red] at (1.25,1.75) {$R_3$};
\node[red] at (3.75,-.25) {$\ov{R}_1$};
\node[red] at (2.25,.25) {$\ov{R}_2$};
\node[red] at (.25,.75) {$\ov{R}_3$};
\end{tikzpicture}
\caption{\label{fig:BK points} For $\mu=(7,2)$ and $\nu=(9,6,4,1)$ we shaded the bottom fixed cells and marked the first removable cell in each row by an $\times$ and the first addable cell in each row by a $+$ symbol. For readability, we omitted the superscript $\BK$ for all points in the figure.}
\end{figure}
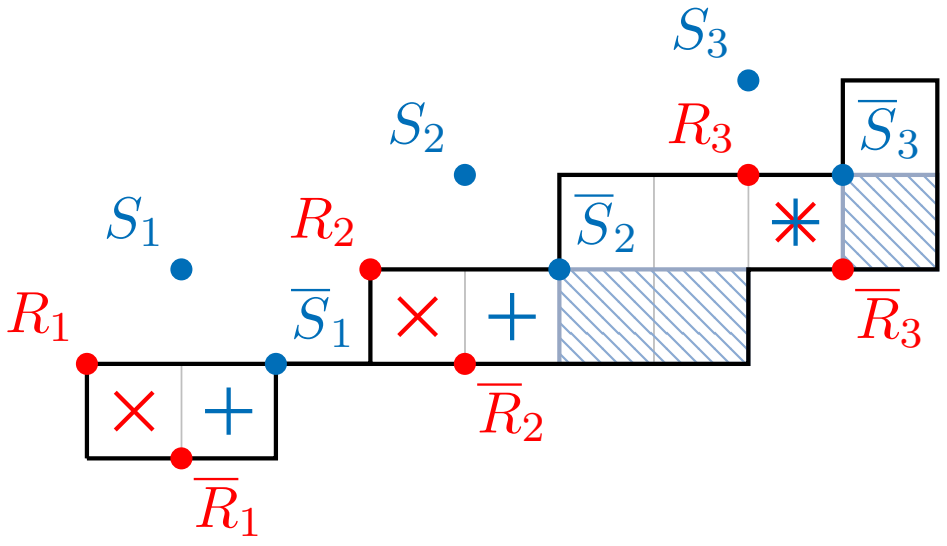

Given partitions $\mu \subseteq \nu$, denote by $d$ the number of rows of $\nu/\mu$ which have free cells and call among those the $i$-th row from bottom the $i$-th free row of $\nu/\mu$. We define $\ov{R}_i^{\BK}$ to be the bottom right corner of the left-most free cell in the $i$-th free row and $\ov{S}_i^{\BK}$ the top right corner of the right-most free cell in the $i$-th row, compare to \cref{fig:BK points}. Further define for $1 \leq i \leq d$ the points
\[
S_i^{\BK}:= \frac{t}{q}O_i^{\BK} :=\frac{t}{q}\ov{S}_i^{\BK}, \qquad\qquad
R_i^{\BK}:=I_i^{\BK}:= \frac{t}{q}\ov{R}_i^{\BK}.
\] 
 For $1 \leq i \leq d$, we denote by $\la^{(+i)}$ the partition obtained by adding a free cell in the $i$-th free row to $\lap$ and by $\rho^{(-i)}$ the partition obtained by removing a free cell in the $i$-th free row of $\rhom$. Define the probabilities
\begin{align}
\label{eq:BKprob}
\mc{P}_{\mu,\nu}^{\BK}\left(\la^{(+s)} \rightarrow \rho^{(-r)}\right) = 
\mc{P}_{\mu,\nu}^{\BK}\left(s \rightarrow r\right) = 
 \frac{\prod\limits_{i \in [d]\setminus \{r\}} (S_s^{\BK}-I_i^{\BK})}{\prod\limits_{j \in [d]\setminus \{s\}} (S_s^{\BK}-O_j^{\BK})}
\frac{\prod\limits_{j \in [d]\setminus \{s\}} (R_r^{\BK}-O_j^{\BK})}{\prod\limits_{i \in [d]\setminus \{r\}} (R_r^{\BK}-I_i^{\BK})},
\\
\label{eq:BKprob back}
\ov{\mc{P}}_{\mu,\nu}^{\BK}\left(\la^{(+s)} \leftarrow \rho^{(-r)}\right) = 
\ov{\mc{P}}_{\mu,\nu}^{\BK}\left(s \leftarrow r\right) = 
 \frac{\prod\limits_{i \in [d]\setminus \{r\}} (\ov{S}_s^{\BK}-I_i^{\BK})}{\prod\limits_{j \in [d]\setminus \{s\}} (\ov{S}_s^{\BK}-O_j^{\BK})}
\frac{\prod\limits_{j \in [d]\setminus \{s\}} (\ov{R}_r^{\BK}-O_j^{\BK})}{\prod\limits_{i \in [d]\setminus \{r\}} (\ov{R}_r^{\BK}-I_i^{\BK})}.
\end{align}
Note that the probabilities are depending on both $q,t$, but we omit adding their dependency for readability unless necessary.

\begin{ex}
For $\mu=(1)$ and $\nu=(4,2)$ the relevant points are shown next, again we omitted the superscript $\BK$ for readability.
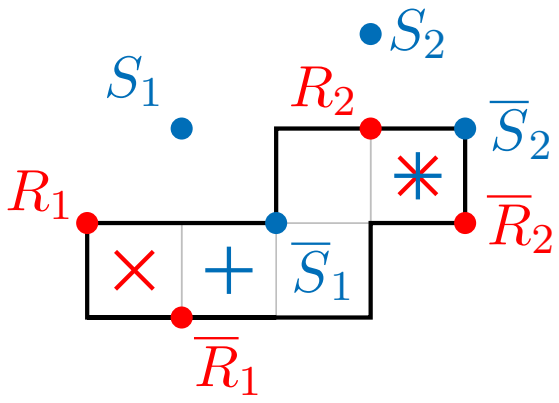
\begin{center}
\begin{tikzpicture}[xscale=-1, scale=1.25]
\tgyoung(0cm,0cm,:;;;,;;)
\remove{4}{1}
\remove{1}{2}
\add{3}{1}
\add{1}{2}

\draw[line width=.8pt] (2,0) -- (.5,0) -- (.5,.5) -- (0,.5) -- (0,1) -- (1,1) -- (1,.5) -- (2,.5) -- (2,0) -- (1,0);

\filldraw[red] (1.5,0) circle (1.5pt);
\filldraw[red] (2,.5) circle (1.5pt);
\filldraw[red] (0,.5) circle (1.5pt);
\filldraw[red] (.5,1) circle (1.5pt);
\filldraw[NavyBlue] (1,.5) circle (1.5pt);
\filldraw[NavyBlue] (1.5,1) circle (1.5pt);
\filldraw[NavyBlue] (0,1) circle (1.5pt);
\filldraw[NavyBlue] (.5,1.5) circle (1.5pt);
\node[red] at (1.25,-.25) {$\ov{R}_1$};
\node[red] at (-.3,.5) {$\ov{R}_2$};
\node[red] at (2.25,.65) {$R_1$};
\node[red] at (.75,1.2) {$R_2$};

\node[NavyBlue] at (.75,.25) {$\ov{S}_1$};
\node[NavyBlue] at (-.3,1) {$\ov{S}_2$};
\node[NavyBlue] at (1.75,1.25) {$S_1$};
\node[NavyBlue] at (.25,1.5) {$S_2$};
\end{tikzpicture}
\end{center}
By placing the origin\footnote{Note that the actual position of the origin is irrelevant, it just simplifies the intermediate calculations.} at the bottom left corner of the partition $(4,2)$ we obtain the following forward probabilities for $k=1$
\begin{align*}
\mc{P}_{\mu,\nu}^{\BK}\left((3) \rightarrow (3,1)\right) &=
\frac{(S^{\BK}_1 -I^{\BK}_2)(R^{\BK}_1 -O^{\BK}_2)}{(S^{\BK}_1 -O^{\BK}_2)(R^{\BK}_1 -I^{\BK}_2)}
= \frac{(qt^2-q^3t^2)(t-q^4t^2)}{(qt^2-q^4t^2)(t-q^3t^2)}\\
&=\frac{(1-q^2)(1-q^4t)}{(1-q^3)(1-q^3t)}
,
\end{align*}
\begin{align*}
\mc{P}_{\mu,\nu}^{\BK}\left((3) \rightarrow (4)\right) &=
\frac{(S^{\BK}_1 -I^{\BK}_1)(R^{\BK}_2 -O^{\BK}_2)}{(S^{\BK}_1 -O^{\BK}_2)(R^{\BK}_2 -I^{\BK}_1)}
=\frac{(qt^2-t)(q^3t^2-q^4t^2)}{(qt^2-q^4t^2)(q^3t^2-t)}\\
&=q^2\frac{(1-q)(1-qt)}{(1-q^3)(1-q^3t)}
,\\[1em]
\mc{P}_{\mu,\nu}^{\BK}\left((2,1) \rightarrow (3,1)\right) &=
\frac{(S^{\BK}_2 -I^{\BK}_2)(R^{\BK}_1 -O^{\BK}_1)}{(S^{\BK}_2 -O^{\BK}_1)(R^{\BK}_1 -I^{\BK}_2)}
=\frac{(q^3t^3-q^3t^2)(t-q^2t)}{(q^3t^3-q^2t)(t-q^3t^2)}\\
&=qt\frac{(1-t)(1-qt)}{(1-qt^2)(1-q^3t)}
,\\[1em]
\mc{P}_{\mu,\nu}^{\BK}\left((2,1) \rightarrow (4)\right) &=
\frac{(S^{\BK}_2 -I^{\BK}_1)(R^{\BK}_2 -O^{\BK}_1)}{(S^{\BK}_2 -O^{\BK}_1)(R^{\BK}_2 -I^{\BK}_1)}
=\frac{(q^3t^3-t)(q^3t^2-q^2t)}{(q^3t^3-q^2t)(q^3t^2-t)}\\
&=\frac{(1-qt)(1-q^3t^2)}{(1-qt^2)(1-q^3t)}
.
\end{align*}
\end{ex}

\begin{prop}
\label{prop:BK probs}
Let $\mu \subseteq \nu$ be partitions. Then $\mc{P}^{\BK}_{\mu,\nu},\ov{\mc{P}}^{\BK}_{\mu,\nu}$ as defined above form a probabilistic bijection between $\Big( \mc{S}^{\BK}(\mu,\nu,1) , \omega^{\BK}_{\mu,\nu}  \Big)$ and $\Big( \mc{R}^{\BK}(\mu,\nu,1) , \ov{\omega}^{\BK}_{\mu,\nu} \Big)$.
Further it specialises to the classical Bender--Knuth correspondence for both $q=t=0$ and the limit $q=t \rightarrow \infty$.
\end{prop}
\begin{proof}
It is an immediate consequence of \cref{prop:BKhat probs} and the definition of the corresponding probabilities in \eqref{eq:BKhatprob} and \eqref{eq:BKhatprob back} that they form the claimed probabilistic bijection.
Note that the limit $q=t \rightarrow 0$ can be interchanged with the limit for the partitions since $q^l \rightarrow 0$ for $l\rightarrow \infty$ is also true for $q=0$. Hence it is immediate from \cref{prop:RSK=BK LS2} and \cref{prop:RSK probs} that we obtain BK for $q=t=0$.

For real numbers $q=t>1$ the points satisfy $R_1^{\BK}<S_1^{\BK}<\cdots <R_d^{\BK}<S_d^{\BK}$.  As a consequence, by regrouping the factors of $\mc{P}_{\mu,\nu}^{\BK}\left(s \rightarrow r\right)[q,q]$ as
\[
\mc{P}_{\mu,\nu}^{\BK}\left(s \rightarrow r\right)[q,q]=
\frac{(S_s^{\BK}-R_s^{\BK})(R_r^{\BK}-S_r^{\BK})}{(S_s^{\BK}-S_r^{\BK})(R_r^{\BK}-R_s^{\BK})}
\prod_{\ell \neq s,r} \frac{
(S_s^{\BK}-R_\ell^{\BK})}{(S_s^{\BK}-S_\ell^{\BK})
} \cdot
\frac{(R_r^{\BK}-S_\ell^{\BK})}{(R_r^{\BK}-R_\ell^{\BK})},
\]
it is immediate that $\mc{P}_{\mu,\nu}^{\BK}\left(s \rightarrow r\right) \geq 0$ since we can always group the factors into pairs which are positive. Hence it suffices to show $\lim_{q \rightarrow \infty}\left(\mc{P}_{\mu,\nu}^{\BK}\left(k \rightarrow k\right)[q,q] \right)=1$ for all $1 \leq k \leq d$. Since we consider the limit $q \rightarrow \infty$, it suffices to regard the leading term, i.e., the point furthest to the right for each factor which is equal to
\[
\frac{\left(S_k^{\BK}\right)^{k-1}\prod\limits_{k<i\leq d}R_i^{\BK}}{\left(R_k^{\BK}\right)^{k-1}\prod\limits_{k<i\leq d}S_i^{\BK}} \cdot
\frac{\left(S_k^{\BK}\right)^{k-1}\prod\limits_{k<i\leq d}S_i^{\BK}}{\left(R_k^{\BK}\right)^{k-1}\prod\limits_{k<i\leq d}R_i^{\BK}} =1,
\]
using the same ordering of the factors as in \eqref{eq:BKprob} and hence proves the assertion.
\end{proof}

\subsection{A $\qrst$ for words}
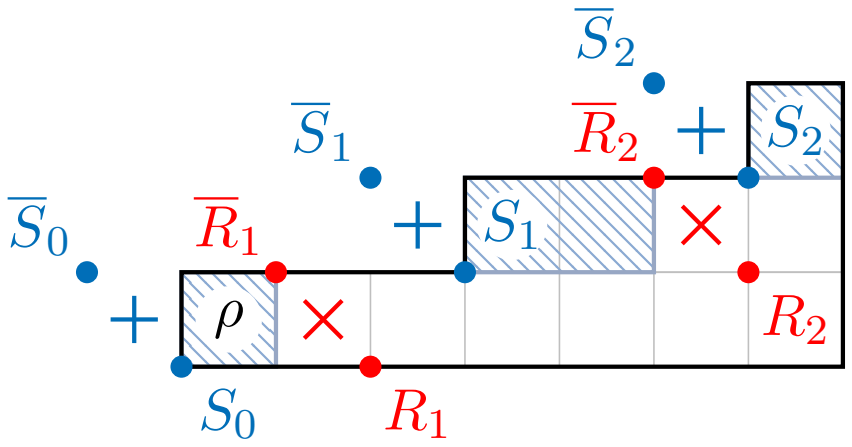
\begin{figure}[t]
\begin{tikzpicture}[xscale=-1, scale=1.25]
\tyng(0cm,0cm,7,4,1)
\add{8}{1}
\add{5}{2}
\add{2}{3}
\remove{6}{1}
\remove{2}{2}
\draw[thick, NavyBlue!30!lightgray, pattern=north west lines, pattern color=NavyBlue!30!lightgray] (0,1.5) rectangle (.5,1);
\draw[thick, NavyBlue!30!lightgray, pattern=north west lines, pattern color=NavyBlue!30!lightgray] (1,.5) rectangle (2,1);
\draw[thick, NavyBlue!30!lightgray, pattern=north west lines, pattern color=NavyBlue!30!lightgray] (3,0) rectangle (3.5,.5);
\filldraw[white] (3.25,.25) circle (.17cm);
\node at (3.25,.25) {$\rho$};
\draw[line width=.8pt] (3.5,0) -- (0,0) -- (0,1.5) -- (.5,1.5) -- (.5,1) -- (2,1) -- (2,.5) -- (3.5,.5) -- (3.5,0);

\filldraw[NavyBlue] (3.5,0) circle (1.5pt);
\filldraw[NavyBlue] (4,.5) circle (1.5pt);
\filldraw[NavyBlue] (2,.5) circle (1.5pt);
\filldraw[NavyBlue] (2.5,1) circle (1.5pt);
\filldraw[NavyBlue] (0.5,1) circle (1.5pt);
\filldraw[NavyBlue] (1,1.5) circle (1.5pt);
\node[NavyBlue] at (4.25,.75) {$\ov{S}_0$};
\node[NavyBlue] at (2.75,1.25) {$\ov{S}_1$};
\node[NavyBlue] at (1.25,1.75) {$\ov{S}_2$};
\node[NavyBlue] at (3.25,-.25) {$S_0$};
\filldraw[white] (1.75,.75) circle (.18cm);
\node[NavyBlue] at (1.75,.75) {$S_1$};
\filldraw[white] (.25,1.25) circle (.18cm);
\node[NavyBlue] at (.25,1.25) {$S_2$};
\filldraw[red] (2.5,0) circle (1.5pt);
\filldraw[red] (3,.5) circle (1.5pt);
\filldraw[red] (.5,.5) circle (1.5pt);
\filldraw[red] (1,1) circle (1.5pt);

\node[red] at (3.25,.75) {$\ov{R}_1$};
\node[red] at (1.25,1.25) {$\ov{R}_2$};
\node[red] at (2.25,-.25) {$R_1$};
\node[red] at (.25,.25) {$R_2$};
\end{tikzpicture}

\caption{\label{fig:RSK points} For $\la=(6,4,1)$ and $\rho=(7,2)$ the shape $\la\cup\rho$ with bold contour and the cells in $(\la \cup \rho)/(\la \cap \rho)$ are shaded of which the cell in $\rho/(\la \cap \rho)$ is marked by a $\rho$ symbol. In each row we marked the addable corner by a $+$ and each the removable corner by an $\times$ symbol. For readability, we omitted the superscript $\RSK$ for all points in the figure.}
\end{figure}

Let $\la,\rho$ be two partitions, and denote by $d$ the number of $\{\la,\rho\}$-removable corners. We define by $\mu^{(-i)}$ the partition obtained by removing the $i$-th (counted from bottom) removable corner from $\la \cap \rho$ with the convention $\mu^{(-0)}=\la \cap \rho$, and by $\nu^{(+i)}$ the partition obtained by adding the $i$-th (counted from bottom and starting at $i=0$) addable corner to $(\la \cup \rho)$. We define $S_i^{\RSK}$ and $R_i^{\RSK}$ to be the right bottom corners of the $i$-th addable or removable corner respectively, and set
\[
\ov{R}_i^{\RSK}:=I_i^{\RSK}:= \frac{t}{q} R_i^{\RSK}, \qquad\qquad
\ov{S}_i^{\RSK}:= \frac{t}{q} O_i^{\RSK} := \frac{t}{q} S_i^{\RSK},
\]
compare to \cref{fig:RSK points} for an example.
We define the probabilities
\begin{align}
\label{eq:RSKprob}
\mc{P}_{\la,\rho}^{\RSK}\left(\mu^{(-r)} \rightarrow \nu^{(+s)}\right) = 
 \frac{\prod\limits_{i \in [d]\setminus \{r\}} (S_s^{\RSK}-I_i^{\RSK})}{\prod\limits_{j \in [0,d]\setminus \{s\}} (S_s^{\RSK}-O_j^{\RSK})}
 \left(
\frac{\prod\limits_{j \in [0,d]\setminus \{s\}} (R_r^{\RSK}-O_j^{\RSK})}{\prod\limits_{i \in [d]\setminus \{r\}} (R_r^{\RSK}-I_i^{\RSK})} \right)^{[r>0]},
\\
\label{eq:RSKprob back}
\ov{\mc{P}}_{\la,\rho}^{\RSK}\left(\mu^{(-r)} \leftarrow \nu^{(+s)}\right) = 
 \frac{\prod\limits_{i \in [d]\setminus \{r\}} (\ov{S}_s^{\RSK}-I_i^{\RSK})}{\prod\limits_{j \in [0,d]\setminus \{s\}} (\ov{S}_s^{\RSK}-O_j^{\RSK})}
 \left(
\frac{\prod\limits_{j \in [0,d]\setminus \{s\}} (\ov{R}_r^{\RSK}-O_j^{\RSK})}{\prod\limits_{i \in [d]\setminus \{r\}} (\ov{R}_r^{\RSK}-I_i^{\RSK})}
\right)^{[r>0]},
\end{align}
where $[r>0]$ is the Iversion bracket defined as $1$ if $r>0$ and $0$ otherwise.
For readability we will use later the abbreviations  $\mc{P}_{\la,\rho}^{\RSK}\left(r \rightarrow s\right)$ and $\ov{\mc{P}}_{\la,\rho}^{\RSK}\left(r\leftarrow s\right)$ analogously to the BK case.
 Note that this definition coincides with that of $\qrst$ for words in \cite[Section 7]{FriedenSchreierAigner24plus}. As a direct consequence of it as well as \cite[Corollary 4.7]{FriedenSchreierAigner24plus}, we obtain the following proposition. 

\begin{prop}
\label{prop:RSK probs}
Let $\la,\rho$ be partitions. Then $\mc{P}^{\RSK}_{\la,\rho},\ov{\mc{P}}^{\RSK}_{\la,\rho}$ as defined above form a probabilistic bijection between $\Big( \bigcup\limits_{0 \leq i \leq 1} \mc{R}^{\RSK}(\la,\rho,i) , \ov{\omega}^{\RSK}_{\la,\rho} \Big)$ and $\Big( \mc{S}^{\RSK}(\la,\rho,1) , \omega^{\RSK}_{\mu,\nu,1}  \Big)$.
For $q=t=0$ it specialises to row-insertion RS for words while the limit $q=t\rightarrow \infty$ yields column-insertion for words.
\end{prop}

We finish this subsection by showing that we can derive the RSK probabilities using the BK probabilities and \cref{thm:main}.\medskip

Let $\la,\rho$ be given, $d$ be the number of $\{\la,\rho\}$-removable corners of $\la\cap\rho$ and $l$ be an integer such that $l > \max(\la_1,\rho_1)$. By comparing with \cref{lem:bij between limits},  we see that the number of free rows in $\la^{(l)}/\rho$ is $d+1$. Denote by $S_i^{\RSK},R_i^{\RSK},\ov{S}_i^{\RSK}, \ov{R}_i^{\RSK}, O_i^{\RSK}, I_i^{\RSK}$ the points defined above in the RSK setting for $\la,\rho$ and by $S_i^{\BK},R_i^{\BK}, \ov{S}_i^{\BK}, \ov{R}_i^{\BK}, O_i^{\BK}, I_i^{\BK}$ the points defined above in the BK setting for $\la^{(l)}/\rho$, we omit denoting the dependence on $l$ for readability, where we placed the origin for both coordinate systems in the bottom right corner of each partition in Quebec notation. These points satisfy for $0 \leq i \leq d$ or $1 \leq i \leq d$ respectively the relations
\[
t S_i^{\RSK} = \ov{S}_{i+1}^{\BK}, \qquad\qquad t R_i^{\RSK} = \ov{R}_{i+1}^{\BK}.
\]
Furthermore, the monomial expression for bottom left-most points $R_1^{\BK}=q^{1-l}$ and $\ov{R}_1^{\BK}=q^{-l}t$. 
The terms of \eqref{eq:BKprob} and \eqref{eq:BKprob back} which are independent of $l$ coincide with \eqref{eq:RSKprob} and \eqref{eq:RSKprob back} respectively by the above relations of the points and the fact that only the points $R_1^{\BK}$, $\ov{R}_1^{\BK}$, and $I_1^{\BK}$ depend on $l$.
Hence it suffices to analyse the terms involving any of these points. As this is analogous for both the forward and backward probabilities, we describe it for $\mc{P}_{\la,\rho}^{\RSK}\left(r \rightarrow s\right)$. We distinguish two cases; first assume $r=0$.  Then the terms in $\ov{\mc{P}}_{\rho,\la^{(l)}}^{\BK}\left(s+1 \leftarrow 1 \right)$  including any of $R_1^{\BK}$, $\ov{R}_1^{\BK}$ or $I_1^{\BK}$ are
\[
\frac{\prod\limits_{j \in [d+1]\setminus \{s+1\}} (\ov{R}_1^{\BK}-O_j^{\BK})}{\prod\limits_{i \in [2,d+1]} (\ov{R}_1^{\BK}-I_i^{\BK})}
=
\frac{\prod\limits_{j \in [d+1]\setminus \{s+1\}} (t - q^l O_j^{\BK})}{\prod\limits_{i \in [2,d+1]} (t - q^l I_i^{\BK})}
\xrightarrow{l \rightarrow \infty} 1.
\]
For $r>0$ the terms in $\ov{\mc{P}}_{\rho,\la^{(l)}}^{\BK}\left(s+1 \leftarrow r+1 \right)$  including any of these three points are
\[
\frac{\ov{S}_{s+1}^{\BK}-I_1^{\BK}}{\ov{R}_{r+1}^{\BK}-I_1^{\BK}}
=
\frac{q^{l-1}\ov{S}_{s+1}^{\BK}-1}{q^{l-1}\ov{R}_{r+1}^{\BK}-1} \xrightarrow{l \rightarrow \infty} 1.
\]
Hence we have shown that the RSK probabilities $\mc{P}^{\RSK},\ov{\mc{P}}^{\RSK}$ in \eqref{eq:RSKprob}, and \eqref{eq:RSKprob back} are obtained by applying \cref{thm:main} on the BK probabilities $\mc{P}^{\BK},\ov{\mc{P}}^{\BK}$ in \eqref{eq:BKprob}, and \eqref{eq:BKprob back}.

\subsection{Explicit $\wh{\BK}$ probabilities}
Given partitions $\mu \subseteq \nu$, denote by $d$ the number of rows of $\nu/\mu$ which have free cells and call among those the $i$-th row from bottom the $i$-th free row of $\nu/\mu$. Using an analogous convention to the previous subsection, we define $\la^{(+0)}$ as the partition $\lap$ and $\rho^{(-0)}$ as $\rhom$ and the $\wh{\BK}$ probabilities as
\begin{align}
\label{eq:BKhatprob}
\mc{P}_{\mu,\nu}^{\wh{\BK}}\left(\la^{(+s)} \rightarrow \rho^{(-r)}\right) = \begin{cases}
\mc{P}_{\mu,\nu}^{\BK}\left(\la^{(+s)} \rightarrow \rho^{(-r)}\right)  \quad & r,s>0,\\
\delta_{r,s} & \text{otherwise},
\end{cases}
\\
\label{eq:BKhatprob back}
\ov{\mc{P}}_{\mu,\nu}^{\wh{\BK}}\left(\la^{(+s)} \leftarrow \rho^{(-r)}\right) = \begin{cases}
\ov{\mc{P}}_{\mu,\nu}^{\BK}\left(\la^{(+s)} \leftarrow \rho^{(-r)}\right)  \quad & r,s>0,\\
\delta_{r,s} & \text{otherwise},
\end{cases}
\end{align}

\begin{prop}
\label{prop:BKhat probs}
Let $\mu \subseteq \nu$ be partitions. Then $\mc{P}^{\wh{\BK}}_{\mu,\nu},\ov{\mc{P}}^{\wh{\BK}}_{\mu,\nu}$ as defined above form a probabilistic bijection between $\Big(\bigcup\limits_{0 \leq i \leq 1} \mc{S}^{\BK}(\mu,\nu,i) , \omega^{\wh{\BK}}_{\mu,\nu,1}  \Big)$ and $\Big(\bigcup\limits_{0 \leq i \leq 1} \mc{R}^{\BK}(\mu,\nu,i) , \ov{\omega}^{\wh{\BK}}_{\mu,\nu,1} \Big)$.
\end{prop}
\begin{proof}
It suffices to show that the $RSK$ probabilities in \eqref{eq:RSKprob}, and \eqref{eq:RSKprob back} together with \cref{thm:main} yield the $(q,t)$-$\wh{\BK}$ for $k=1$ defined above.

Let $l$ be an integer such that $l > \nu_1$. 
\cref{lem:bij between limits} implies that the number of $\{\nu,\mu^{(l)}\}$-removable corners of $\nu \cap \mu^{(l)}$ is also $d$.
Denote by $S_i^{\BK},R_i^{\BK}, \ov{S}_i^{\BK}, \ov{R}_i^{\BK}, O_i^{\BK}, I_i^{\BK}$ the points defined above in the BK setting for $\mu,\nu$ as above and by  $S_i^{\RSK},R_i^{\RSK},\ov{S}_i^{\RSK}, \ov{R}_i^{\RSK}, O_i^{\RSK}, I_i^{\RSK}$ the points defined above in the RSK setting for $\nu,\mu^{(l)}$, where we placed the origin for both coordinate systems in the bottom right corner of each partition in Quebec notation. For $1 \leq i \leq d$, these points satisfy
\[
R_i^{\BK} = \ov{R}_i^{\RSK}, \qquad\qquad S_i^{\BK} = \ov{S}_i^{\RSK},
\]
implying $O_i^{\BK}=O_i^{\RSK}$ and $I_i^{\BK}=I_i^{\RSK}$ for $1 \leq i \leq d$.
Furthermore, the monomial expression for the bottom most points are $S_0^{\RSK}=q^{-l}$ and $\ov{S}_0^{\RSK}=O_0^{\RSK}=q^{-l-1}t$.
Note that the only points depending on $l$ are $S_0^{\RSK}, \ov{S}_0^{\RSK}, O_0^{\RSK}$.
The following analysis is analogous for both the forward and backward probabilities, we therefore restrict ourselves to the case $\mc{P}_{\mu,\nu}^{\wh{\BK}}\left(\la^{(+s)} \rightarrow \rho^{(-r)}\right)$. For $r=0$ we have 
\[
\mc{P}_{\mu,\nu}^{\wh{\BK}}\left(\la^{(+s)} \rightarrow \rho^{(-r)}\right)
= \lim_{l \rightarrow \infty} \left(
\ov{\mc{P}}_{\nu,\mu^{(l)}}^{\RSK}\left(r \leftarrow s\right) \right) = 
\lim_{l \rightarrow \infty} \left(
 \frac{\prod\limits_{i \in [d]} (\ov{S}_s^{\RSK}-I_i^{\RSK})}{\prod\limits_{j \in [0,d]\setminus \{s\}} (\ov{S}_s^{\RSK}-O_j^{\RSK})}
 \right).
\]
For $s=0$ this becomes
\[
\lim_{l \rightarrow \infty} \left(
 \frac{\prod\limits_{i \in [d]} (\ov{S}_0^{\RSK}-I_i^{\RSK})}{\prod\limits_{j \in [d]} (\ov{S}_0^{\RSK}-O_j^{\RSK})}
 \right)
 =
 \lim_{l \rightarrow \infty} \left(
 \prod\limits_{i \in [d]} \frac{t-q^{l+1}I_i^{\RSK}}{t-q^{l+1}O_i^{\RSK}}
  \right) = 1
 .
\]
For $s>0$ on the other hand the only term of $\ov{\mc{P}}_{\nu,\mu^{(l)}}^{\RSK}\left(0 \leftarrow s\right)$ depending on $l$ is the term $(\ov{S}_s^{\RSK}-O_0^{\RSK})=q^{-1-l}(q^{l+1}\ov{S}_s^{\RSK}-t )$ in the denominator which implies
\[
\mc{P}_{\mu,\nu}^{\wh{\BK}}\left(\la^{(+s)} \rightarrow \rho^{(-0)}\right)
= \lim_{l \rightarrow \infty} \left(
\frac{q^{l+1}}{q^{l+1}\ov{S}_s^{\RSK}-t} \cdot
 \frac{\prod\limits_{i \in [d]} (\ov{S}_s^{\RSK}-I_i^{\RSK})}{\prod\limits_{j \in [d]\setminus \{s\}} (\ov{S}_s^{\RSK}-O_j^{\RSK})}
 \right) =0.
\]

Finally, assume $r>0$, then the probability is given by the limit 
\[
\mc{P}_{\mu,\nu}^{\wh{\BK}}\left(\la^{(+s)} \rightarrow \rho^{(-r)}\right)
= \lim_{l \rightarrow \infty} \left(
 \frac{\prod\limits_{i \in [d]\setminus \{r\}} (\ov{S}_s^{\RSK}-I_i^{\RSK})}{\prod\limits_{j \in [0,d]\setminus \{s\}} (\ov{S}_s^{\RSK}-O_j^{\RSK})}
\frac{\prod\limits_{j \in [0,d]\setminus \{s\}} (\ov{R}_r^{\RSK}-O_j^{\RSK})}{\prod\limits_{i \in [d]\setminus \{r\}} (\ov{R}_r^{\RSK}-I_i^{\RSK})}
\right).
\]
For $s=0$, there is one more term of the form $(\ov{S}_0^{\RSK}-A)$ in the denominator where $A=I_i^{\RSK}$ or $A=O_j^{\RSK}$. Analogous to above this implies that the corresponding limit is $0$.
For $s>0$ the terms not depending on $l$ are by the above considerations equal to $\mc{P}_{\mu,\nu}^{\BK}\left(\la^{(+s)} \rightarrow \rho^{(-r)}\right) $. The terms depending on $l$ are
\[
\frac{\ov{R}_r^{\RSK}-O_0^{\RSK}}{\ov{S}_s^{\RSK}-O_0^{\RSK}} = 
\frac{q^{l+1}\ov{R}_r^{\RSK}-t}{q^{l+1}\ov{S}_s^{\RSK}-t} \xrightarrow{l \rightarrow \infty} 1,
\]
which finishes the proof of our assertion.
\end{proof}

\begin{rem}
Equations \eqref{eq:BKhatprob} and \eqref{eq:BKhatprob back} state that our explicit $(q,t)$-$\wh{\BK}$ splits analogously to the  extended Bender--Knuth correspondence, i.e., is equal to $(q,t)$-BK when restricted to the sets for $k=0$ and $k=1$ respectively. This seems to be in contrast to the fact that $\qrst$ for words specialises for $q=t\rightarrow \infty$ to column insertion which does not yield a splitting $\wh{\BK}$ using the deterministic construction presented in \cref{prop:RSK=BK LS2}. It shows however, that the two limits $q=t\rightarrow \infty$ on the one hand and the limit of the partitions are not necessarily compatible with each other.
\end{rem}

\section{HI disclosure}
The mathematical content was created using human intelligence. 
Ideas were developed using pen \& paper, Mathematica as well as SageMath. Typesetting was done in LaTex using figures created in Tikz.

\bibliographystyle{abbrvurl}
\bibliography{BK=RSKpaper.bib}

\end{document}